\documentclass[a4paper,10pt,oneside]{amsart}

\usepackage[english]{babel}
\usepackage{amssymb}
\usepackage{xcolor}
\usepackage{hyperref}

\hypersetup{
colorlinks,
linkcolor=red!50!black,
citecolor=black,
urlcolor=black,
breaklinks=true
}

\newtheorem{lemma}{Lemma}[section]
\newtheorem{proposition}[lemma]{Proposition}
\newtheorem{theorem}[lemma]{Theorem}
\newtheorem{corollary}[lemma]{Corollary}

\theoremstyle{remark}
\newtheorem{remark}[lemma]{Remark}

\theoremstyle{definition}
\newtheorem{definition}[lemma]{Definition}
\newtheorem*{example}{Example}
\newtheorem{claim}{Claim}
\AddToHook{env/claim/end}{\qed}

\newcommand{\shortheading}[1]{\paragraph*{\bfseries #1}}
\newcommand{\proofstep}[1]{\emph{#1.}}
\newcommand{\journalvolume}[1]{\textbf{#1}}

\newcommand{\PP}{\mathbb{P}}
\newcommand{\RR}{\mathbb{R}}
\newcommand{\CC}{\mathbb{C}}
\newcommand{\NN}{\mathbb{N}}
\newcommand{\ZZ}{\mathbb{Z}}
\newcommand{\const}{\mathrm{const}}

\DeclareMathOperator{\im}{im}
\DeclareMathOperator{\length}{length}
\DeclareMathOperator{\linspan}{span}
\DeclareMathOperator{\reg}{reg}
\DeclareMathOperator{\res}{res}
\DeclareMathOperator{\Sing}{Sing}

\title{On sets with many determined $(d+1)$-rich hyperplanes}
\author{Mehdi Makhul}
\address{Johann Radon Institute for Computational and Applied
Mathematics (RICAM), Austrian Academy of Sciences,
Altenberger Stra{\ss}e 69, 4040 Linz, Austria}
\email{makhul85@gmail.com}

\author{Konrad J. Swanepoel}
\address{Department of Mathematics, London School of Economics
and Political Science, Houghton Street, London WC2A 2AE,
United Kingdom}
\email{K.Swanepoel@lse.ac.uk}

\begin{document}

\begin{abstract}
Let $d\ge3$. For a finite set $S\subset\PP^d(\RR)$ and $k\ge d$, we call a
hyperplane~$H$ \emph{determined $k$-rich} if it contains exactly $k$ points of $S$
and is spanned by these points.

We give a geometric characterization of the real algebraic curves $C$
of degree at most $r$ that support arbitrarily large $n$-point sets determining
$\Theta(n^d)$ distinct determined $(d+1)$-rich hyperplanes. In fact, it suffices
that some set of $n$ points on $C$ determines at least $c_{d,r}n^{d-2/7}$
such hyperplanes.

We show that every such curve $C$ contains a geometrically connected
subcurve $\gamma$ spanning a projective subspace
$V\simeq\PP^{d'}$, with $d'\ge2$, such that
\[
\deg\gamma=d'+1,\qquad
\dim I_{\gamma/V}(2)=\binom{d'}2-1,
\]
where $I_{\gamma/V}(2)$ is the vector space of quadratic forms on $V$ vanishing on
$\gamma$. Moreover, $\gamma_{\CC}$ is minimal of arithmetic genus one.
If $\gamma$ is reducible, its irreducible components have one of two possible
intersection patterns over $\CC$. Either all components meet at a single common
point and nowhere else, or they admit a cyclic ordering in which consecutive
components meet in distinct points and no other intersections occur.

Our proof combines the Elekes--Szab\'{o} theorem, web geometry, and the
geometry of algebraic curves contained in quadrics. In a regular
$(d+1)$-standard system in $\PP^d(\RR)$, one can choose a nonempty open
subarc of each arc so that all the chosen subarcs lie on a common
nondegenerate algebraic curve of degree $d+1$.
We also prove a connectedness criterion for curves of degree $d+1$ in
$\PP^d_{\CC}$ in terms of the quadrics containing them and the existence
of a hyperplane section forming a projective frame.

We give three applications. First, for points on a curve of bounded
degree in $\RR^d$, $d\ge2$, many determined $(d+2)$-rich hyperspheres force
the curve, up to inversion, to contain a subcurve whose span has even
dimension $d'$ and whose spherical degree is $d'/2+1$.

Second, suppose $d\ge3$. Under a local general-position assumption, many determined
\mbox{$(d+2)$-rich} hyperplanes force the projective closure of the curve
to contain $d+2$ concurrent lines.

Our final application concerns polynomial interpolation in several
variables, a classical topic in approximation theory. A generalized principal
lattice of degree $m$ admits unique interpolation by polynomials of total
degree at most $m$. As in one variable, the fundamental Lagrange polynomials
factor completely into linear factors. For $d\ge3$ we characterize real algebraic
curves in $\PP^d_{\RR}$ containing points whose dual hyperplanes define
generalized principal lattices of arbitrarily large degree.
\end{abstract}

\maketitle

\clearpage

\section{Introduction}
Let $S$ be a set of $n$ points in the plane, not all lying on a single line. A line
containing exactly three points of $S$ is called \emph{three-rich}. The classical
\emph{orchard problem} asks for the maximum number of three-rich lines determined by
$S$. Green and Tao~\cite{GT} proved that this maximum equals
\[
\left\lfloor \frac{n(n-3)}{6} \right\rfloor + 1
\]
for all sufficiently large $n$. Lin and Swanepoel studied the corresponding
orchard problem under the assumption that every $d$ points span a hyperplane,
in dimension three~\cite[Corollary~1.3(i)]{LSPlanes} and in higher
dimensions~\cite[Theorem~1.3]{LS}.

Elekes and Szab\'{o}~\cite[Theorem~4.1]{ES} analyzed near-extremal configurations in
the plane. In particular, they showed that for every degree bound $r$ and every $c>0$,
there exists $\eta>0$ such that if an irreducible real algebraic curve $C$ of degree at
most $r$ contains a set of $n$ points determining at least $cn^{2-\eta}$ three-rich
lines, then $C$ is a cubic, provided that $n$ is sufficiently large. Raz, Sharir, and
de Zeeuw~\cite[Corollary~6.2]{RSZ} subsequently obtained the bound $O_r(n^{11/6})$ for
the number of collinear triples of distinct points on an irreducible complex algebraic
curve of degree at most $r$, unless the curve is a line or a cubic. Over the reals,
Solymosi and Zahl~\cite[Theorem~1.4]{SZ} improved the exponent $11/6$ in the underlying
incidence theorem to $12/7$. Furthermore, Elekes
and Szab\'{o}~\cite[Conjecture~2.1]{ES} conjectured that any sufficiently large planar
set $S$ determining $\Omega(|S|^2)$ lines containing at least three points of $S$ must
have at least ten points on a possibly reducible cubic curve.
Green~\cite[Problem~69]{GreenProblems} later proposed a stronger bounded-collinearity
version: if no line contains more than a fixed number $k$ of points of $S$, and
$\Omega(|S|^2)$ pairs of points determine lines containing a third point of $S$, must a
positive proportion of the points lie on a cubic curve?

In a separate paper~\cite[Theorem~1.3]{RSZ1}, Raz, Sharir, and de Zeeuw considered
coplanar quadruples of points on algebraic curves in $\mathbb{A}^3_{\CC}$. They call a quadruple
\emph{proper} if its four points are distinct. The points may be collinear,
and a plane containing them may contain further points of the set. They proved that if $C$ is
an algebraic curve in $\mathbb{A}^3_{\CC}$ and $S\subset C(\CC)$ is a set of $n$ points, then the number
of proper coplanar quadruples from $S$ is $O_{\deg C}(n^{8/3})$, unless $C$
contains either a planar curve or a curve of degree four. Lin and
Swanepoel~\cite[Theorem~1.4]{LSPlanes} considered the case of rational space quartics
in $\PP^3_{\CC}$. They showed that a rational space quartic of the first species
supports $n$-point sets determining $\Theta(n^3)$ proper coplanar quadruples, whereas any $n$
points on a rational space quartic of the second species determine only $O(n^{8/3})$
proper coplanar quadruples. Here a space quartic means an irreducible nonplanar quartic.
It is of the first species if it lies on two linearly independent
quadrics, in which case it is their complete intersection. We also remark that, in a recent paper, Kokkinos and
Warren~\cite[Theorem~1]{KW} obtained an $O(n^{8/3})$ bound for four-rich points
determined by four sheaves of planes under certain non-degeneracy conditions. By
projective duality, this corresponds to point configurations supported on four lines.
Our results extend this line of work to arbitrary dimension and provide a
more precise structural description of the extremal curves. In particular,
when the subcurve $\gamma$ in Theorem~\ref{thm:main-1} spans $\PP^d$, we show that
$\gamma$ has degree $d+1$, that the vector space of quadrics containing $\gamma$ has
dimension $\binom d2-1$, and that $\gamma_{\CC}$ is minimal of arithmetic genus one. If
$\gamma$ is reducible, we also determine the possible intersection patterns of its
irreducible components.

Our goal is to describe the structural properties of the point configurations in
$\RR^d$ that are nearly extremal with respect to certain incidence bounds. To prove
Theorem~\ref{thm:main-1}, we first show that in a regular $(d+1)$-standard
system one can choose a nonempty open subarc of each arc so that all the
chosen subarcs lie on a common nondegenerate algebraic curve of degree $d+1$ (Theorem~\ref{thm:main-2}).
We then apply the Elekes--Szab\'o theorem~\cite{CPS}. For the planar
reduction we use Lemma~\ref{lem:planar-exponent}, which derives the
$O(n^{12/7})$ alternative from Solymosi and Zahl~\cite{SZ} for the sets
with irreducible complex surface closure that arise here.
The planar case accounts for the saving of $2/7$ in
Theorem~\ref{thm:main-1}. When the dimension after reduction is at
least three, the incidence alternative of Theorem~\ref{thm:ES-general}
gives a saving of $1/3$.

\begin{definition}\label{def:determined-rich}
For a finite set $S\subset\PP^d(\RR)$, a hyperplane $H$ is said to be \emph{determined by
$S$} if
\[
H=\langle H\cap S\rangle.
\]
For $k\ge d$, we call a hyperplane $H$ \emph{$k$-rich} if
\[
|H\cap S|=k.
\]
Thus, a \emph{determined $k$-rich hyperplane} is a hyperplane that contains exactly
$k$ points of $S$ and is spanned by these points.
\end{definition}

Throughout, an algebraic curve is understood to be reduced and of pure dimension one,
but need not be irreducible.
For an algebraic variety $X$ over a field $k$ and a field extension $K/k$,
we denote its base change to $K$ by $X_K$ and its set of $K$-rational
points by $X(K)$. We also use a subscript to specify the ground field,
as in $\PP^d_{\RR}$. For a real hyperplane $H$ and a set $S$ of real
points, we abbreviate $H(\RR)\cap S$ to $H\cap S$, and similarly for
other incidence relations.
For a real curve $C$, finite point sets on $C$ are subsets of $C(\RR)$.
Degree, span, arithmetic genus and minimality of arithmetic genus one
refer to the projective closure.
For a projective curve $C$ we write $p_a(C)=1-\chi(\mathcal{O}_C)$.
A homogeneous form vanishes on $C$ if and only if it belongs to the ideal of its
projective closure.
A real curve $C$ is \emph{geometrically irreducible} (respectively
\emph{geometrically connected}) if its complexification $C_{\CC}$ is irreducible
(respectively connected).
\begin{lemma}\label{eq:real-points-bound}
If $C$ is irreducible over $\RR$ but not geometrically
irreducible, then $C$ has at most $(\deg C)^2/4$ real points.
\end{lemma}
Indeed, $C_{\CC}$ is the union of two complex conjugate components, and every
real point of $C$ lies in their intersection.
The bound then follows by B\'ezout's theorem.
This fact will be repeatedly used in the sequel.
For $C_{\CC}$, connectedness and subcurves are understood over $\CC$.

\begin{definition}\label{def:minimal-genus-one}
For a reduced projective curve $C$, a subcurve of $C$ means a nonempty reduced union
of its irreducible components. A connected reduced projective curve $C$ is
\emph{minimal of arithmetic genus one} if $p_a(C)=1$ and every proper connected
subcurve $D\subsetneq C$ satisfies $p_a(D)=0$.
\end{definition}

\begin{definition}\label{def:degree-span-minimality}
A connected reduced projective curve $C$ satisfies \emph{degree-span
minimality} if no proper connected subcurve $D\subsetneq C$ satisfies
\[
\deg D=\dim\langle D\rangle+1.
\]
\end{definition}

\begin{theorem}\label{thm:main-1}
For each $d\geq3$ and $r\geq1$, there exists a constant $c_{d,r}>0$ such that the
following holds. Let $C\subset\PP^d_{\RR}$ be an algebraic curve of degree at most
$r$, and let $S\subset C(\RR)$ be a set of $n \ge 1$ points that determines
at least $c_{d,r}n^{d-2/7}$ distinct determined $(d+1)$-rich hyperplanes. Then
$C$ contains a reduced subcurve $\gamma$ with the following properties.
\begin{enumerate}
\item\label{cond:extremal-curve}
  The span $V=\langle\gamma\rangle$ has dimension $d'\ge2$,
  $\deg\gamma=d'+1$, and $\gamma_{\CC}$ is minimal of arithmetic genus one.
  Each irreducible component of $\gamma$ is geometrically irreducible and
  contains a smooth real point of $\gamma$.
\item\label{cond:local-section}
  If $d'<d$, put $t=d-d'$. There is a real hyperplane $H_0$ not containing
  $V$ such that $L_0=H_0\cap V$ cuts $\gamma$ properly in $d'+1$ distinct
  smooth real points. There are $t$ distinct smooth real points
  $q_1,\ldots,q_t$ of $C$ in $(H_0\setminus V)(\RR)$ such that
  \[
    H_0=\langle L_0,q_1,\ldots,q_t\rangle
  \]
  and $H_0$ meets $C$ transversely at each $q_i$.
\end{enumerate}

Conversely, suppose that $C$ contains a subcurve $\gamma$ satisfying
\textup{(\ref{cond:extremal-curve})} and~\textup{(\ref{cond:local-section})}.
Then, for arbitrarily large $n$, $C(\RR)$ contains a set $S$ of $n$ points
determining $\Theta(n^d)$ distinct determined $(d+1)$-rich hyperplanes.
\end{theorem}

By Corollary~\ref{cor:quadrics-imply-minimal-genus-one}, for a geometrically connected
reduced curve $\gamma$ of degree $d'+1$ spanning $V\simeq\PP^{d'}$,
minimality of arithmetic genus one of $\gamma_{\CC}$ is equivalent
to the quadratic condition
\[
\dim I_{\gamma/V}(2)=\binom{d'}2-1
\]
together with degree-span minimality, understood over~$\CC$.

Throughout the paper, $I_{C/V}(2)$ denotes the vector space of quadratic forms on the
projective space $V$ vanishing on $C$. We abbreviate this to $I_C(2)$
when the ambient projective space is clear from the context.

\begin{corollary}\label{cor:main-structure}
Under the hypotheses of Theorem~\ref{thm:main-1}, the subcurve $\gamma$ may be chosen
so that, if it is reducible, one of the following holds:
\begin{enumerate}
\item all irreducible components of $\gamma$ pass through a common point, and this
  is the only intersection point between distinct components;
\item there exists a circular ordering of the irreducible components of $\gamma$
  such that consecutive components meet in distinct points and
  no other intersections occur.
\end{enumerate}
The intersection patterns are understood over
$\CC$.
\end{corollary}

Corollary~\ref{cor:main-structure} is a consequence of Theorem~\ref{thm:main-1} and the
structural classification proved in Theorem~\ref{thm:structure-of-curves}.

\subsection*{Three applications}

\subsubsection*{\texorpdfstring{$(d+2)$}{(d+2)}-rich hyperspheres.}\leavevmode

The orchard problem has a natural analogue for circles. For sufficiently
large $n$, the maximum number of circles passing through exactly four
of $n$ points in the plane is $\frac{1}{24}n^3-O(n^2)$
(see the \href{https://arxiv.org/abs/1607.06597}{corrected version}
of~\cite[Theorem~1.3(i)]{LMMSSZ} and the note preceding
Corollary~1.3 in~\cite{LSPlanes}).
Raz, Sharir, and de Zeeuw~\cite[Corollary~4.2]{RSZ1} showed that
$n$ points on a complex plane curve of bounded degree span only
$O(n^{8/3})$ distinct circles containing at least four of the points,
including three noncollinear points, unless the curve contains a
subcurve of degree at most four.

In higher dimensions, Lin and Swanepoel~\cite{LS1} studied the
corresponding problem under the assumption that no $d+1$ points
lie on a $(d-2)$-sphere or a $(d-2)$-flat. Including hyperplanes
as degenerate hyperspheres, they determined the asymptotic maximum
for even $d\ge4$ and raised the corresponding problem for odd
dimensions~\cite[Problem~1.3]{LS1}.

Without any general-position assumption,
Theorem~\ref{thm:rich-hyperspheres} shows that if $n$ points on a
real algebraic curve of degree at most $r$ in $\mathbb{A}^d_{\RR}$,
$d\ge2$, determine at least $cn^{d+1-1/3}$ distinct determined
$(d+2)$-rich hyperspheres, where $c=c(d,r)$ and $n$ are sufficiently
large, then, up to inversion, the curve contains a subcurve of
degree $d'+1$ and spherical degree $d'/2+1$ whose span has even
dimension $d'\ge2$ and whose complexification is minimal of
arithmetic genus one.

In particular, for $d=2$ we obtain a possibly reducible or singular
circular cubic, sharpening the structural conclusion
of~\cite[Corollary~4.2]{RSZ1} for real point sets and circles
containing exactly four points. If the original curve is nondegenerate and irreducible over $\RR$ and $d\ge3$, Theorem~\ref{thm:many-hyperspheres} gives $d'=d$ and $\dim I_\gamma(2)=\binom d2-1$ for the whole inverted curve $\gamma$.
In particular, $d$ is even. Moreover, under the general-position assumption of~\cite{LS1}, Corollary~\ref{cor:odd-spheres} gives an upper bound of $O_{d,r}(n^{d+1-1/3})$ in odd dimensions, even for reducible curves of bounded degree. Including hyperplanes contributes only~$O(n^d)$ additional configurations.

\subsubsection*{\texorpdfstring{$(d+2)$}{(d+2)}-rich hyperplanes.}\leavevmode

Erd\H{o}s conjectured that the number of $4$-rich lines determined
by $n$ points in the plane with no five collinear is $o(n^2)$
\cite{ErPu,SoSt}. Solymosi and Stojakovi\'c~\cite{SoSt} constructed
configurations with at least $n^{2-c/\sqrt{\log n}}$ such lines.
For curves of bounded degree, Elekes and Szab\'o~\cite[Theorem~4.3]{ES}
showed that nearly quadratically many $4$-rich lines force the curve
to contain four lines. Raz, Sharir, and de Zeeuw~\cite[Corollary~6.3]{RSZ}
showed that $n$ points on a plane curve of degree at most $r$
containing no line determine $O_r(n^{11/6})$ collinear quadruples
of distinct points.

For four distinct lines in $\PP^2_{\RR}$ with no common point and
$n$ marked points on each, Chang and Solymosi~\cite{ChSo} proved,
in dual form, an $O(n^{2-\delta})$ bound, for some $\delta>0$,
on the number of transversals through four distinct marked points,
one from each line. Roche-Newton and Warren~\cite{RW} improved
this bound to $O(n^{11/6})$.

For $d\ge3$, Theorem~\ref{thm:many-d+2-rich-hyperplanes} shows that
if a set $S$ of $n$ points on a curve $C\subset\PP^d_{\RR}$
of degree at most $r$ determines at least
$cn^{d-1/3}$ distinct determined $(d+2)$-rich hyperplanes $H$ such
that every $d$ points of $H\cap S$ span $H$,
then $C$ contains $d+2$ concurrent lines, provided that
$c=c(d,r)$ and $n$ are sufficiently large.

The spanning condition is a local form of the general-position
assumption in~\cite{LS}. To see why some such condition is necessary,
mark the points of heights $1,\ldots,n$ on the four lines
$x=0,1,2,3$ in a plane in $\PP^3_{\RR}$. The lines
$y=a+bx$, for integers $1\le a,b\le\lfloor n/4\rfloor$,
give $\Theta(n^2)$ four-point transversals. Choose a fifth line
meeting the plane away from these transversals and the common
point at infinity, and mark $n$ points on it outside the plane.
These $5n$ points determine $\Theta(n^3)$ distinct determined
$5$-rich planes, although the five lines are not concurrent.

\subsubsection*{Generalized principal lattices.}\leavevmode
A classical problem in approximation theory is to choose nodes for
polynomial interpolation. In one variable, arbitrary values at $m+1$ distinct
nodes determine a unique polynomial of degree at most $m$.
In several variables, a set of $\binom{m+d}{d}$ nodes in $\RR^d$ need not admit unique
Lagrange interpolation by polynomials of degree at most $m$; this depends on the
geometry of the nodes. Among the simplest sets that do are the principal lattices, which
are regular simplicial grids. They were studied by Nicolaides~\cite{Nicolaides} and by
Chung and Yao~\cite{ChYa}. Their nodes are intersection points of $d+1$ families of
parallel hyperplanes, and each Lagrange basis polynomial is a product of linear factors.
Lee and Phillips~\cite{LePh} replaced the parallel families by $d+1$ pencils of
hyperplanes.

Generalized principal lattices (GPLs) keep only the incidence pattern of these grids.
There are $d+1$ families of $m+1$ hyperplanes, and the nodes are the common points of
hyperplanes, one from each family, whose indices sum to $m$; the precise definition is
given in Section~\ref{sec:applications}. In the plane, GPLs were introduced by Carnicer
and Gasca~\cite{CaGa}, who constructed them from lines whose dual points lie on a cubic
curve, using the group law on the cubic.
Carnicer and God\'es~\cite{CG} proved that for a planar GPL of degree $m$,
the dual points of the $3m$ lines in the reduced determining set
(those with $0\le i<m$ in each family) lie on a cubic. In
higher dimensions, GPLs were introduced by Carnicer, Gasca, and Sauer~\cite{CGS}, who
constructed several families of examples. Muntingh~\cite[Section~4.4]{Muntingh} observed
that all known examples correspond to curves of degree $d+1$ and arithmetic genus one in
the dual space.
Following Muntingh~\cite[$\S$4.4.2]{Muntingh}, we say that a curve
$C\subset\PP^d_{\RR}$ has \emph{Property~$\bigstar$} if, for every
integer $m\geq0$, there exist $d+1$ families of $m+1$ points each
in $C(\RR)$ whose dual hyperplanes define a GPL of degree $m$.
Muntingh asked which curves of degree $d+1$ have this property.
For $d=3$ Muntingh established Property~$\bigstar$ for the singular
configurations (c)--(o) in~\cite[Table~4.4]{Muntingh} and for continuous
families of elliptic normal curves of types (a) and (b).

For every $d\ge3$, we give a necessary and sufficient geometric condition for a real
algebraic curve to support GPLs of arbitrarily large degree. By
Theorem~\ref{thm:GPL-structure} and Proposition~\ref{prop:GPL-converse}, this happens if
and only if the curve contains a reduced nondegenerate subcurve of degree $d+1$ that is
minimal of arithmetic genus one over $\CC$ and whose irreducible components are
geometrically irreducible and contain smooth real points of the subcurve. Such a curve
then supports GPLs of every degree. In particular, this answers Muntingh's question for
reduced curves of degree $d+1$.

\shortheading{Organization of the paper}
In Section~\ref{sec:Preliminaries}, we introduce the notion of a regular standard
system and recall the necessary preliminary material. In
Section~\ref*{sec:Bartsch-Sauer}, we develop a modern version of the Bartsch--Sauer
argument and prove Theorem~\ref{thm:main-2}. Section~\ref*{sec:connectedness} is
devoted to the connectedness lemma needed for the subsequent classification. In
Section~\ref*{sec:structure-theorem}, we establish the structural classification of
minimal curves of arithmetic genus one. In Section~\ref*{sec:group-parametrizations},
we describe the group parametrizations associated with these curves. In
Section~\ref*{sec:main-proof}, we combine these structural results with the
Elekes-Szab\'{o} theorem to prove Theorem~\ref{thm:main-1}. Finally,
Section~\ref*{sec:applications} contains applications to rich hyperspheres,
$(d+2)$-rich hyperplanes, and generalized principal lattices in multivariate
interpolation.

\pdfbookmark[2]{Acknowledgements}{acknowledgements}
\shortheading{Acknowledgements}
The first author was supported by the Austrian Science Fund (FWF): Erwin Schr\"odinger Fellowship 10.55776/J4741.
He also thanks the Department of Mathematics at the London School of Economics and Political Science (LSE) for its hospitality during his time as a Visiting Fellow, when most of this work was carried out.
The authors would also like to thank Tom Fisher and Josef Schicho for helpful discussions and valuable suggestions.

\pdfbookmark[2]{Use of generative AI in the preparation of the manuscript}{ai-declaration}
\shortheading{Use of generative AI in the preparation of the manuscript}
In 2024 and 2025, we developed the main theorems
and outlined their proofs without using AI. We later used ChatGPT
(GPT-5.5 through GPT-6.3) and Claude (Opus 4.6 through Opus~5.6)
extensively to prepare and revise this manuscript.
The authors take full responsibility for the mathematical content of this manuscript, including all statements and proofs.

\section{Regular standard systems and linear webs}\label{sec:Preliminaries}

\paragraph{Field convention.}
Throughout Sections~\ref{sec:Preliminaries} and~\ref{sec:Bartsch-Sauer}, all projective
spaces, algebraic curves, quadrics, and linear webs are considered over $\RR$, unless
explicitly stated otherwise. In Sections~\ref{sec:connectedness}
and~\ref{sec:structure-theorem} we pass to the projective complexification, as
explained at the beginning of Section~\ref{sec:connectedness}.

Identify $\RR^d$ with the real locus of an affine chart of $\PP^d_{\RR}$.
In the discussion of webs, openness refers to the ordinary real topology.

\begin{definition}\label{def:standard-system}
Let $\mathcal{D}$ be an open interval in $\RR$ containing $0$, and let
\[
\delta_i \colon \mathcal{D} \to \RR^d, \qquad i=1,\dots,d+1,
\]
be homeomorphisms onto their images, which we denote by $\bar{\delta}_i$. We say that
these maps form a \emph{$(d+1)$-standard system} of continuous real functions if
there exists a nonempty open set $\mathcal{H}$ in the real locus of the dual projective space
$(\PP^d_{\RR})^*$ such that:
\begin{enumerate}
\item For each $H \in \mathcal{H}$ and each $i=1,\dots,d+1$, the intersection
  $H \cap \bar{\delta}_i$ consists of a single point;\label{cond:first}
\item If we write $\{p_i\}=H\cap\bar{\delta}_i$, then the points
  $p_1,\ldots,p_{d+1}$ are pairwise distinct, and any $d$ of them span $H$.
  \label{cond:second}
\end{enumerate}
\end{definition}

We say that cohyperplanarity among the curves $\bar{\delta}_i$ can be described by
$(\RR,+)$ if, for $i=1,\dots,d+1$, there exist homeomorphisms
\[
f_i \colon \bar{\delta}_i \to J_i
\]
where each $J_i$ is an open interval in $\RR$, such that $d+1$ distinct points
$p_i\in\bar{\delta}_i$ are cohyperplanar if and only if
\[
\sum_{i=1}^{d+1} f_i(p_i)=0.
\]
We call a $(d+1)$-standard system \emph{regular} if its cohyperplanarity relation can
be described by $(\RR,+)$ in this way.

It is convenient to pass to the dual formulation. Under classical projective duality, a
point in the primal space dualizes to a hyperplane in the dual space, and a hyperplane
dualizes to a point.

After shrinking the family $\mathcal{H}$ of Definition~\ref{def:standard-system},
identify it with a connected open set $\mathcal{G}$ in the real locus of an affine chart of
$(\PP^d_{\RR})^*$.
Write $x=(x_1,\ldots,x_d)$ for the dual point of $H\in\mathcal{H}$.
According to Condition~\ref{cond:first}, each primal hyperplane $H\in\mathcal{H}$
intersects the $i$th curve segment $\bar{\delta}_i$ at a unique point
\[
p_i=\delta_i(t_i).
\]
We define the dual coordinate functions
\[
u_i\colon\mathcal{G}\to\RR, \qquad i=1,\dots,d+1,
\]
by assigning to each point $x\in\mathcal{G}$ the unique curve parameter of this
intersection:
\begin{equation}\label{eq:ui_definition}
u_i(x)=t_i,\qquad\text{where }\{\delta_i(t_i)\}=x^*\cap\bar{\delta}_i.
\end{equation}
Here $x^*\in\mathcal{H}$ is the primal hyperplane corresponding to the dual point $x$.
The functions $u_i$ are continuous. Indeed, fix $x\in\mathcal{G}$, put $t_0=u_i(x)$,
and let $\ell=0$ be an affine equation of $x^*$. For $t$ sufficiently close to $t_0$,
the hyperplane defined by $\ell=\ell(\delta_i(t))$ belongs to $\mathcal{H}$. By the
uniqueness of intersection, the function $t\mapsto\ell(\delta_i(t))$ is injective, and
hence strictly monotone, on a neighbourhood of $t_0$. Thus the values of $\ell$ at
points of $\bar\delta_i$ on either side of $\delta_i(t_0)$ have opposite signs. This
property persists for sufficiently nearby hyperplanes. By the intermediate value
theorem and uniqueness of intersection, the intersection parameter varies continuously
with the hyperplane.

By construction, the level sets
\[
u_i(x_1,\dots,x_d)=c_i
\]
represent the families of dual hyperplanes~$p_i^*=\delta_i(c_i)^*$. Thus the functions
$u_i$ explicitly relate the original curve parametrizations $\delta_i$ to their dual
hyperplane families.

Fix a point $x_0\in\mathcal{G}$. By general position and continuity, we may choose
sufficiently small open intervals $I_i\subseteq\mathcal{D}$ containing $u_i(x_0)$ such
that the images $\delta_i(I_i)$ are pairwise disjoint and any $d$ hyperplanes chosen
from distinct restricted families intersect in a unique point of $\mathcal{G}$. After
further restricting $I_1,\ldots,I_d$, we may assume that the intersection of any $d$
hyperplanes chosen from the first $d$ families has its $(d+1)$th leaf parameter in
$I_{d+1}$. Put
\[
\mathcal{G}_0=
\{x\in\mathcal{G}:u_i(x)\in I_i
\text{ for every }i=1,\ldots,d+1\}.
\]
This is an open neighbourhood of $x_0$, homeomorphic to $I_1\times\cdots\times I_d$ via
the first $d$ leaf-parameter functions.

For $c_i\in I_i$, the points $\delta_i(c_i)$ are cohyperplanar if and only if their
dual hyperplanes are concurrent at a point of $\mathcal{G}_0$.

If the standard system is regular, then, after composing $f_i$ with $\delta_i$, this
concurrency condition is equivalent to
\begin{equation}\label{eq:abel-equation}
\sum_{i=1}^{d+1} f_i(c_i)=0.
\end{equation}

\begin{definition}\label{def:linear-web}
Let $\mathcal{G}\subset\PP^d(\RR)$ be a nonempty connected open set. For
$i=1,\ldots,d+1$, let
\[
\mathcal{H}_i=\{H_i(t):t\in I_i\}
\]
be a continuously parametrized local one-parameter family of distinct
hyperplanes, and suppose that the leaf-parameter function
\[
u_i:\mathcal{G}\to I_i,\qquad x\in H_i(u_i(x)),
\]
is continuous. We call
\[
\mathcal{W}=(\mathcal{H}_1,\ldots,\mathcal{H}_{d+1})
\]
a \emph{local linear $(d+1)$-web} if through every point $x\in\mathcal{G}$ there
passes exactly one hyperplane from each family and any $d$ of these $d+1$ hyperplanes
have linearly independent defining linear forms. We call $\mathcal{W}$
\emph{regular} if there exist homeomorphisms $f_i:I_i\to J_i$, where each $J_i$
is an open interval in $\RR$, such that
\[
H_1(t_1),\ldots,H_{d+1}(t_{d+1})
\]
are concurrent at a point of $\mathcal{G}$ if and only if
\[
\sum_{i=1}^{d+1}f_i(t_i)=0.
\]
\end{definition}
For the standard system $\bar\delta_1,\ldots,\bar\delta_{d+1}$, after the local
restrictions described above, the families
\[
\mathcal{H}_i=\{\delta_i(t)^*:t\in I_i\},
\]
where $I_i\subseteq\mathcal{D}$ are the restricted parameter intervals,
form a local linear $(d+1)$-web on $\mathcal{G}_0$, which we call its
\emph{associated dual web}. By projective duality, the associated dual web of a regular
$(d+1)$-standard system is regular.

\begin{theorem}\label{thm:main-2}
Let $d \ge 3$, let
\[
\bar{\delta}_1,\ldots,\bar{\delta}_{d+1} \subset\PP^d(\RR)
\]
form a regular $(d+1)$-standard system. Then, after possibly restricting each
parametrization $\delta_i$ to a non-empty open subinterval of $\mathcal{D}$, there
exists a reduced nondegenerate algebraic curve $\Gamma\subset\PP^d_{\RR}$ with
\[
\bar{\delta}_1\cup\cdots\cup\bar{\delta}_{d+1}\subset\Gamma(\RR)
\]
and
\[
\deg\Gamma=d+1,\qquad\dim_{\RR} I_\Gamma(2)=\binom{d}{2}-1.
\]
\end{theorem}

\begin{definition}
Let $\mathcal{W}=(\mathcal{H}_1,\ldots,\mathcal{H}_{d+1})$ and
$\mathcal{W}'=(\mathcal{H}'_1,\ldots,\mathcal{H}'_{d+1})$ be linear $(d+1)$-webs on
regions $\mathcal{G}$ and $\mathcal{G}'$, respectively. We say that $\mathcal{W}$ and
$\mathcal{W}'$ are \emph{locally equivalent} at $x \in \mathcal{G}$ and
$x'\in\mathcal{G}'$ if there exist open neighbourhoods $ x \in \mathcal{U}$ and
$x' \in \mathcal{U}'$ and a homeomorphism
\[
\varphi:\mathcal{U}\longrightarrow\mathcal{U}'
\]
such that $\varphi(x)=x'$ and, for each $i$, $\varphi$ maps the nonempty traces
$H_i(t)\cap\mathcal{U}$ bijectively onto the nonempty traces
$H'_i(t')\cap\mathcal{U}'$ of the corresponding family.
\end{definition}

\begin{proposition}\label{prop:regular-standard-system}
Let $\mathcal{W}=(\mathcal{H}_1,\ldots,\mathcal{H}_{d+1})$ be a regular
local linear $(d+1)$-web in a region $\mathcal{G}\subset\RR^d$.
Then, around each $x\in\mathcal{G}$, the web $\mathcal{W}$ is locally
equivalent to the linear web whose leaves are
\begin{align*}
x_1&=\const,\quad\ldots,\quad x_d=\const,\\
x_1+\cdots+x_d&=\const.
\end{align*}
Conversely, any linear web locally equivalent to this model is
regular after restricting to the preimage of a sufficiently small product of
open intervals in the model and restricting each family to the
leaves meeting this region.
\end{proposition}

\begin{proof}
For each $i$, let $u_i(p)$ denote the parameter of the unique leaf of $\mathcal{H}_i$
through $p$, and put
\[
s_i(p)=f_i(u_i(p)),
\]
where the functions $f_i$ are those appearing in the regularity
condition of Definition~\ref{def:linear-web}. After shrinking to a sufficiently small
neighborhood
$\mathcal{U}_x$ of $x$, consider
\[
\Phi\colon \mathcal{U}_x\longrightarrow\RR^d,
\qquad
p\longmapsto\bigl(s_1(p),\ldots,s_d(p)\bigr).
\]
The map $\Phi$ is continuous. It is also injective: if
$\Phi(p)=\Phi(p')$, then $p$ and $p'$ lie on the same level hyperplane from each
of the first $d$ families. By the general-position condition in the definition of a
linear web, these $d$ hyperplanes have a unique common point in the chosen
neighbourhood. Hence $p=p'$.

By invariance of domain, after shrinking $\mathcal{U}_x$ once more if necessary,
$\Phi$ is a homeomorphism onto its image. In the coordinates
\[
x_i=s_i=f_i(u_i),\qquad i=1,\ldots,d,
\]
the first $d$ families are therefore given by $x_i=\const$. At every point of the web
the $d+1$ leaves through that point satisfy
\[
s_1+\cdots+s_{d+1}=0,
\]
so the last family is given by
\[
x_1+\cdots+x_d=\const.
\]
This proves the first assertion.

Conversely, suppose that a local equivalence
$\varphi:\mathcal{U}\longrightarrow\mathcal{U}'$ maps the given web to the model web.
Choose a product of open intervals
\[
B=B_1\times\cdots\times B_d\subseteq\mathcal{U}'
\]
containing the image of the distinguished point. Restrict the web to
$\varphi^{-1}(B)$ and each family to the leaves meeting this region. The local
equivalence induces homeomorphisms of the corresponding leaf-parameter intervals.
Indeed, on either restricted web each leaf-parameter function is an open
quotient map onto its image,
since any $d$ leaf-parameter functions from distinct families jointly define a
continuous injection into $\RR^d$,
which is open by invariance of domain.
In the model, use $x_i$ as the additive parameter of the $i$th family, for
$i=1,\ldots,d$, and
$-(x_1+\cdots+x_d)$ for the last family.

Since each selected leaf meets $B$, we have $s_i\in B_i$ for $i=1,\ldots,d$. If the
additive parameters $s_1,\ldots,s_{d+1}$ of a collection of leaves satisfy
\[
s_1+\cdots+s_{d+1}=0,
\]
then their model leaves pass through the point $(s_1,\ldots,s_d)\in B$. Conversely,
concurrence in $B$ implies this additive relation. Pulling back by $\varphi$ shows
that the restricted web is regular.
\end{proof}

In what follows, whenever we restrict a regular web to a sufficiently
small neighbourhood of a point, we take the preimage of a product of open
intervals under the local equivalence above, so that regularity is preserved.

The preceding proposition is only a topological normal form. We shall not use, or need,
any projective straightening of the whole web.

\begin{lemma}[Sections of regular webs]\label{lem:regular-sections}
Let $\mathcal{W}$ be a regular linear $(d+1)$-web, and fix $r$ leaves
$H_1,\ldots,H_r$ from distinct families, where $1\le r\le d-2$. Suppose that
\[
R=H_1\cap\cdots\cap H_r
\]
meets the region of the web. Then the remaining $d+1-r$ families induce on $R(\RR)$ a
regular linear $(d+1-r)$-web of dimension $d-r$.
\end{lemma}

\begin{proof}
Let $a_i$ be the additive parameter of the fixed leaf $H_i$ and put
$A=\sum_{i=1}^r a_i$.
Keep only leaves meeting $R\cap\mathcal{G}$. By regularity the remaining traces are
concurrent in
$R\cap\mathcal{G}$ exactly when $\sum_{j=r+1}^{d+1}s_j=-A$.
Put $s'_{r+1}=s_{r+1}+A$ and leave the other free parameters unchanged.
Their new sum is then zero exactly for concurrent traces.

In additive coordinates the whole region maps homeomorphically onto
$(\prod_i J_i)\cap\{\sum_i s_i=0\}$ by regularity and invariance of domain applied to
the first $d$ coordinates.
Fixing the $a_i$ gives a nonempty relatively open convex slice with open interval
ranges for the free parameters.
Through each point of the section there is one trace per remaining family.
Any $d-r$ defining forms there are independent on $R$, since adjoining the $r$ fixed
forms gives $d$ independent forms in the ambient space.
\end{proof}

\section{Algebraicity of regular standard systems}\label{sec:Bartsch-Sauer}

Let $\bar\delta_1,\ldots,\bar\delta_{d+1}$ be a regular $(d+1)$-standard system, and
let
\[
\mathcal{W}=(\mathcal{H}_1,\ldots,\mathcal{H}_{d+1})
\]
be its associated dual regular linear web. We first work in the dual language and
return to the primal curve germs at the end of the section. All
webs considered below are linear.

The quadratic part of Theorem~\ref{thm:main-2} is classical in substance. Sauer proved
the three-dimensional case and Bartsch extended the construction to arbitrary
dimension; see~\cite{BB,Bartsch}. We use vector spaces of quadratic forms rather than
projective systems. Thus Sauer's one-parameter projective system corresponds to a
two-dimensional vector space of quadrics, while Bartsch's
$\bigl(\binom d2-2\bigr)$-parameter system corresponds to $\binom d2-1$ linearly
independent quadrics.

Let $\PP(V^*)$ be the projective space containing the hyperplane web and $\PP(V)$ its
dual. If $\pi\subset\PP(V^*)$ is a leaf, write $\pi^*\in\PP(V)(\RR)$ for its dual point.
For a linear subspace $R=\PP(W)\subset\PP(V^*)$, write
$R^\vee=\PP(W^*)$ for its intrinsic dual space. If $A$ is a hyperplane
of $R$, denote its dual point in $R^\vee$ by $A^*_R$.
For a local linear web $\mathcal{W}$, set
\[
\mathcal{Q}(\mathcal{W})=
\left\{q\in\RR[z_0,\ldots,z_d]_2:
q(\pi^*)=0\text{ for every local leaf }\pi\text{ of }\mathcal{W}\right\}.
\]
Thus $\mathcal{Q}(\mathcal{W})$ is the vector space of quadrics containing the dual
point germs of all families of the web. Throughout, we consider only leaves meeting the
region of the web.

For a point $x$ in the region of $\mathcal{W}$, let $\mathcal{Q}_x(\mathcal{W})$ denote
the vector space of quadratic forms vanishing on the dual germs of all $d+1$ families
at the leaves through $x$. Equivalently, a quadratic form belongs to
$\mathcal{Q}_x(\mathcal{W})$ if it vanishes on all dual leaf points after a
sufficiently small restriction of the web around $x$. Since
$\mathcal{Q}_x(\mathcal{W})$ is finite-dimensional, a single sufficiently small
restriction can be chosen on which every element of $\mathcal{Q}_x(\mathcal{W})$
vanishes.
\begin{theorem}[{Sauer~\cite[$\S$5, pp.~46--49]{BB}}]\label{thm:Sauer}
Let \(\mathcal{W}\) be a regular local linear \(4\)-web of planes in \(\PP^3(\RR)\). Then
\[
\dim\mathcal{Q}(\mathcal{W})=2.
\]
\end{theorem}
On a product of open intervals in the coordinates of
Proposition~\ref{prop:regular-standard-system},
the web is an \emph{octahedral web of planes}.
In plane coordinates Sauer's theorem gives a pencil of quadrics through
the dual leaf points.
Hence $\dim\mathcal{Q}_x(\mathcal{W})\ge2$, with equality by
Lemma~\ref{lem:quadratic-upper-bound} below.
A basis at $x$ still vanishes on all nearby leaf germs, so these
spaces are locally constant.
By connectedness they coincide with $\mathcal{Q}(\mathcal{W})$.

\subsection{The ten-cell compatibility lemma}

The following compatibility statement is the key step in Bartsch's four-dimensional
argument. We give a proof adapted to the additive description of
regular webs used here.

A projective frame in $\PP^m_F$ consists of $m+2$ points of $\PP^m(F)$, any $m+1$ of which are
linearly independent.
When discussing ideals or scheme-theoretic intersections, we identify a
projective frame with the reduced closed subscheme supported on its points.

\begin{lemma}[Ten-cell compatibility]\label{lem:ten-cell-compatibility}
Let $\mathcal{W}=(\mathcal{H}_1,\ldots,\mathcal{H}_5)$ be a regular local linear
$5$-web in $\PP^4(\RR)$, and fix a leaf $1\in\mathcal{H}_1$. By
Lemma~\ref{lem:regular-sections} the other four families induce a regular linear
$4$-web on the real locus of $1\simeq\PP^3$. Let $\mathcal{P}$ be its two-dimensional Sauer space.
Then, for every sufficiently nearby leaf $1'\in\mathcal{H}_1$ with $1'\ne1$, the dual point of the
plane $1\cap1'$ lies on every quadric in $\mathcal{P}$.
\end{lemma}

\begin{proof}
Write the additive parameters of the five families as $s_1,\ldots,s_5$.
Fix $x\in 1\cap\mathcal{G}$ and let $a_i$ be the five parameters at $x$.
By continuity of intersection at a transverse tuple, choose neighbourhoods of these
leaves such that
any four leaves from distinct families in these neighbourhoods meet in a unique point
of $\mathcal{G}$.
Fix a nearby leaf $1'\ne1$ and write
\[
s_1(1')=b_1,\qquad s_1(1)=b_1+\delta,
\]
with $\delta\ne0$. Choose $b_2,\ldots,b_5$ so that
\[
b_1+\cdots+b_5=-2\delta,
\]
and, for $j=2,3,4,5$, choose leaves $j',j\in\mathcal{H}_j$ satisfying
\[
s_j(j')=b_j,\qquad s_j(j)=b_j+\delta.
\]
Take $b_j=a_j-\delta/4$ for $2\le j\le5$. Since $b_1=a_1-\delta$ and
$\sum_i a_i=0$,
the prescribed sum is $-2\delta$. For sufficiently small $|\delta|$, all the leaves,
including $5''$ below,
lie in the chosen neighbourhoods. Thus any concurrence of five such leaves from
distinct families occurs in $\mathcal{G}$.
We refer to
\[
1,\dots, 5, \quad \text{and} \quad 1',\dots, 5'
\]
as the \emph{unprimed} and \emph{primed} leaves respectively.

Whenever exactly two of the five chosen leaves are unprimed and the other three are
primed, their parameter sum is zero; hence the five hyperplanes are concurrent.
Denote the ten resulting points by
\begin{align*}
A&=1\,2\,3'\,4'\,5',
&B&=1\,3\,2'\,4'\,5',
&C&=1\,4\,2'\,3'\,5',
&D&=1\,5\,2'\,3'\,4',\\
E&=2\,3\,1'\,4'\,5',
&F&=2\,4\,1'\,3'\,5',
&G&=2\,5\,1'\,3'\,4',\\
H&=3\,4\,1'\,2'\,5',
&I&=3\,5\,1'\,2'\,4',
&K&=4\,5\,1'\,2'\,3'.
\end{align*}
Choose also $5''\in\mathcal{H}_5$ with $s_5(5'')=b_5-\delta$. The same additive
relation gives the further concurrent intersections
\[
L=1\,2\,3'\,4\,5'',\qquad
M=1\,2\,3\,4'\,5'',\qquad
N=1\,2'\,3\,4\,5''.
\]

We now perform the finite projective calculation. The six dual points of
\[
1,\ 2',\ 3',\ 4',\ 5',\ 1'
\]
form a projective frame. Indeed, neither $1,2',3',4',5'$ nor $1',2',3',4',5'$ is
concurrent, and if one of $2',3',4',5'$ is omitted, the remaining four among
$1,2',3',4',5'$ meet at one of $A,B,C,D$, which does not lie on $1'$. Hence, after a
projective change of coordinates, these six hyperplanes have coordinate vectors
\begin{align*}
1&=(1:0:0:0:0),
&2'&=(0:1:0:0:0),
&3'&=(0:0:1:0:0),\\
4'&=(0:0:0:1:0),
&5'&=(0:0:0:0:1),
&1'&=(1:1:1:1:1).
\end{align*}
Thus, in homogeneous point coordinates $(x_0:\cdots:x_4)$,
\begin{align*}
1=\{x_0=0\}, \quad 2'=\{x_1=0\},\quad 3'=\{x_2=0\},\quad 4'=\{x_3=0\},\\
5'=\{x_4=0\},\quad 1'=\{x_0+x_1+x_2+x_3+x_4=0\},
\end{align*}
and
\begin{align*}
A &= (0:1:0:0:0), & B &= (0:0:1:0:0), \\
C &= (0:0:0:1:0), & D &= (0:0:0:0:1).
\end{align*}

Solving the incidence equations for the remaining vertices gives
\begin{align*}
E &= (-e-1:1:e:0:0), & F &= (-f-1:1:0:f:0), \\
G &= (-g-1:1:0:0:g), & H &= (-h-1:0:1:h:0), \\
I &= (-\iota-1:0:1:0:\iota), & K &= (-k-1:0:0:1:k),
\end{align*}
where
\[
e,f,g,h,\iota,k\notin\{0,-1\}.
\]
For example, $E\in1'\cap4'\cap5'$, thus, $x_3=x_4=0$, and $x_0+x_1+x_2=0$.
Additionally, $E\notin2'\cup3'$ which implies $x_1,x_2 \not=0$. We may therefore
normalize $x_1=1$. Writing $x_2=e$, we conclude $x_0=-e-1$.

We now use the incidences with $A,\dots, K$ to determine the remaining hyperplanes
$2, 3, 4$, and $5$. To determine $2$, we have seen that $A, E, F$, and $G$ lie on
$2$. Write
\[
2=(a_0:a_1:a_2:a_3:a_4)
\]
as its hyperplane coordinate vector, i.e., $2:=a_0x_0+\dots+a_4x_4=0$. Since
$A\in 2$, we have $a_1=0$. After normalizing $a_0=1$, the incidences $E, F, G \in 2$
give, respectively,
\[
-(e+1)+a_2e=0, \quad -(f+1)+a_3f=0, \quad -(g+1)+a_4g=0.
\]
Hence
\[
2=\left(1:0:\frac{e+1}{e}:\frac{f+1}{f}:\frac{g+1}{g}\right).
\]
Likewise
\begin{align*}
3&=\left(1:e+1:0:\frac{h+1}{h}:\frac{\iota+1}{\iota}\right),\\
4&=\left(1:f+1:h+1:0:\frac{k+1}{k}\right),\\
5&=(1:g+1:\iota+1:k+1:0).
\end{align*}
Finally,
\begin{align*}
L&=\left(0:\frac{k+1}{k}:0:\frac{g+1}{g}f:-(f+1)\right),\\
M&=\left(0:\frac{\iota+1}{\iota}:\frac{g+1}{g}e:0:-(e+1)\right),\\
N&=\left(0:0:\frac{k+1}{k}:\frac{\iota+1}{\iota}h:-(h+1)\right).
\end{align*}

A plane in $1=\{x_0=0\}$ has equation
\[
y_1x_1+y_2x_2+y_3x_3+y_4x_4=0,
\]
so $(y_1:y_2:y_3:y_4)$ are homogeneous coordinates on $1^\vee$.
If $v_1$ is a defining vector for the leaf $1$, then
$1^\vee=\PP(V/\langle v_1\rangle)$. The complementary pairs
$(A,N)$, $(C,M)$ and $(B,L)$ define the reducible quadrics
\begin{align*}
q_0&=y_1\left(\frac{k+1}{k}y_2+
\frac{\iota+1}{\iota}h\,y_3-(h+1)y_4\right),\\
q_1&=y_3\left(\frac{\iota+1}{\iota}y_1+
\frac{g+1}{g}e\,y_2-(e+1)y_4\right),\\
q_2&=y_2\left(\frac{k+1}{k}y_1+
\frac{g+1}{g}f\,y_3-(f+1)y_4\right).
\end{align*}
Each of these vanishes at the dual points of the eight planes
\[
2,\ 2',\ 3,\ 3',\ 4,\ 4',\ 5',\ 5''.
\]
For instance, $q_0$ is the product of the equations for planes through $A$ and
through $N$; the four planes $2,3',4',5'$ pass through $A$, while $2',3,4,5''$ pass
through $N$.

The vector space of quadrics through these eight dual points is exactly
\[
\langle q_0,q_1,q_2\rangle.
\]
Indeed, a quadric through the four coordinate points corresponding to $2',3',4',5'$
contains only mixed terms. Vanishing at the dual points of $2,3,4$ imposes three
independent linear conditions on the six mixed coefficients: the three equations may
be solved successively for the coefficients of $y_2y_3$, $y_1y_3$, and $y_1y_2$,
respectively. Hence the quadrics through the first seven points form a
three-dimensional space. The three quadrics $q_0,q_1,q_2$ are linearly independent,
since the monomials $y_1y_4,y_3y_4,y_2y_4$ occur with nonzero coefficients only in
$q_0,q_1,q_2$, respectively, and all three also vanish at $5''$.
Hence the claim follows.

Every $q\in\mathcal{P}$ therefore has the form
\[
q=q_\lambda=\lambda_0q_0+\lambda_1q_1+\lambda_2q_2.
\]
Consider the plane $15=1\cap5$. Its dual point in $1^\vee$ is
\[
(15)^*_1=(g+1:\iota+1:k+1:0).
\]
A direct substitution gives
\[
q_\lambda(g+1,\iota+1,k+1,0)=(g+1)(\iota+1)(k+1)F(\lambda),
\]
where
\[
F(\lambda)=
\lambda_0\left(\frac1k+\frac h\iota\right)
+\lambda_1\left(\frac1\iota+\frac eg\right)
+\lambda_2\left(\frac1k+\frac fg\right).
\]
On the other hand,
\[
(11')^*_1=(1:1:1:1),
\]
and substituting into the same three quadrics yields
\[
q_\lambda(1,1,1,1)=F(\lambda).
\]
Since $g,\iota,k\notin\{0,-1\}$, the factor $(g+1)(\iota+1)(k+1)$ is nonzero. Every
quadric in the Sauer space $\mathcal{P}$ vanishes at $(15)^*_1$, because $15$ is a
plane of the induced $4$-web. Hence every $q\in\mathcal{P}$ also vanishes at
$(11')^*_1$. Since $1'$ was arbitrary, the result follows.
\end{proof}

\subsection{Extension from three-dimensional sections}

We state the linear-algebra convention used below. Suppose
\[
R=H_1^0\cap\cdots\cap H_r^0\subset\PP(V^*)
\]
and let $U\subset V$ be the span of the dual vectors of $H_1^0,\ldots,H_r^0$.
Then $R^\vee=\PP(V/U)$. Hyperplanes of $R$ are parametrized
by $R^\vee(\RR)$. If
\[
\rho:V\longrightarrow V/U
\]
is the quotient map and $\pi$ does not contain $R$, then
\[
[\rho](\pi^*)=(\pi\cap R)^*_R.
\]
Thus, for a quadratic form $q$ on $V/U$ and its ambient pullback
$\widetilde q=q\circ\rho$, choose $v_\pi\in V\setminus U$ representing
$\pi^*$ and use $\rho(v_\pi)$ for $(\pi\cap R)^*_R$. Then
\begin{equation}\label{eq:pullback-restriction}
\widetilde q(v_\pi)=q(\rho(v_\pi)).
\end{equation}

\begin{lemma}[Ambient extension]\label{lem:ambient-extension}
Let $d\ge3$ and let $\mathcal{W}=(\mathcal{H}_1,\ldots,\mathcal{H}_{d+1})$
be a regular local linear $(d+1)$-web in $\PP^d(\RR)$.
Let $x$ be a point in its region. For $1\le i\le d-3$, let $H_i^0$
be the leaf of $\mathcal{H}_i$ through $x$, and put
\[
R=\bigcap_{i=1}^{d-3}H_i^0\simeq\PP^3.
\]
For $d=3$ the empty intersection is the ambient space and the pullback
is the identity.
The remaining four families induce a regular $4$-web~$\mathcal{W}_R$ on $R$.
If $q\in\mathcal{Q}_x(\mathcal{W}_R)$ and~$\widetilde q$ is its ambient pullback,
then~$\widetilde q\in\mathcal{Q}_x(\mathcal{W})$.
\end{lemma}

\begin{proof}
For every sufficiently nearby leaf $\pi$ of one of the four families inducing
$\mathcal{W}_R$, Equation~\eqref{eq:pullback-restriction} gives
\[
\widetilde q(\pi^*)
=q\bigl((\pi\cap R)^*_R\bigr)=0.
\]
Now fix $i\in\{1,\ldots,d-3\}$ and put
\[
M_i=\bigcap_{\substack{1\le j\le d-3\\j\ne i}}
H_j^0\simeq\PP^4.
\]
Then $R=M_i\cap H_i^0$. On $M_i$, the family $\mathcal{H}_i$ together with the four
families inducing $\mathcal{W}_R$ forms a regular $5$-web, with $R$ as the
distinguished leaf of the~$\mathcal{H}_i$-family. Since
$q\in\mathcal{Q}_x(\mathcal{W}_R)$, after restricting the induced webs around $x$
sufficiently, we may assume that $q$ belongs to the Sauer space of the induced
$4$-web on $R$. By Lemma~\ref{lem:ten-cell-compatibility}, for every sufficiently
nearby $\pi\in\mathcal{H}_i$, $\pi\ne H_i^0$, we have
\[
q\bigl((R\cap\pi)^*_R\bigr)=0,
\]
and hence~$\widetilde q(\pi^*)=0$. For $\pi=H_i^0$, its dual vector belongs to $U$,
so $\widetilde q((H_i^0)^*)=q(0)=0$. Since there are only finitely many families, we
may choose a common neighbourhood of $x$ on which all these vanishing conditions
hold. Consequently,~$\widetilde q\in\mathcal{Q}_x(\mathcal{W})$.
\end{proof}

\subsection{The dimension of the quadratic space}

We first state the projective-frame fact used both here and in the algebraic part
of Theorem~\ref{thm:main-2}. It appears in
\cite[Lemma~5.4]{Fisher}. We include the coordinate proof for completeness.

\begin{lemma}\label{lem:projective-frame}
Let $H\simeq\PP^{d-1}$, where $d\ge3$, and let $Z\subset H$ be a projective frame.
Denote by $I_{Z/H}$ the homogeneous ideal of $Z$ in the homogeneous coordinate ring
of~$H$. Then
\[
\dim(I_{Z/H})_2=\binom d2-1.
\]
Moreover, $I_{Z/H}$ is generated by quadrics.
\end{lemma}

\begin{proof}
After a projective change of coordinates, write
\[
Z=\{e_0,\ldots,e_{d-1},u\},\qquad u=[1:\cdots:1].
\]
Let $J$ be generated by
\[
z_iz_j-z_0z_1, \qquad 0\le i<j\le d-1, \qquad (i,j)\ne(0,1).
\]
Clearly $J\subseteq I_{Z/H}$. Modulo $J$, every homogeneous polynomial of degree
$m\ge2$ is congruent to a linear combination of
\[
z_0^m,\ldots,z_{d-1}^m,\qquad z_0^{m-1}z_1.
\]
Indeed, every mixed product may first be replaced by $z_0z_1$; the relations
$z_0z_1z_r\equiv z_0^2z_1$ for $r\ge2$ and $z_0z_1^2\equiv z_0^2z_1$ then reduce
every higher mixed monomial successively to $z_0^{m-1}z_1$. If such a remainder
vanishes on $Z$, evaluation at the coordinate points kills the pure powers and
evaluation at $u$ kills the remaining mixed term. Hence $I_{Z/H}=J$, so the ideal is
generated by quadrics.

Finally, a quadric vanishing at the coordinate points has only mixed terms. Vanishing
at $u$ imposes one linear relation on the $\binom d2$ mixed coefficients, whence
\[
\dim(I_{Z/H})_2=\binom d2-1.
\]
\end{proof}

\begin{lemma}[Universal upper bound]\label{lem:quadratic-upper-bound}
Let $d\ge2$, and let $\mathcal{W}$ be a local linear $(d+1)$-web in
$\PP^d(\RR)$. Then
\[
\dim\mathcal{Q}(\mathcal{W})\le\binom d2-1,
\]
where for $d=2$ the right-hand side is understood to be $0$.
\end{lemma}

\begin{proof}
Choose a point $x$ in the web region, let $P_i$ be the leaf of the $i$th family
through $x$, and put
\[
p_i=P_i^*,\qquad Z=\{p_1,\ldots,p_{d+1}\}\subset H:=x^*.
\]
Then $Z$ is a projective frame in $H\simeq\PP^{d-1}$. Restriction gives
\[
\res_H:\mathcal{Q}(\mathcal{W})\longrightarrow(I_{Z/H})_2.
\]
This map is injective. Indeed, if $q|_H=0$, then $q=\ell_HL$. Along the dual germ of
the $i$th family, every nearby point other than $p_i$ lies outside $H$, since $P_i$
is the unique leaf of $\mathcal{H}_i$ through $x$. Since $q$ vanishes on that germ,
$L$ vanishes there and hence also at $p_i$. Thus $L$ vanishes on the projective frame
$Z$, so $L=c\ell_H$. Evaluating $q=c\ell_H^2$ at any nearby dual leaf point outside
$H$ gives $c=0$, and hence $q=0$. Thus $\res_H$ is injective.

For $d\ge3$, Lemma~\ref{lem:projective-frame} therefore yields
\[
\dim\mathcal{Q}(\mathcal{W})\le\dim(I_{Z/H})_2=\binom d2-1.
\]
For $d=2$, three distinct points of $H\simeq\PP^1$ impose three zeros on a quadratic
form, so $(I_{Z/H})_2=0$. The same argument applies to the germ space
$\mathcal{Q}_x(\mathcal{W})$, giving
\[
\dim\mathcal{Q}_x(\mathcal{W})\leq\binom d2-1.
\]
\end{proof}

For $m\ge3$, with the same empty-intersection convention, we call a subspace
\[
S=H_1^0\cap\cdots\cap H_{m-3}^0\simeq\PP^3
\]
obtained by fixing leaves from distinct families of a regular $(m+1)$-web on $\PP^m(\RR)$
with region $\mathcal{G}$, a \emph{three-dimensional section} if
$S\cap\mathcal{G}\neq\varnothing$. For $m=3$ the induced web is the original web. For $m>3$,
Lemma~\ref{lem:regular-sections} with $r=m-3$ gives a regular $4$-web
locally on $S\cap\mathcal{G}$ from the four remaining families. In either
case its Sauer quadrics may be pulled back to the ambient dual space. Successive pullbacks agree with
the direct pullback.

\begin{theorem}[Bartsch--Sauer]\label{thm:Bartsch-Sauer}
Let $d\ge3$, and let $\mathcal{W}$ be a regular local linear $(d+1)$-web in $\PP^d(\RR)$.
Then
\[
\dim\mathcal{Q}(\mathcal{W})=\binom d2-1.
\]
Moreover, $\mathcal{Q}(\mathcal{W})$ is spanned by ambient lifts of Sauer quadrics
arising from three-dimensional sections of $\mathcal{W}$.
\end{theorem}

\begin{proof}
We prove by induction on $d$ that, for every point
$x$ in the web region,
\[
\dim\mathcal{Q}_x(\mathcal{W})=\binom d2-1,
\]
and that $\mathcal{Q}_x(\mathcal{W})$ is spanned by ambient lifts of Sauer quadrics
arising from three-dimensional sections through $x$. The case $d=3$ follows by
applying Sauer's theorem (Theorem~\ref{thm:Sauer}) to sufficiently small restrictions around $x$. Assume
$d\ge4$ and the result in smaller dimensions.

Fix a point $x$ in the region of $\mathcal{W}$, and choose leaves
$P_1,\ldots,P_{d+1}$ from the $d+1$ families through $x$. Put
\[
R=P_5\cap\cdots\cap P_{d+1}\simeq\PP^3.
\]
The first four families induce a regular $4$-web $\mathcal{W}_R$ on $R$.
Choose $0\ne q\in\mathcal{Q}_x(\mathcal{W}_R)$. Now replace $P_4$ by a sufficiently
nearby leaf of the fourth family not passing through $x$. The perturbation is chosen
sufficiently small that $q$ still vanishes at the dual point of~$P_4\cap R$.

Since the remaining $d$ leaves are independent and pass through $x$, the dual points
\[
e_i=P_i^*,\qquad i=1,\ldots,d+1,
\]
have representatives forming a basis of $V$.

Choose homogeneous coordinates $(z_0:\cdots:z_d)$ in which $e_i$ is the $(i-1)$st
coordinate point. Since $q$ vanishes at the four coordinate points of $R^\vee$, we may
write
\[
q=\sum_{0\le r<s\le3}a_{rs}z_rz_s.
\]
The hyperplane in $R^\vee$ dual to $x$ is given by $z_3=0$. By the injectivity argument
in Lemma~\ref{lem:quadratic-upper-bound}, the restriction of $q$ to this hyperplane
is nonzero. Hence at least one of $a_{01},a_{02},a_{12}$ is nonzero. After
relabelling the first three families, we may therefore assume that~$a_{01}\ne0$.

For $i=1,2$, let $\mathcal{W}_i$ be the regular $d$-web induced on
$P_i\simeq\PP^{d-1}$, let
\[
\rho_i:V\longrightarrow V/\langle v_i\rangle
\]
be the quotient map corresponding to $e_i=[v_i]$, and set
\[
A_i=\{q_i\circ\rho_i:q_i\in\mathcal{Q}_x(\mathcal{W}_i)\}.
\]
By induction,
\[
\dim A_i=\binom{d-1}{2}-1.
\]
The inductive spanning statement and Lemma~\ref{lem:ambient-extension} show that
every such pullback vanishes on the germ of the ambient web at $x$;
hence~$A_i\subseteq\mathcal{Q}_x(\mathcal{W})$.

Let
\[
P_{12}=P_1\cap P_2\simeq\PP^{d-2}
\]
and let $\mathcal{W}_{12}$ be the induced web. We claim that
\begin{equation}\label{eq:A-intersection}
A_1\cap A_2=\rho_{12}^*\mathcal{Q}_x(\mathcal{W}_{12}),
\end{equation}
where $\rho_{12}:V\to V/\langle v_1,v_2\rangle$ and, when $d=4$, the right-hand side
is zero. Indeed, a form $Q\in A_1\cap A_2$ is independent of both $z_0$ and $z_1$, so
$Q=Q_{12}\circ\rho_{12}$ for a unique quadratic form $Q_{12}$ on $P_{12}^\vee$. For
every sufficiently nearby leaf $\pi$ of one of the remaining families,
\[
0=Q(\pi^*)=Q_{12}\bigl((P_{12}\cap\pi)^*_{P_{12}}\bigr),
\]
so $Q_{12}\in\mathcal{Q}_x(\mathcal{W}_{12})$. This proves one inclusion. If $d=4$,
Lemma~\ref{lem:quadratic-upper-bound} gives $\mathcal{Q}_x(\mathcal{W}_{12})=0$. If
$d\ge5$, the inductive spanning statement expresses every element of
$\mathcal{Q}_x(\mathcal{W}_{12})$ as a combination of Sauer quadrics from
three-dimensional sections of $P_{12}$ through $x$. Each such section is also a
three-dimensional section inside both $P_1$ and $P_2$;
Lemma~\ref{lem:ambient-extension} therefore places its ambient pullback in both $A_1$
and $A_2$. This proves~\eqref{eq:A-intersection}.

Set
\[
\beta_m=\binom m2-1\qquad(m\ge2),
\]
so that $\beta_2=0$. By~\eqref{eq:A-intersection},
\[
\dim A_1=\dim A_2=\beta_{d-1},\qquad
\dim(A_1\cap A_2)=\beta_{d-2}.
\]
Hence
\[
\dim(A_1+A_2)=2\beta_{d-1}-\beta_{d-2}=\binom d2-2.
\]

Let $\widetilde q$ be the ambient pullback of the Sauer quadric $q$ on $R$. By
Lemma~\ref{lem:ambient-extension},
\[
\widetilde q\in\mathcal{Q}_x(\mathcal{W}).
\]
Its $z_0z_1$-coefficient is $a_{01}\ne0$, whereas every element of $A_1+A_2$ has zero
$z_0z_1$-coefficient. Thus~$\widetilde q\notin A_1+A_2$, and therefore
\[
\dim\mathcal{Q}_x(\mathcal{W})\ge\binom d2-1.
\]
The opposite inequality is Lemma~\ref{lem:quadratic-upper-bound}, so equality holds.

Finally, let $\mathcal{S}$ be the span of all ambient lifts of Sauer quadrics from
three-dimensional sections of $\mathcal{W}$ through $x$. The construction gives
\[
A_1+A_2\subseteq\mathcal{S},
\qquad
\widetilde q\in\mathcal{S}.
\]
Hence $\dim\mathcal{S}\ge\binom d2-1$. Since
$\mathcal{S}\subseteq\mathcal{Q}_x(\mathcal{W})$ and the latter has this dimension,
$\mathcal{S}=\mathcal{Q}_x(\mathcal{W})$. This completes the induction.

It remains to pass from the germ formulation to the whole local web. By
finite-dimensionality, there is a neighbourhood of $x$ on which every element of
$\mathcal{Q}_x(\mathcal{W})$ vanishes on the dual leaf points. Hence, for every
sufficiently nearby point $y$, we have
\[
\mathcal{Q}_x(\mathcal{W})
\subseteq\mathcal{Q}_y(\mathcal{W}).
\]
Since both spaces have dimension $\binom d2-1$, equality holds.

Thus the space $\mathcal{Q}_x(\mathcal{W})$ is locally constant. By connectedness of
the web region, it is independent of $x$. Consequently,
\[
\mathcal{Q}(\mathcal{W})=\mathcal{Q}_x(\mathcal{W})
\]
for every point $x$ in the web region. Moreover, the germ-level ambient extension
lemma (Lemma~\ref{lem:ambient-extension}) applied at a point of any three-dimensional
section shows that its lifted Sauer quadrics belong to this common quadratic space.
The inductive spanning statement therefore also holds for the whole local web.
\end{proof}

We conclude with the algebraic step that will be used in Theorem~\ref{thm:main-2}.

\begin{lemma}[Frame-section criterion]\label{lem:frame-section-criterion}
Let $d\ge3$, and let~$\Gamma\subset\PP^d_{\RR}$ be a reduced nondegenerate
curve, let $H$ be a hyperplane containing no irreducible component of $\Gamma$, and
suppose that
\[
Z=\{p_1,\ldots,p_{d+1}\}\subset\Gamma\cap H
\]
is a projective frame in $H$. If there is a vector space
$\mathcal{V}\subseteq I_\Gamma(2)$ of dimension $\binom d2-1$, then $\Gamma\cap H=Z$
scheme-theoretically,
\[
\deg\Gamma=d+1,\quad \text{and} \quad I_\Gamma(2)=\mathcal{V}.
\]
\end{lemma}

\begin{proof}
Restriction gives
\[
\res_H:\mathcal{V}\longrightarrow(I_{Z/H})_2.
\]
It is injective. Indeed, if $q|_H=0$, then $q=\ell_HL$. Since $q$ vanishes on every
irreducible component of $\Gamma$ and no component lies in $H$, the linear form $L$
vanishes on every component. Nondegeneracy of $\Gamma$ therefore gives $L=0$.

By Lemma~\ref{lem:projective-frame}, source and target have the same dimension, so
\[
\res_H(\mathcal{V})=(I_{Z/H})_2.
\]
The ideal $I_{Z/H}$ is generated by these quadrics, all of which vanish on the scheme
$\Gamma\cap H$. Hence
\[
I_{Z/H}\subseteq I_{\Gamma\cap H/H},
\]
so $\Gamma\cap H\subseteq Z$ scheme-theoretically. The reverse inclusion holds
because the distinct points of $Z$ lie on $\Gamma\cap H$. Thus $\Gamma\cap H=Z$
scheme-theoretically, and
\[
\deg\Gamma=\length(\Gamma\cap H)=d+1.
\]

The same divisibility argument shows that restriction
\[
I_\Gamma(2)\longrightarrow(I_{Z/H})_2
\]
is injective. Therefore
\[
\dim I_\Gamma(2)\le\binom d2-1.
\]
Since $\mathcal{V}\subseteq I_\Gamma(2)$ already has this dimension, equality holds
and $I_\Gamma(2)=\mathcal{V}$.
\end{proof}

\subsection{Proof of Theorem~\ref{thm:main-2}}

After shrinking the parameter intervals if necessary, work in a sufficiently small dual
region and let $\mathcal{W}$ be the dual regular $(d+1)$-web.
Let $U$ be this dual region. For each $i$ keep only the interval $u_i(U)$ and the
arc $\delta_i(u_i(U))$,
and take as our open family the hyperplanes with dual point in $U$.
We may reparametrize these arcs on a common interval containing zero.
By Theorem~\ref{thm:Bartsch-Sauer},
\[
\dim\mathcal{Q}(\mathcal{W})=\binom d2-1.
\]
Put $\mathcal{V}=\mathcal{Q}(\mathcal{W})$. If $p\in\bar\delta_i$, then $p^*$ is a leaf
of the $i$th dual family; hence every $q\in\mathcal{V}$ satisfies
\[
q(p)=q\bigl((p^*)^*\bigr)=0.
\]
Thus all the curve segments are contained in $X(\RR)$, where $X$ is the common zero scheme
\[
X:=V(\mathcal{V})\subset\PP^d_{\RR}.
\]

Choose a hyperplane $H$ from the standard system and write
\[
\{p_i\}=H\cap\bar\delta_i,
\qquad
Z=\{p_1,\ldots,p_{d+1}\}\subset H.
\]
Then $Z$ is a projective frame in $H$. As in the proof of
Lemma~\ref{lem:quadratic-upper-bound}, restriction gives an injective map
\[
\res_H:\mathcal{V}\longrightarrow(I_{Z/H})_2.
\]
By Theorem~\ref{thm:Bartsch-Sauer} and Lemma~\ref{lem:projective-frame}, the source and
target have the same dimension. Hence
\[
\res_H(\mathcal{V})=(I_{Z/H})_2.
\]
Since $I_{Z/H}$ is generated by quadrics, the common zero scheme of the restrictions of
the forms in $\mathcal{V}$ is exactly $Z$. Equivalently,
\[
X\cap H=Z
\]
scheme-theoretically.

It follows that $X$ has no irreducible component of dimension at least two. Indeed, if
$Y\subset X$ were such a component, then the projective dimension theorem would give
\[
\dim(Y\cap H)\ge\dim Y-1\ge1,
\]
contrary to $X\cap H=Z$. Thus $\dim X\le1$.

Let $\Gamma$ be the reduced union of the one-dimensional irreducible components of $X$.
Since $\bar\delta_i$ is the image of an open interval under an injective continuous
map, none of its points is isolated in $\bar\delta_i$, and hence none is isolated in
$X(\RR)$. Since $\dim X\le1$, it follows that $\bar\delta_i$ is contained in the union of
the one-dimensional irreducible components of $X$; hence
\[
\bar\delta_1\cup\cdots\cup\bar\delta_{d+1}\subset\Gamma(\RR).
\]
In particular, $Z\subset\Gamma\cap H$. Since $X\cap H$ is zero-dimensional, $H$
contains no irreducible component of $\Gamma$.

The curve $\Gamma$ is nondegenerate. Indeed, if $\Gamma\subset H'$
for some hyperplane $H'$, then
\[
Z\subset H\cap H'.
\]
Since $Z$ spans $H$, this forces $H=H'$. But each $\bar\delta_i$ meets $H$ in exactly
one point, so $\Gamma\not\subset H$, a contradiction. Finally, because
$\Gamma\subset X$, every form in $\mathcal{V}$ vanishes on $\Gamma$, and therefore
\[
\mathcal{V}\subseteq I_\Gamma(2).
\]

Lemma~\ref{lem:frame-section-criterion} now applies and gives
\[
\deg\Gamma=d+1,
\qquad
I_\Gamma(2)=\mathcal{V},
\qquad
\dim I_\Gamma(2)=\binom d2-1.
\]

This completes the proof of Theorem~\ref{thm:main-2}.

\section{A connectedness criterion for curves of degree \texorpdfstring{$d+1$}{d+1}}\label{sec:connectedness}

From this point through the end of Section~\ref{sec:structure-theorem}, we work over
$\CC$. If $C_{\RR}\subset\PP^d_{\RR}$ is a real algebraic
curve arising from the preceding sections, we apply the results below to its projective
complexification
\[
C=(C_{\RR})_{\CC}\subset\PP^d_{\CC},
\]
and similarly for its linear subspaces and hyperplane sections. We suppress the
subscript $\CC$ when no confusion can arise. Complexification preserves degree and
nondegeneracy, and
\[
I_C(2)
=
I_{C_{\RR}}(2)\otimes_{\RR}\CC.
\]
In particular,
\[
\dim_{\CC}I_C(2)
=
\dim_{\RR}I_{C_{\RR}}(2).
\]
Moreover, scheme-theoretic hyperplane sections commute with
complexification.
Over $\CC$ we identify closed points with $\CC$-rational points.

The purpose of this section is to establish the connectedness statement needed for the
classification in the next section. Let $C \subset \PP^{d}$ be a reduced,
nondegenerate curve of degree $d+1$ that lies on $\binom{d}{2}-1$ linearly independent
quadrics. We prove that $C$ is connected if a proper hyperplane section consists
of a projective frame.
In our application, Definition~\ref{def:standard-system}(\ref{cond:second}) supplies
the frame.
Theorems~\ref{thm:Bartsch-Sauer} and~\ref{thm:main-2} give the quadrics and the degree.
Since $\deg C=d+1$, the frame exhausts the section. The quadrics containing $C$,
together with this special hyperplane section, then yield
\[
H^{0}(C,\mathcal{O}_{C}) \cong \CC,
\]
and hence the connectedness of $C$.

This result provides the link between the group-theoretic description of
cohyperplanarity obtained in the preceding sections and the algebro-geometric analysis
carried out in the next section. In particular, connectedness allows us to apply
Theorem~\ref{thm:connected-curve} to bound the Castelnuovo-Mumford regularity of $C$.
Combining this bound with $\deg C=d+1$ and the dimension of the space of quadrics
containing $C$, we compute the Hilbert polynomial of $C$ and prove that $p_{a}(C)=1$;
see Lemma~\ref{lem:arithmetic-genus}. These facts are then used to prove the structural
classification in Theorem~\ref{thm:structure-of-curves}.

\paragraph{Notation:}

For a sheaf $\mathcal{F}$ on a projective scheme $X$, we denote by
\[
H^0(X,\mathcal{F})=\Gamma(X,\mathcal{F})
\]
the space of global sections of $\mathcal{F}$. When $\mathcal{F}$ is a sheaf of
$\mathcal{O}_X$-modules, this is a $\CC$-vector space. In particular,
$H^0(C,\mathcal{O}_C)$ is the ring of global regular functions on $C$, viewed also as a
$\CC$-vector space.

For a closed subscheme $X\subseteq Y$, we denote by $\mathcal{I}_{X/Y}$ its ideal sheaf
in $Y$. When $Y$ is clear from the context, we simply write $\mathcal{I}_X$. We write
\[
h^i(Y,\mathcal{F})=\dim_{\CC}H^i(Y,\mathcal{F})
\]
for a coherent sheaf $\mathcal{F}$ on $Y$.

For a closed subscheme $Z\subseteq H$, let $\mathcal{I}_{Z/H}$ be its ideal sheaf
and $I_{Z/H}$ its saturated homogeneous ideal. Thus
\[
H^0\bigl(H,\mathcal{I}_{Z/H}(m)\bigr)=(I_{Z/H})_m\qquad\text{for }m\ge0.
\]
We recall that a short exact sequence of sheaves
\[
0\longrightarrow \mathcal{F}'
\longrightarrow \mathcal{F}
\longrightarrow \mathcal{F}''
\longrightarrow 0
\]
on a projective scheme \(X\) induces a long exact sequence of cohomology groups
\[
\begin{aligned}
0\longrightarrow H^0(X,\mathcal{F}')
&\longrightarrow H^0(X,\mathcal{F})
\longrightarrow H^0(X,\mathcal{F}'')\\
&\longrightarrow H^1(X,\mathcal{F}')
\longrightarrow H^1(X,\mathcal{F})
\longrightarrow H^1(X,\mathcal{F}'')
\longrightarrow\cdots.
\end{aligned}
\]
We shall repeatedly use the exactness of this sequence.
See~\cite[Chapter~III, Section~2]{Hartshorne}.

\begin{lemma}[Main connectedness lemma]\label{lem:connectedness}
Let $d\ge 3$, and let $C \subset \PP^d$ be a reduced, nondegenerate curve of degree
$d+1$. Assume that:
\begin{enumerate}
\item there exists a hyperplane $H\subset \PP^d_{\CC}$, containing no
  irreducible component of~$C$, such that
  \[
    Z=C\cap H=\{p_1,\ldots,p_{d+1}\}
  \]
  is a reduced projective frame in $H\simeq \PP^{d-1};$
\item
  \[
    h^0\bigl(\PP^d, \mathcal{I}_C(2)\bigr) \ge \binom{d}{2}-1.
  \]
\end{enumerate}
Then
\[
H^0(C, \mathcal{O}_C)=\CC.
\]
In particular, \(C\) is connected.
\end{lemma}
We first explain why $H^0(C, \mathcal{O}_C)=\CC$ implies that $C$ is connected.
Suppose, for contradiction, that $C$ is disconnected. Then there exists a decomposition
\[
C= C_1 \sqcup C_2,
\]
where $C_1$ and $C_2$ are nonempty subsets that are both open and closed in $C$.
Define~$e \in H^0(C, \mathcal{O}_C)$ by
\[
e|_{C_1}=0, \qquad e|_{C_2}=1.
\]
This is a global regular function, since it is regular on the two open subsets $C_1$
and $C_2$, and these local functions agree on the intersection
$C_1 \cap C_2 =\emptyset$.

Moreover, $e^2=e$. Obviously, $e$ is not constant. On the other hand, if
\[
H^0(C, \mathcal{O}_C)=\CC,
\]
then every global regular function on $C$ is constant. Thus $e$ must equal some scalar
$a \in \CC$. The relation $e^2=e$ then gives us~$a^2=a$. Hence, $a=0$ or $a=1$. This is
a contradiction.

We now explain how the first hypothesis of
Lemma~\ref{lem:connectedness} arises in our application.
Let $C_{\RR}$ be the real curve obtained in Theorem~\ref{thm:main-2}, and let
$C=(C_{\RR})_{\CC}$. The real local branches of $C_{\RR}$ obtained in the preceding
section form a standard system. Hence, for every real hyperplane $H$ in the
corresponding open family, there are distinct real points
\[
p_i\in C_{\RR}(\RR),\qquad i=1,\ldots,d+1,
\]
such that $p_1,\ldots,p_{d+1}\in H(\RR)$ and any $d$ of them span $H$. After
complexification, the same points form a projective frame in $H_{\CC}$.
In the next paragraph we write $H$ for $H_{\CC}$.

Choose $H$ so that it contains no irreducible component of $C$. Since $\deg C=d+1$, the
scheme-theoretic hyperplane section $C\cap H$ has length $d+1$. It already contains the
$d+1$ distinct points $p_1,\ldots,p_{d+1}$, and therefore
\[
C\cap H=\{p_1,\ldots,p_{d+1}\}
\]
scheme-theoretically. In particular, $C\cap H$ is reduced and these points form a
projective frame in $H$.

The idea behind the following lifting lemma appears in the proof of
\cite[Proposition~5.3]{Fisher} for genus-one normal curves and rational nodal
curves. Here we formulate the lifting argument without assuming that $C$ is
irreducible or connected.

\begin{lemma}\label{lem:lifting}
Let $C\subset\PP^d$ be a closed subscheme, let $H\subset\PP^d$ be a hyperplane
containing no irreducible component of $C$, and put $Z=C\cap H$. Assume that the
homogeneous ideal $I_{Z/H}$ is generated by quadrics and that
\[
H^0\bigl(\PP^d,\mathcal{I}_C(2)\bigr) \longrightarrow
H^0\bigl(H,\mathcal{I}_{Z/H}(2)\bigr)
\]
is surjective. Then, for every $m\ge2$, the restriction map
\[
H^0\bigl(\PP^d,\mathcal{I}_C(m)\bigr) \longrightarrow H^0\bigl(H,
\mathcal{I}_{Z/H}(m)\bigr)
\]
is surjective.
\end{lemma}

\begin{proof}
Let $F\in H^0(H, \mathcal{I}_{Z/H}(m))$. Since $I_{Z/H}$ is generated by
quadrics, write
\[
F=\sum_j q_ja_j,
\]
where $q_j\in H^0(H, \mathcal{I}_{Z/H}(2))$ and $a_j$ has degree $m-2$. Lift each
$q_j$ to a quadric $Q_j\in H^0(\PP^d, \mathcal{I}_C(2))$, and lift each $a_j$ to a
form $A_j$ on $\PP^d$. Then $\sum_jQ_jA_j$ vanishes on $C$ and restricts to $F$ on
$H$.
\end{proof}

\begin{lemma}\label{lem:cohomology}
Let $C\subset\PP^d$ be a nonempty, reduced, nondegenerate projective curve, and let
$H$ be a hyperplane containing no irreducible component of~$C$, and put $Z=C\cap H$.
Assume that, for every $m\ge2$, the restriction map
\[
H^0\bigl(\PP^d, \mathcal{I}_C(m)\bigr) \longrightarrow
H^0\bigl(H,\mathcal{I}_{Z/H}(m)\bigr)
\]
is surjective. Additionally, assume $Z$ spans $H$. Then
\[
H^1\bigl(\PP^d, \mathcal{I}_C\bigr)=0,
\]
and consequently
\[
H^0(C, \mathcal{O}_C)=\CC.
\]
\end{lemma}

\begin{proof}
Let $\ell=0$ be the equation of $H$. For every integer $m$ there is an exact sequence
\[
0\longrightarrow \mathcal{I}_C(m-1) \xrightarrow{\cdot\ell} \mathcal{I}_C(m)
\longrightarrow \mathcal{I}_{Z/H}(m)\longrightarrow 0.
\]
The associated cohomology sequence contains
\[
H^0(\PP^d,\mathcal{I}_C(m))\longrightarrow H^0(H,\mathcal{I}_{Z/H}(m))
\longrightarrow H^1(\PP^d,\mathcal{I}_C(m-1)) \longrightarrow H^1(\PP^d,
\mathcal{I}_C(m)).
\]
By the assumption for $m\ge2$, the first map is surjective.
Exactness implies that the map
\[
H^1(\PP^d, \mathcal{I}_C(m-1))\hookrightarrow H^1(\PP^d, \mathcal{I}_C(m))
\]
is injective. Thus
\[
H^1(\PP^d, \mathcal{I}_C(1))\hookrightarrow H^1(\PP^d, \mathcal{I}_C(2))
\hookrightarrow\cdots.
\]
By Serre vanishing~\cite[Chapter~III, Theorem~5.2]{Hartshorne}, there exists an
integer \(n_0\) such that
\[
H^1\bigl(\PP^d,\mathcal{I}_C(n)\bigr)=0
\qquad\text{for every } n\geq n_0.
\]
Therefore
\begin{equation}\label{eq:Serre}
H^1(\PP^d, \mathcal{I}_C(1))=0.
\end{equation}
Applying the same exact sequence with $m=1$, we obtain
\[
H^0(H,\mathcal{I}_{Z/H}(1))\longrightarrow H^1(\PP^d, \mathcal{I}_C)
\longrightarrow H^1(\PP^d, \mathcal{I}_C(1)).
\]
Since $Z$ spans $H$, it is not contained in any hyperplane of $H$. Therefore, no
nonzero linear form on $H$ vanishes on all of $Z$, and hence, the first group is
zero; the last group is zero by \eqref{eq:Serre}. Hence
\begin{equation}\label{eq:first-cohomology}
H^1(\PP^d, \mathcal{I}_C)=0.
\end{equation}
Finally, from
\[
0\longrightarrow \mathcal{I}_C\longrightarrow \mathcal{O}_{\PP^d} \longrightarrow
\mathcal{O}_C\longrightarrow 0
\]
we get
\[
0\longrightarrow H^0(\PP^d, \mathcal{I}_C) \longrightarrow H^0(\PP^d,
\mathcal{O}_{\PP^d}) \longrightarrow H^0(C,\mathcal{O}_C) \longrightarrow
H^1(\PP^d, \mathcal{I}_C).
\]
The first group is zero because $C$ is nonempty, the middle group is $\CC$, and the
final group is zero by \eqref{eq:first-cohomology}. Therefore
\[
H^0(C, \mathcal{O}_C)=\CC.
\]
\end{proof}

\subsection{Proof of Lemma~\ref{lem:connectedness}}

\begin{proof}
Let $Z=C\cap H$. By Lemma~\ref{lem:projective-frame},
\[
\dim (I_{Z/H})_2= \binom{d}{2} - 1,
\]
and $I_{Z/H}$ is generated by quadrics. Since $I_{Z/H}$ is saturated,
\[
h^0\bigl(H,\mathcal{I}_{Z/H}(2)\bigr)=\dim (I_{Z/H})_2
=\binom{d}{2}-1.
\]
Consider the restriction map
\[
\rho_2:H^0\bigl(\PP^d, \mathcal{I}_C(2)\bigr) \longrightarrow H^0\bigl(H,
\mathcal{I}_{Z/H}(2)\bigr).
\]
It is injective. Indeed, if a quadric $Q$ containing $C$ restricts to zero on $H$,
then $Q=\ell L$, where $\ell=0$ is the equation of $H$ and $L$ is linear. Since $H$
contains no irreducible component of $C$, the form $\ell$ does not vanish identically
on any irreducible component of $C$. As $C$ is reduced and $\ell L$ vanishes on $C$,
it follows that $L$ vanishes on every irreducible component of $C$. Hence $L$
vanishes on $C$. Since $C$ is nondegenerate, we have $L=0$, and therefore $Q=0$.

By assumption, the source has dimension at least~$\binom{d}{2}-1$, whereas
Lemma~\ref{lem:projective-frame} shows that the target has dimension
exactly~$\binom{d}{2}-1$. Since $\rho_2$ is injective, the dimension of the source is
at most the dimension of the target. It follows that both spaces have dimension
$\binom{d}{2}-1$, and hence $\rho_2$ is an isomorphism. Lemma~\ref{lem:lifting} now
shows that restriction is surjective in every degree $m\ge2$. Since a projective
frame spans $H$, Lemma~\ref{lem:cohomology} gives
\[
H^0(C, \mathcal{O}_C)=\CC.
\]
As explained above, this implies that $C$ is connected.
\end{proof}

\section{Structure of minimal curves of arithmetic genus one}\label{sec:structure-theorem}

Throughout this section we work over $\CC$. We study the structure of curves that are
minimal of arithmetic genus one in the sense of Definition~\ref{def:minimal-genus-one}.

The main result of this section is the following structural classification.

\begin{theorem}\label{thm:structure-of-curves}
Let $C\subset\PP^d_{\CC}$ be a reduced nondegenerate curve of degree $d+1$, and
suppose that $C$ is minimal of arithmetic genus one. Write
\[
C=C_1\cup\cdots\cup C_k
\]
for the decomposition of $C$ into its irreducible components. If $C$ is reducible,
then every $C_i$ is a rational normal curve in its linear span, and one of the
following two alternatives holds:
\begin{enumerate}
\item All components $C_1,\ldots,C_k$ pass through one common point $p$, and this
  common point is the only intersection between distinct components. The tangent
  lines $T_pC_1,\ldots,T_pC_k$ are linearly dependent in $T_p\PP^d$, but every proper
  subset of them is linearly independent.

\item There exists a circular ordering of the components $C_1,\ldots,C_k$ such that
  consecutive components meet in distinct points and no other intersections occur.
\end{enumerate}
In the case $k=2$, the second alternative means that the two components meet in two
distinct points.
\end{theorem}
We call tangent lines in $T_p\PP^d$ linearly independent if choosing one nonzero
vector on each line gives a linearly independent family.
When the curve in our application is in the cyclic case and all of its components are
lines, it is a N\'eron $(d+1)$-gon; see, for example,
Fisher~\cite[Definition~3.1]{FisherSecant}.

In our application, the curve arising from the preceding sections is connected, has
degree $d+1$, spans $\PP^d$, and lies on the extremal number of independent quadrics.
In the proof of Theorem~\ref{thm:main-3}, degree-span minimality follows from the
frame section.
A proper connected subcurve of degree $e\le d$ meets the section in $e$ independent
points, so its span has dimension at least $e$. We therefore organize the argument in
three steps. First, we establish the equivalence between the numerical quadratic
condition and arithmetic genus one. Second, we relate degree-span minimality to
minimality of arithmetic genus one and establish an equivalent formulation in terms of
$2$-connectedness. Finally, we prove Theorem~\ref{thm:structure-of-curves} using the
normalization formula and the local delta invariants.

We shall also use the standard notion of $2$-connectedness. If $C=A\cup B$ is a
partition of the irreducible components of a reduced curve into
two nonempty subcurves, we write
\[
\length_C(A\cap B)
=
\sum_{p\in A\cap B}
\dim_{\CC}
\frac{\mathcal{O}_{C,p}}{\mathcal{I}_{A,p}+\mathcal{I}_{B,p}}.
\]
This length is the sum of the local lengths of the scheme-theoretic intersection
$A\cap B$. If the intersection is reduced, it equals the
number of intersection points.

\begin{definition}\label{def:2-connected}
A reduced curve $C$ is \emph{$2$-connected} if
\[
\length_C(A\cap B)\ge2
\]
for every partition $C=A\cup B$ into two nonempty unions of irreducible components.
\end{definition}

\subsection{From quadrics to arithmetic genus one}

To apply Theorem~\ref{thm:structure-of-curves} to the curve obtained in the preceding
sections, we first show that the numerical quadratic condition forces arithmetic genus
one. We begin with an elementary saturation fact, which is also used in
Section~\ref{sec:connectedness}.

\begin{lemma}\label{lem:saturated-ideal}
Let $V\subset\PP^d$ be a projective algebraic set. Then its homogeneous vanishing
ideal $I(V)$ is saturated with respect to the irrelevant ideal
$\mathfrak{m}=(x_0,\ldots,x_d)$.
\end{lemma}

\begin{proof}
Since the saturation of a homogeneous ideal is homogeneous, it suffices to
consider a homogeneous element $f$ of the saturation of $I(V)$. Thus there exists
$N>0$ such that
\[
\mathfrak{m}^Nf\subset I(V).
\]
Let $q=[a_0:\cdots:a_d]\in V$, and choose $i$ with $a_i\ne0$. Since $x_i^Nf\in I(V)$,
\[
a_i^Nf(q)=0.
\]
Hence $f(q)=0$. Since this holds for every $q\in V$, we have $f\in I(V)$. Thus $I(V)$
is saturated.
\end{proof}

We recall some standard notation and facts about Hilbert functions, local cohomology,
and Castelnuovo--Mumford regularity. For more details,
see~\cite[Section~4]{Eisenbud}.

Let $S=\CC[x_0,\dots,x_d]$ be the homogeneous coordinate ring of projective space
$\PP^d$, and let $\mathfrak{m}=(x_0,\dots,x_d)$ be the irrelevant maximal ideal. If $C$
is a projective curve with saturated homogeneous ideal $I_C$, we write $M=S/I_C$ for
its homogeneous coordinate ring.

The \emph{Hilbert function} $H_M$ of $M$ is
\[
H_M(n)=\dim_{\CC} M_n.
\]
For all sufficiently large $n$, this agrees with a polynomial $P_M(n)$, called
the \emph{Hilbert polynomial} of $M$. If $C$ is a projective curve, then
\[
P_M(n) = \deg(C)n + 1 - p_a(C),
\]
where $p_a(C)$ is the arithmetic genus of $C$. Thus, once $P_M(n)$ is known, the
arithmetic genus is determined by the constant term.

We use local cohomology with respect to the irrelevant ideal $\mathfrak{m}$. The zeroth
local cohomology module \cite[see Appendix~1 A1A]{Eisenbud} is
\begin{equation}\label{eq:local-cohomology}
H_{\mathfrak{m}}^0(M)=\left\{x \in M: \text{there exists } k\in \NN \text{ such that
} \mathfrak{m}^kx=0 \right\}.
\end{equation}
The module $H^0_{\mathfrak{m}}(M)$ consists of the elements of $M$ that become zero
after multiplication by all forms of sufficiently large degree.
The higher local cohomology modules $H^i_{\mathfrak{m}}(M)$, for $i\geq 1$, are
higher-order versions of this construction. For our purposes, we only need two standard
facts about them: they are graded modules, and their graded pieces control the
difference between the Hilbert function and the Hilbert polynomial.

We shall use the following cohomological characterization of
\emph{Castelnuovo--Mumford regularity}, see \cite[Theorem $4.3$]{Eisenbud}. For a
nonzero finitely generated graded $S$-module $M$, $\reg(M)$ is the least integer
$r$ such that
\[
H^i_{\mathfrak{m}}(M)_n = 0 \qquad \text{whenever} \qquad n+i>r.
\]
Equivalently,
\[
\reg(M)=\max\left\{ n+i \;:\; i\geq 0,\; n\in\ZZ,\; H^i_{\mathfrak{m}}(M)_n\neq 0
\right\}.
\]
For the zero module, we set $\reg(0)=-\infty$.
For a projective variety $X\subset \PP^d$, let $I_X\subset S$ denote its saturated
homogeneous ideal. We distinguish between the regularity of the ideal $I_X$ and the
regularity of the coordinate ring $S_X=S/I_X$. In this paper, when we write
$\reg(S_X)$, we mean the Castelnuovo-Mumford regularity of the coordinate ring as a
graded $S$-module. When we apply a theorem stated in terms of the regularity of $X$, we
use the convention that
\[
\reg(X)=\reg(I_X).
\]
For a nonzero homogeneous ideal $I_X$, these two regularities are related by
(see~\cite[Exercise $4$E. $3$]{Eisenbud}):
\begin{equation}\label{eq:regularity}
\reg(I_X)=\reg(S_X)+1.
\end{equation}
The power of this notion is that one can use it to detect when the Hilbert function and
Hilbert polynomial of a variety (module) coincide. In fact, by
\cite[Theorem $4.2$]{Eisenbud} we know that the Hilbert function $H_M(n)$ agrees with
the Hilbert polynomial~$P_M(n)$ for $n \ge \reg(M)+1$. In particular,
equation~\eqref{eq:regularity} implies that when $X$ is a variety with
$I_X\ne 0$, the Hilbert polynomial and Hilbert function of $X$ coincide for
$n \ge \reg(X)$.

If $C$ is a connected and reduced algebraic curve in the projective space, then the
following Theorem~\cite[Theorem $1.1$]{Giaimo} provides an upper bound for the ideal
regularity of $C$. Namely,

\begin{theorem}\label{thm:connected-curve}
Let $C$ be a connected reduced curve in $\PP^d$. Then
\[
\reg(C) \le \deg(C)-\dim (\text{Span}(C))+2,
\]
where $\reg(C)$ denotes the regularity of the saturated homogeneous ideal $I_C$.
\end{theorem}

\begin{lemma}\label{lem:arithmetic-genus}
Let $C$ be a connected reduced nondegenerate algebraic curve of degree $d+1$ in
$\PP^d$, which may be reducible. Then
\[
p_a(C)=1
\quad\Longleftrightarrow\quad
h^0\bigl(\PP^d,\mathcal{I}_C(2)\bigr)=\binom d2-1.
\]
\end{lemma}

\begin{proof}
Let the Hilbert function and Hilbert polynomial of the curve $C$ be denoted by
$H_C(t)$ and $P_C(t)$, respectively. We also denote the homogeneous ideal of $C$
by~$I_C$.

Let $S=\CC[x_0,\ldots,x_d]$ and $M=S/I_C$. Let $\mathfrak{m}=(x_0,\ldots,x_d)$ be the
irrelevant maximal ideal. By \cite[Corollary A$1.15$]{Eisenbud}, the Hilbert function
and Hilbert polynomial are related by the Grothendieck--Serre formula
\[
H_M(n)-P_M(n)
=
\sum_{i\ge0}(-1)^i\dim_{\CC}\bigl(H^i_{\mathfrak{m}}(M)\bigr)_n.
\]
Since $C$ has degree $d+1$ and spans $\PP^d$, Theorem~\ref{thm:connected-curve} gives
$\reg(I_C)\le3$. By~\eqref{eq:regularity},
\[
\reg(M)\le2.
\]
Hence, by the cohomological characterization of regularity,
\[
H^i_{\mathfrak{m}}(M)_2=0\qquad\text{for every }i\ge1.
\]
Moreover, since $I_C$ is saturated by Lemma~\ref{lem:saturated-ideal},
\[
H^0_{\mathfrak{m}}(M)=0.
\]
Therefore
\[
H_M(2)=P_M(2).
\]

On the one hand,
\[
H_M(2)=\dim_{\CC}S_2-\dim_{\CC}(I_C)_2= \binom{d+2}{2}
-h^0\bigl(\PP^d,\mathcal{I}_C(2)\bigr).
\]
On the other hand, the Hilbert polynomial of a curve of degree~$d+1$ is
\[
P_M(t)=(d+1)t+1-p_a(C),
\]
so
\[
P_M(2)=2d+3-p_a(C).
\]
Combining these equalities gives
\[
h^0\bigl(\PP^d,\mathcal{I}_C(2)\bigr)
=
\binom d2-2+p_a(C).
\]
Consequently,
\[
p_a(C)=1 \quad\Longleftrightarrow\quad h^0\bigl(\PP^d,\mathcal{I}_C(2)\bigr)
=\binom d2-1.
\]
\end{proof}

\subsection{From arithmetic genus one to minimal arithmetic genus one}
The following lemma shows that, for a curve of arithmetic genus one,
the degree-span minimality condition implies minimal arithmetic genus
one.

\begin{lemma}\label{lem:degree-span-to-minimal-genus-one}
Let $C\subset\PP^d$ be a connected reduced nondegenerate curve of degree $d+1$
with~$p_a(C)=1$. If $C$ satisfies degree-span minimality, then $C$ is minimal
of arithmetic genus one.
\end{lemma}

\begin{proof}
Suppose, for contradiction, that there exists a proper connected subcurve
$D\subsetneq C$ such that $p_a(D)>0$. Put
\[
e=\deg D,\qquad r=\dim\langle D\rangle.
\]
Since $D$ is connected and reduced, we have $e\ge r$. Indeed, its irreducible
components can be ordered so that each component after the first meets the union
of the preceding components. Each component increases the dimension of the span by at
most its degree.

Suppose that $e=r$. If $r=1$, then $D$ is a line and~$p_a(D)=0$. If $r\ge2$,
Theorem~\ref{thm:connected-curve} applied in $\langle D\rangle\simeq\PP^r$ gives
\[
\reg(I_D)\le e-r+2=2.
\]
By the same argument as in the proof of Lemma~\ref{lem:arithmetic-genus}, the Hilbert
function and the Hilbert polynomial of $D$ agree in degree one. Since $D$ spans
$\PP^r$, we obtain
\[
r+1=H_D(1)=P_D(1)=r+1-p_a(D).
\]
Thus $p_a(D)=0$, contradicting our assumption that~$p_a(D)>0$. Consequently,
\[
e\ge r+1.
\]

On the other hand, the remaining part $\overline{C\setminus D}$ has degree $d+1-e$.
Since $C$ is connected, the components of $\overline{C\setminus D}$ can be added to
$D$ one by one, each time meeting the curve already constructed. A component of
degree $a$ can increase the dimension of the span by at most $a$. Therefore the whole
remaining part can increase the dimension of the span by at most $d+1-e$, and hence
\[
\dim\langle C\rangle
\le
\dim\langle D\rangle+d+1-e.
\]
Since $C$ spans $\PP^d$, this gives
\[
d\le r+d+1-e,
\]
so $r\ge e-1$. Combining this with $e\ge r+1$, we obtain $e=r+1$. Thus
\[
\deg D=\dim\langle D\rangle+1,
\]
contradicting degree-span minimality. Hence every proper connected subcurve of
$C$ has arithmetic genus zero, and therefore $C$ is minimal of arithmetic genus one.
\end{proof}

For completeness, we state the standard equivalent formulation in terms of
$2$-connectedness.

\begin{lemma}\label{lem:minimality-2-connected}
Let $C$ be a connected reduced projective curve with $p_a(C)=1$. Then $C$ is minimal
of arithmetic genus one if and only if $C$ is $2$-connected.
\end{lemma}

\begin{proof}
Let $A\subsetneq C$ be a nonempty connected subcurve, and let
\[
B_1,\ldots,B_b
\]
be the connected components of the union of the irreducible components of $C$ not
contained in $A$. Since $C$ is connected, each $B_j$ meets $A$. Indeed, if
$A\cap B_j=\varnothing$, then, since the $B_j$ are the connected components of the
complementary subcurve, $B_j$ would be disjoint from the rest of $C$, contradicting
the connectedness of $C$.

Set
\[
\ell_j=\length(A\cap B_j).
\]
Then $\ell_j\geq 1$. The decomposition
\[
C=A\cup B_1\cup\cdots\cup B_b
\]
gives the exact sequence
\[
0\longrightarrow\mathcal{O}_C \longrightarrow
\mathcal{O}_A\oplus\bigoplus_{j=1}^b\mathcal{O}_{B_j}
\longrightarrow
\bigoplus_{j=1}^b\mathcal{O}_{A\cap B_j}
\longrightarrow0,
\]
where the last map is given by the differences of the restrictions:
\[
\begin{aligned}
  \left(f_A,f_{B_1},\ldots,f_{B_b}\right)
  &\longmapsto
  \left(
  f_A|_{A\cap B_1}-f_{B_1}|_{A\cap B_1},
  \ldots,
  f_A|_{A\cap B_b}-f_{B_b}|_{A\cap B_b}
  \right).
\end{aligned}
\]
Taking Euler characteristics we have
\[
\chi(\mathcal{O}_C)
=
\chi(\mathcal{O}_A)
+
\sum_j\chi(\mathcal{O}_{B_j})
-
\sum_j\chi(\mathcal{O}_{A\cap B_j}).
\]
On the other hand, using
\[
p_a(X)=1-\chi(\mathcal{O}_X),
\]
together with
\[
\chi(\mathcal{O}_{A\cap B_j})= \length(A\cap B_j)
=\ell_j,
\]
we obtain
\begin{equation}\label{eq:subcurve-genus-formula}
1=p_a(A)+\sum_{j=1}^b p_a(B_j)+\sum_{j=1}^b(\ell_j-1).
\end{equation}
Since $A$ and all $B_j$ are connected reduced projective curves, their arithmetic
genera are nonnegative. Moreover, $\ell_j\geq1$ for every $j$. Thus all terms on the
right-hand side are nonnegative, and in particular $0\leq p_a(A)\leq1$.

Suppose first that $C$ is $2$-connected. If $C$ were not minimal of arithmetic genus
one, there would be a proper connected subcurve $A\subsetneq C$ with $p_a(A)=1$.
Equation~\eqref{eq:subcurve-genus-formula} would then imply
\[
p_a(B_j)=0\qquad\text{and}\qquad \ell_j=1
\]
for every $j$. Fix one $B_j$, and let $A'$ be the union of $A$ with all the other
$B_i$. Since every $B_i$ meets $A$, the subcurve $A'$ is connected, and
\[
C=A'\cup B_j,\qquad \length(A'\cap B_j)=1,
\]
contradicting $2$-connectedness. Hence every proper connected subcurve has arithmetic
genus zero, so $C$ is minimal of arithmetic genus one.

Conversely, suppose that $C$ is minimal of arithmetic genus one. If $C$ were not
$2$-connected, there would be a partition
\[
C=A\cup B
\]
into nonempty unions of irreducible components such that
\[
\length(A\cap B)=1.
\]
Since $C$ is connected, every connected component of $A$ meets $B$. Each
contributes at least one to $\length(A\cap B)=1$, so $A$ is connected. The same
argument applies to $B$. Applying the same Euler-characteristic calculation gives
\[
1=p_a(A)+p_a(B).
\]
Thus one of $A$ and $B$ is a proper connected subcurve of arithmetic genus one,
contradicting the minimality of $C$. Therefore $C$ is $2$-connected.
\end{proof}

The preceding results allow us to establish the equivalence between the numerical
quadratic condition together with degree-span minimality, minimality of
arithmetic genus one, and arithmetic genus one together with $2$-connectedness.

\begin{corollary}\label{cor:quadrics-imply-minimal-genus-one}
Let $C\subset\PP^d_{\CC}$ be a connected reduced nondegenerate curve of degree $d+1$.
Then the following conditions are equivalent:
\begin{enumerate}
\item $\dim I_C(2)=\binom d2-1$, and $C$ satisfies degree-span minimality.

\item $C$ is minimal of arithmetic genus one.

\item $p_a(C)=1$ and $C$ is $2$-connected.
\end{enumerate}
\end{corollary}

\begin{proof}
The implication $(1)\Rightarrow(2)$ follows from Lemmas~\ref{lem:arithmetic-genus}
and~\ref{lem:degree-span-to-minimal-genus-one}. The equivalence
$(2)\Leftrightarrow(3)$ follows from Lemma~\ref{lem:minimality-2-connected}.

It remains to prove $(2)\Rightarrow(1)$. Since $p_a(C)=1$,
Lemma~\ref{lem:arithmetic-genus} gives $\dim I_C(2)=\binom d2-1$. We now show that
$C$ satisfies degree-span minimality. Let $A\subsetneq C$ be a proper connected
subcurve, and let $B_1,\ldots,B_b$ be the connected components of the union of the
remaining irreducible components of $C$. Put
\[
\ell_j:=\length(A\cap B_j).
\]
Since $C$ is minimal of arithmetic genus one, we have $p_a(A)=p_a(B_j)=0$ for
every~$j$. Thus, by Equation~\eqref{eq:subcurve-genus-formula},
$\sum_{j=1}^b(\ell_j-1)=1$. On the other hand, by
Lemma~\ref{lem:minimality-2-connected}, the curve $C$ is $2$-connected. Since the
$B_j$ are pairwise disjoint, it follows that $\ell_j\geq2$ for every~$j$.
Consequently, $b=1$ and $\ell_1=2$.

Put $B=B_1$ and $e=\deg A$. Since the scheme-theoretic intersection $A\cap B$ has
length two, its linear span has dimension at least one. Hence
$\dim(\langle A\rangle\cap\langle B\rangle)\geq1$.

Since $A$ and $B$ are connected and $C=A\cup B$ spans $\PP^d$, we obtain
\[
\begin{aligned}
  d
  &\leq \dim\langle A\rangle+\dim\langle B\rangle-1\\
  &\leq \deg A+\deg B-1\\
  &=e+(d+1-e)-1=d.
\end{aligned}
\]
Thus equality holds throughout. In particular, $\deg A=\dim\langle A\rangle$. Since
$A$ was an arbitrary proper connected subcurve of $C$, this establishes
degree-span minimality.
\end{proof}

\subsection{Local invariants and proof of the structure theorem}

We now turn to the proof of Theorem~\ref{thm:structure-of-curves}. To understand how
the irreducible components of a minimal genus-one curve can meet, we recall the local
delta invariant and Hironaka's genus formula.

\begin{definition}\label{def:delta-invariant}
Let $C$ be a reduced algebraic curve, and let $p\in C$ be a singular point. Let
$\nu:\widetilde C\to C$ be the normalization of $C$. The points of $\nu^{-1}(p)$ are
called the \emph{local branches} of $C$ at $p$. We denote their number by
\[
r_p:=|\nu^{-1}(p)|.
\]
The \emph{delta invariant} of $C$ at $p$, denoted by $\delta_p$, is defined by
\[
\delta_p= \dim_{\CC} \left( (\nu_*\mathcal{O}_{\widetilde C})_p/\mathcal{O}_{C,p}
\right).
\]
At a smooth point $p$ we put $r_p=1$ and $\delta_p=0$, in agreement with the
same formulas.
See \cite[Tag~0C3Q]{StacksProject}.
\end{definition}

The normalization separates the local branches of the curve at a singular point. The
delta invariant measures the discrepancy between the local ring of the curve and its
normalization, and hence the local contribution of the singularity
to the arithmetic genus.

Recall that a singular point $p$ of a reduced curve $C$ is called a \emph{multicross
singularity} if its completed local ring is isomorphic to
\[
\CC[[x_1,\ldots,x_{r_p}]]
/
(x_ix_j:i\neq j).
\]
See \cite[Tag~0C1W]{StacksProject}. With the notation above,
\[
\delta_p\geq r_p-1.
\]
See \cite[Tag~0C43]{StacksProject}. For a singular point $p$, equality holds
precisely when $p$ is a multicross singularity; see \cite[Tag~0C1X]{StacksProject}.
Thus $\delta_p-(r_p-1)$ measures the additional local contribution beyond simply gluing
the branches together at one point.

We now recall Hironaka's genus formula, which relates the arithmetic genus of a reduced
curve to the genera of its normalizations and its local delta invariants; see
\cite[Theorem 2, p.~190]{Hironaka}.

\begin{theorem}[Hironaka's genus formula]\label{thm:Hironaka}
Let
\[
C=C_1\cup\cdots\cup C_k
\]
be a reduced projective curve with distinct irreducible components, and let
$\widetilde C_i$ be the normalization of $C_i$. Then
\[
p_a(C)= \sum_{i=1}^k g(\widetilde C_i)+ \sum_{p\in\Sing(C)}\delta_p-(k-1).
\]
\end{theorem}

\begin{lemma}\label{lem:multicross-tangent-directions}
Let $M$ be a smooth variety over $\CC$, let $p\in M$, and let
\[
D=D_1\cup\cdots\cup D_r
\]
be a reduced curve germ at $p$, where the branches $D_1,\ldots,D_r$ are smooth and
all pass through $p$. For each $i$, let
\[
L_i=T_pD_i\subset T_pM
\]
be the tangent line of $D_i$ at $p$. Then the following are equivalent:
\begin{enumerate}
\item $p$ is either a smooth point or a multicross singularity of $D$;
\item $\delta_p(D)=r-1$;
\item the tangent lines $L_1,\ldots,L_r$ are linearly independent in $T_pM$.
\end{enumerate}
\end{lemma}

\begin{proof}
If $r=1$, all three conditions hold. Hence we may assume that $r\geq2$. The
equivalence of\/ $(1)$ and $(2)$ is the standard characterization of multicross
singularities; see~\cite[Tag~0C1X]{StacksProject}.

We first prove that $(1)$ implies $(3)$. If $p$ is a multicross singularity with $r$
branches, then
\[
\widehat{\mathcal{O}}_{D,p}\simeq
\left\{(f_1,\ldots,f_r)\in\bigoplus_{i=1}^r\CC[[t_i]]:
f_1(0)=\cdots=f_r(0)\right\},
\]
or equivalently
\[
\widehat{\mathcal{O}}_{D,p}\simeq \frac{\CC[[x_1,\ldots,x_r]]} {(x_ix_j:i\neq j)}.
\]
See \cite[Tag~0C1P]{StacksProject}. In this model the $r$ branches
are the coordinate axes, and
\[
\dim_{\CC} \mathfrak{m}_{D,p}/\mathfrak{m}_{D,p}^2=r.
\]
Thus their tangent lines are linearly independent in $T_pD$. Since
$D\hookrightarrow M$ is a closed immersion, the induced map
\[
T_pD\longrightarrow T_pM
\]
is injective. Hence the tangent lines $L_1,\ldots,L_r$ are
linearly independent in $T_pM$.

It remains to prove that $(3)$ implies $(1)$. We argue by induction on $r$. For $r=1$
there is nothing to prove. Suppose $r\geq2$, and put
\[
D'=D_1\cup\cdots\cup D_{r-1}.
\]
The tangent lines $L_1,\ldots,L_{r-1}$ are linearly independent, so by the induction
hypothesis $p$ is either a smooth point or a multicross singularity of $D'$.
Consequently,
\[
T_pD'=\langle L_1,\ldots,L_{r-1}\rangle.
\]
Since $L_1,\ldots,L_r$ are linearly independent,
\[
T_pD'\cap L_r=\{0\}.
\]
Let
\[
R=\widehat{\mathcal{O}}_{M,p},
\]
and let $I'$ and $I_r$ be the ideals defining $D'$ and $D_r$ in $R$, respectively.
The scheme-theoretic intersection $D'\cap D_r$ is defined by $I'+I_r$; see
\cite[Tag~0C4H]{StacksProject}. Moreover,
\[
T_p(D'\cap D_r)=T_pD'\cap T_pD_r= T_pD'\cap L_r=\{0\}.
\]
Indeed, a tangent vector belongs to the tangent space of the scheme-theoretic
intersection precisely when it annihilates both $I'$ and $I_r$ modulo the square of
the maximal ideal.

Set $A=R/(I'+I_r)$, and let $\mathfrak{n}$ be its maximal ideal. Since the tangent
space of $\operatorname{Spec}A$ at its closed point is dual to
$\mathfrak{n}/\mathfrak{n}^2$, see~\cite[Tag~0B2E]{StacksProject}, we have
\[
\mathfrak{n}/\mathfrak{n}^2=0.
\]
Thus
\[
\mathfrak{n}=\mathfrak{n}^2.
\]
By Nakayama's lemma~\cite[Tag~00DV]{StacksProject},
\[
\mathfrak{n}=0.
\]
Since the residue field is $\CC$, it follows that
\[
R/(I'+I_r)\simeq\CC.
\]
In other words, $D'$ and $D_r$ meet scheme-theoretically only in
the reduced point $p$.

Finally, the standard exact sequence for the union of two closed subschemes,
\[
0\longrightarrow R/(I'\cap I_r) \longrightarrow R/I'\oplus R/I_r \longrightarrow
R/(I'+I_r) \longrightarrow0,
\]
see \cite[Tag~0C4J]{StacksProject}, shows that
\[
R/(I'\cap I_r) \simeq (R/I')\times_{\CC}(R/I_r).
\]
By the induction hypothesis,
\[
R/I' \simeq\left\{(f_1,\ldots,f_{r-1})\in
\bigoplus_{i=1}^{r-1}\CC[[t_i]]:f_1(0)=\cdots=f_{r-1}(0) \right\},
\]
while, since $D_r$ is smooth at $p$,
\[
R/I_r\simeq\CC[[t_r]].
\]
Their fibre product over $\CC$ is therefore
\[
\left\{(f_1,\ldots,f_r)\in \bigoplus_{i=1}^r\CC[[t_i]]: f_1(0)=\cdots=f_r(0)
\right\}.
\]
Hence
\[
\widehat{\mathcal{O}}_{D,p}\simeq\left\{(f_1,\ldots,f_r)\in
\bigoplus_{i=1}^r\CC[[t_i]]: f_1(0)=\cdots=f_r(0)\right\},
\]
which is precisely the multicross local ring. Thus $p$ is
a multicross singularity of~$D$.
\end{proof}

\begin{proof}[Proof of Theorem~\ref{thm:structure-of-curves}]
Suppose that
\[
C=C_1\cup\cdots\cup C_k
\]
is reducible. Since every irreducible component $C_i$ is a proper connected subcurve
of $C$, minimality of arithmetic genus one gives
\[
p_a(C_i)=0.
\]
If $\widetilde C_i$ denotes the normalization of $C_i$, then
\[
p_a(C_i)=g(\widetilde C_i)+ \sum_{q\in\Sing(C_i)}\delta_q.
\]
Both terms on the right are non-negative, so they must both vanish. Thus $C_i$ is
smooth and rational. Moreover, as established in the proof of
Corollary~\ref{cor:quadrics-imply-minimal-genus-one}, every proper connected subcurve
$D$ of $C$ satisfies $\deg D=\dim\langle D\rangle$. In particular,
\[
\deg C_i=\dim\langle C_i\rangle.
\]
Since $C_i$ is smooth and rational, it is a rational normal curve in its linear span.

We associate with $C$ a bipartite incidence graph $G = (V, E)$ defined as follows.
Let $V = A \cup B$, where
\[
A=\{C_1,\ldots,C_k\}
\]
is the set of components, and $B$ is the set of points at which at least two
components meet. We join a vertex $C_i\in A$ to a vertex $p\in B$ if
and only if $p\in C_i$.

Since $C$ is connected, the graph $G$ is connected. For $p\in B$, let $m_p$ denote
the number of components of $C$ passing through $p$. Equivalently, $m_p$ is the
degree of the vertex $p$ in the graph $G$. Since the components are smooth rational
curves, Hironaka's formula (Theorem~\ref{thm:Hironaka}) gives
\[
p_a(C) = \sum_{p\in B}\delta_p-(k-1).
\]
Since $p_a(C)=1$, we obtain
\[
\sum_{p\in B}\delta_p=k.
\]
We now consider two cases. First, suppose that $G$ contains a cycle. Choose a cycle
in $G$. Let $A'\subset A$ be the set of component vertices appearing in this cycle,
and let $B'\subset B$ be the set of point vertices appearing in this cycle. Since the
graph is bipartite, the cycle alternates between vertices in $A$ and vertices in $B$.
Therefore, we have
\[
|A'|=|B'|.
\]
Let $q=|A'|=|B'|$. Let $D$ be the union of the components corresponding to the
vertices in $A'$. Then $D$ is a connected subcurve of $C$ with $q$ irreducible
components. Moreover, the points in $B'$ are singular points of $D$, and each of them
contributes at least $1$ to the delta invariant. Therefore
\[
\sum_{p\in B'}\delta_p(D)\geq q.
\]
Applying Hironaka's formula to $D$, we get
\[
p_a(D)=\sum_{p\in\Sing(D)}\delta_p(D)-(q-1).
\]
In particular,
\[
p_a(D)\geq \sum_{p\in B'}\delta_p(D)-(q-1)\geq1.
\]
Thus, $p_a(D) >0$. By the first part of the proof, no proper connected subcurve of
$C$ has positive arithmetic genus. Therefore $D$ cannot be proper. Hence $D=C$.
Therefore, the cycle contains all components of $C$. In other words, $A'=A$. From
this, we conclude that it has the form
\[
C_1-p_1-C_2-p_2-\cdots-C_k-p_k-C_1
\]
after relabelling the components, where $p_1,\ldots,p_k$ are distinct points in $B$.
Each $p_i$ contributes at least $1$ to the delta invariant, so
\[
\delta_{p_1}+\cdots+\delta_{p_k}\geq k.
\]
On the other hand, we already know that
\[
\sum_{p\in B}\delta_p=k.
\]
Therefore the points $p_1,\ldots,p_k$ are the only points of $B$, and
\[
\delta_{p_i}=1\qquad \text{for each} \qquad i=1,\dots, k.
\]
Moreover, since $m_{p_i}$ is the number of local branches of $C$ at $p_i$, we
have~$\delta_{p_i}\geq m_{p_i}-1$. Since $\delta_{p_i}=1$ and $m_{p_i}\geq 2$, it
follows that~$m_{p_i}=2$. Thus exactly two components pass through each $p_i$. Since
$p_1,\ldots,p_k$ are the only points of $B$, there are no further intersections
between components. Therefore, the components of $C$ are cyclically ordered so that
consecutive components meet and no other intersections occur. This gives the second
alternative.

It remains to consider the case where $G$ contains no cycle. Since $G$ is connected,
it is a tree. One can see that the number of edges and vertices of $G$ is
\[
|E(G)|=\sum_{p\in B}m_p, \qquad |V(G)|=|A|+|B|=k+|B|.
\]
Since $G$ is a tree, we have $|E(G)|=|V(G)|-1$. Thus
\[
\sum_{p\in B}m_p=k+|B|-1.
\]
Equivalently,
\[
\sum_{p\in B}(m_p-1)=k-1.
\]
Now Hironaka's formula (Theorem~\ref{thm:Hironaka}) gives
\[
1=p_a(C)=\sum_{p\in B}\delta_p-(k-1).
\]
Using the identity above, we get
\[
1=\sum_{p\in B}\delta_p-\sum_{p\in B}(m_p-1).
\]
Hence
\[
1=\sum_{p\in B}\bigl(\delta_p-(m_p-1)\bigr).
\]
Each term $\delta_p-(m_p-1)$ is non-negative. Therefore there exists a point $p\in B$
such that~$\delta_p>m_p-1$.

Let $D$ be the union of all components passing through this point $p$. Then $D$ is
connected and has $m_p$ irreducible components. Since $D$ contains all irreducible
components of $C$ passing through $p$, the germs of $C$ and $D$ at $p$ coincide.
Therefore
\[
\delta_p(D)=\delta_p(C)=\delta_p.
\]
Since the components of $D$ are smooth rational curves, Hironaka's formula gives
\[
p_a(D)= \sum_{q\in\Sing(D)}\delta_q(D)-(m_p-1).
\]
In particular,
\[
p_a(D) \geq \delta_p(D)-(m_p-1)=\delta_p-(m_p-1)>0.
\]
By the first part of the proof, $D$ cannot be a proper connected subcurve of $C$.
Therefore $D=C$. Thus, every component of $C$ passes through the point $p$.

Moreover, $p$ is the only intersection point between distinct components. Indeed,
suppose that two distinct components $C_i$ and $C_j$ meet at another point $q\neq p$.
Since both $C_i$ and $C_j$ also pass through $p$, the incidence graph $G$ contains
the cycle
\[
C_i-p-C_j-q-C_i.
\]
This contradicts the assumption that $G$ is a tree. Hence any two distinct components
of $C$ intersect only at the common point $p$. It remains to establish the assertion
concerning the tangent directions in the first alternative. Let
$L_i=T_pC_i\subset T_p\PP^d$. Hironaka's genus formula gives
\[
\delta_p(C)=p_a(C)+(k-1)=k.
\]
Hence the tangent directions $L_1,\ldots,L_k$ cannot be linearly independent, for
otherwise Lemma~\ref{lem:multicross-tangent-directions} would give
\[
\delta_p(C)=k-1.
\]
On the other hand, if $J$ is a nonempty proper subset of $\{1,\ldots,k\}$ and
\[
D_J=\bigcup_{i\in J}C_i,
\]
then, by minimality of arithmetic genus one, $p_a(D_J)=0$. Therefore
\[
\delta_p(D_J)=|J|-1.
\]
Lemma~\ref{lem:multicross-tangent-directions} then shows that the tangent directions
indexed by $J$ are linearly independent. This completes the proof.
\end{proof}

The geometric configurations in Theorem~\ref{thm:structure-of-curves} also appear in
the classical classification of Gorenstein curves of arithmetic genus one.
Catanese~\cite[Proposition~1.18]{Catanese} classifies semi-canonically positive
Gorenstein curves of arithmetic genus one, including cycles of smooth rational curves
and configurations of smooth rational curves meeting at a common point. A related
classification of minimal elliptic subcurves is given by
Smyth~\cite[Lemmas~3.1 and~3.3]{Smyth}.

In our setting, we obtain the two intersection patterns directly from minimality of
arithmetic genus one, without assuming that the curve is Gorenstein. This formulation
is particularly convenient for our applications, where the minimality condition arises
from the degree and linear span of the curve and its connected subcurves.

In Section~\ref{sec:group-parametrizations} we construct local additive
parametrizations over $\RR$ in the cyclic and concurrent cases under the hypotheses of
Propositions~\ref{prop:cyclic-group-parametrization}
and~\ref{prop:concurrent-group-parametrization}, respectively. These parametrizations
will be used in the converse direction of Theorem~\ref{thm:main-1} and in the
application to generalized principal lattices.

\begin{proof}[Proof of Corollary~\ref{cor:main-structure}]
Choose $\gamma$ as in Theorem~\ref{thm:main-1}. Since $\gamma_{\CC}$ is a reduced
nondegenerate curve of degree $d'+1$ in its linear span and is minimal of arithmetic
genus one, the asserted intersection patterns follow directly from
Theorem~\ref{thm:structure-of-curves}.
\end{proof}

\section{Additive parametrizations of the extremal curves}\label{sec:group-parametrizations}

\begin{proposition}\label{prop:irreducible-group-parametrization}
Let $C\subset\PP^d_{\RR}$ be a geometrically irreducible nondegenerate curve of
degree $d+1$ and arithmetic genus one. Suppose that $C$ contains a smooth real point.
Then the smooth real locus of $C$, with its usual smooth structure,
admits a one-dimensional abelian real Lie group structure such that, for some fixed
group element $\kappa$, any $d+1$ distinct smooth real points $p_1,\ldots,p_{d+1}$
lie on a hyperplane if and only if
\[
p_1+\cdots+p_{d+1}=\kappa.
\]
\end{proposition}

\begin{proof}
If $C$ is smooth, then it is an elliptic normal curve. Choosing a real point as the
identity, the usual elliptic curve group makes $C(\RR)$ a one-dimensional real Lie
group. Put $L=\mathcal{O}_C(1)$ and let $O$ be the chosen identity.
By Riemann--Roch, $h^0(C,L)=d+1$. Restriction of linear forms is injective
by nondegeneracy and hence is an isomorphism. Thus the hyperplane
sections are precisely the effective divisors linearly equivalent to $L$.
Under the identification $C(\RR)\simeq\operatorname{Pic}^0(C)(\RR)$ given by
$p\mapsto[p-O]$, the required sum is
$\kappa=[L\otimes\mathcal{O}_C(-(d+1)O)]$ by
\cite[Chapter~III, Corollary~3.5 and Remark~3.5.1]{Silverman}.

If $C$ is singular, the genus formula gives a genus-zero normalization.
The smooth real point lifts to a real point, so the normalization is $\PP^1_{\RR}$.
The hyperplane sections pull back to a codimension-one linear system in
$|\mathcal{O}_{\PP^1}(d+1)|$, since $C$ spans $\PP^d$.
Thus $C$ is a projection of the rational normal curve of degree $d+1$. The
parametrizations in the proof of~\cite[Proposition~3.9]{LS} identify its smooth real
locus with $(\RR,+)$, $(\RR^*,\cdot)$, or $\RR/\ZZ$, according as the singularity
is a cusp, a crunode, or an acnode. These parametrizations give the asserted real Lie
group structure and the hyperplane-section relation.
\end{proof}

We shall use the following two elementary observations in the reducible cases.

For $e\geq0$, we write
\[
H^0\bigl(\PP^1,\mathcal{O}(e)\bigr)
\]
for the vector space of homogeneous polynomials of degree $e$ in two
variables $X,Y$. Thus every element has the form
\[
a_0X^e+a_1X^{e-1}Y+\cdots+a_eY^e,
\]
and
\[
\dim H^0\bigl(\PP^1,\mathcal{O}(e)\bigr)=e+1.
\]

\begin{lemma}\label{lem:compatible-restrictions}
Let
\[
C=C_1\cup\cdots\cup C_k\subset\PP^d
\]
span $\PP^d$, and let $\nu_i:\PP^1\to C_i$ be parametrizations of degree $e_i$. For
each $i$, choose a homogeneous representative $\widetilde\nu_i$ of $\nu_i$. Define
\[
R:H^0(\PP^d,\mathcal{O}(1))
\longrightarrow
\bigoplus_{i=1}^k H^0(\PP^1,\mathcal{O}(e_i)) \qquad \text{by} \qquad
R(\ell)=(\ell\circ\widetilde\nu_1,\ldots,
\ell\circ\widetilde\nu_k).
\]

Then $R$ is injective, and hence $\dim\im R=d+1$. Consequently, if
\[
\mathcal{V}\subset
\bigoplus_{i=1}^k H^0(\PP^1,\mathcal{O}(e_i))
\]
is a vector space of dimension $d+1$ containing
$\im R$, then $\mathcal{V}=\im R$.
\end{lemma}

\begin{proof}
The vector space $H^0(\PP^d,\mathcal{O}(1))$ of linear forms on $\PP^d$ has dimension
$d+1$. We first show that $R$ is injective. Suppose that $R(\ell)=0$. Then
$\ell\circ\widetilde\nu_i=0$ for every $i$, so $\ell$ vanishes identically on every
component $C_i$, and hence on
\[
C=C_1\cup\cdots\cup C_k.
\]
Since $C$ spans $\PP^d$, no nonzero linear form can vanish on all of $C$. Therefore
$\ell=0$. Thus $R$ is injective. In particular, this implies
\[
\dim\im R=d+1.
\]
The final assertion follows immediately by comparing dimensions.
\end{proof}

\begin{lemma}\label{lem:additive-parametrization-independence}
Let $I\subset\RR$ be an open interval, and let
\[
\delta_1,\ldots,\delta_{d+1}:I\longrightarrow\PP^d(\RR)
\]
be maps such that, for every $t_1,\ldots,t_{d+1}\in I$,
\[
\delta_1(t_1),\ldots,\delta_{d+1}(t_{d+1})
\text{ are cohyperplanar}
\quad\Longleftrightarrow\quad
t_1+\cdots+t_{d+1}=0.
\]
For any $d$ distinct indices $j$, the points $\delta_j(t_j)$ are linearly
independent for every choice of the $t_j\in I$.
\end{lemma}

\begin{proof}
Fix $d$ distinct indices and one point from each corresponding image. Suppose
that these points are linearly dependent. Their span then has dimension at most
$d-2$. Hence, after adding an arbitrary point from the remaining image, the resulting
$d+1$ points are still contained in a hyperplane. The displayed equivalence would
therefore force the sum of the parameters to vanish for every parameter on the
remaining interval, which is impossible.
\end{proof}

\begin{proposition}\label{prop:cyclic-group-parametrization}
Let
\[
C=C_1\cup\cdots\cup C_k\subset\PP^d_{\RR}
\]
be a cyclic union of smooth rational curves of total degree $d+1$ spanning $\PP^d$.
Assume that each $C_i$ is defined over $\RR$, is geometrically irreducible, and
contains a real point. Assume that $k\ge2$, with the cyclic intersection pattern
of Theorem~\ref{thm:structure-of-curves}(2) over $\CC$. Let $e_i=\deg C_i$, so that
$e_1+\cdots+e_k=d+1$. Let $q_1,\ldots,q_k$ be the intersection points in cyclic
order, so that $C_i$ contains $q_{i-1}$ and $q_i$, with indices taken cyclically.
When $k=2$, the points $q_1,q_2$ are the two distinct points of $(C_1\cap C_2)(\CC)$. Then
there exist $d+1$ injective continuous maps with pairwise disjoint images
\[
\delta_j:I\longrightarrow C(\RR),\qquad j=1,\ldots,d+1,
\]
defined on an open interval $I\subset\RR$ containing $0$, such that:
\begin{enumerate}
\item any $d$ points chosen from $d$ distinct images $\delta_j(I)$ are linearly
  independent;
\item for every $t_1,\ldots,t_{d+1}\in I$,
  \[
    \delta_1(t_1),\ldots,\delta_{d+1}(t_{d+1})
    \text{ are cohyperplanar}
    \quad\Longleftrightarrow\quad
    t_1+\cdots+t_{d+1}=0.
  \]
\end{enumerate}
Moreover, exactly $e_i$ of the maps have image contained in $C_i(\RR)$.
\end{proposition}

\begin{proof}
First suppose that all the intersection points $q_i$ are real. For each $i$, choose a
parametrization $\nu_i:\PP^1\longrightarrow C_i$ such that
\[
\nu_i([0:1])=q_{i-1},\qquad \nu_i([1:0])=q_i.
\]
Choose a homogeneous representative $\widetilde\nu_i$ of $\nu_i$, whose coordinates
are homogeneous polynomials of degree $e_i$. The representative $\widetilde\nu_i$ is
determined only up to multiplication by a nonzero scalar. Since
\[
\nu_i([1:0])=\nu_{i+1}([0:1])=q_i,
\]
the vectors $\widetilde\nu_i(1,0)$ and $\widetilde\nu_{i+1}(0,1)$ represent the same
point of $\PP^d$, and hence are proportional. Starting with $C_1$, we may therefore
rescale $\widetilde\nu_2,\ldots,\widetilde\nu_k$ successively so that
\[
\widetilde\nu_i(1,0)=\widetilde\nu_{i+1}(0,1),\qquad i=1,\ldots,k-1.
\]
At the remaining node $q_k\in (C_k\cap C_1)(\RR)$, the vectors $\widetilde\nu_1(0,1)$ and
$\widetilde\nu_k(1,0)$ still represent the same projective point. Hence there is a
fixed nonzero scalar $\rho$ such that
\[
\widetilde\nu_1(0,1)=\rho\,\widetilde\nu_k(1,0).
\]
For a linear form $\ell$ on $\PP^d$, put
\[
F_i(X,Y):=\ell\bigl(\widetilde\nu_i(X,Y)\bigr).
\]
Then
\[
F_i\in H^0\bigl(\PP^1,\mathcal{O}(e_i)\bigr),
\]
and the above choice of representatives gives
\[
F_i(1,0)=F_{i+1}(0,1),\qquad i=1,\ldots,k-1,
\]
together with
\[
F_1(0,1)=\rho F_k(1,0).
\]
Let
\[
R:H^0(\PP^d,\mathcal{O}(1))\longrightarrow\bigoplus_{i=1}^k
H^0(\PP^1,\mathcal{O}(e_i)), \qquad
R(\ell)=(\ell\circ\widetilde\nu_1,\ldots,\ell\circ\widetilde\nu_k)
\]
be the restriction map from Lemma~\ref{lem:compatible-restrictions}, and let
$\mathcal{V}$ be the space of collections
\[
(F_1,\ldots,F_k)\in\bigoplus_{i=1}^k H^0\bigl(\PP^1,\mathcal{O}(e_i)\bigr)
\]
satisfying the above compatibility conditions. Since these $k$ conditions are
independent,
\[
\dim\mathcal{V}=\sum_{i=1}^k(e_i+1)-k=\sum_{i=1}^k e_i=d+1.
\]
Every ambient linear form restricts to a collection satisfying the compatibility
conditions, so $\im R\subseteq\mathcal{V}$. Lemma~\ref{lem:compatible-restrictions}
therefore gives
\[
\mathcal{V}=\im R.
\]
On $C_i\setminus\{q_{i-1},q_i\}$ use the affine coordinate $z_i=X/Y$.
Choose $e_i$ pairwise distinct real points~$p_{i,1},\ldots,p_{i,e_i}$ on this
open part of $C_i$, and put $z_{i,s}=z_i(p_{i,s})$. A degree-$e_i$ homogeneous
polynomial vanishing at these points has the form
\[
F_i(X,Y)=A_i\prod_{s=1}^{e_i}(X-z_{i,s}Y).
\]
Thus
\[
F_i(1,0)=A_i,\qquad F_i(0,1)=A_i(-1)^{e_i}\prod_{s=1}^{e_i}z_{i,s}.
\]
Writing
\[
P_i=\prod_{s=1}^{e_i}z_{i,s},
\]
the compatibility relation
\[
F_i(1,0)=F_{i+1}(0,1)
\]
gives
\[
A_{i+1}=\frac{A_i}{(-1)^{e_{i+1}}P_{i+1}},\qquad i=1,\ldots,k-1.
\]
Thus $A_2,\ldots,A_k$ are uniquely determined by $A_1$. Since every
$P_i$ is nonzero, if $A_1=0$, then $A_2=\cdots=A_k=0$. Hence, for a nonzero
compatible collection $(F_1,\ldots,F_k)$, we necessarily have $A_1\neq0$. The
remaining closing condition
\[
F_1(0,1)=\rho F_k(1,0)
\]
is then equivalent to
\begin{equation}\label{eq:product-law}
\prod_{i=1}^k\prod_{s=1}^{e_i}z_{i,s}=\kappa,
\end{equation}
where $\kappa=(-1)^{d+1}\rho\neq0$. Consequently, a nonzero compatible collection
vanishing at all the points $p_{i,s}$ exists if and only if \eqref{eq:product-law}
holds. Since $\mathcal{V}=\im R$, this is equivalent to the existence of a nonzero
ambient linear form vanishing at all these points. Hence
\[
\{p_{i,s}\}_{i,s}\text{ are cohyperplanar}\quad\Longleftrightarrow\quad
\prod_{i,s}z_i(p_{i,s})=\kappa.
\]
Choose nonzero real numbers $a_{i,s}$ such that
\[
\prod_{i,s}a_{i,s}=\kappa,
\]
with $a_{i,1},\ldots,a_{i,e_i}$ pairwise distinct for each fixed $i$. Since these
numbers are distinct, we may choose $\varepsilon>0$ sufficiently small so that, for
each fixed $i$, the sets
\[
\{a_{i,s}e^t:|t|<\varepsilon\}, \qquad s=1,\ldots,e_i,
\]
are pairwise disjoint. Put $I=(-\varepsilon,\varepsilon)$ and define
\[
\delta_{i,s}(t)=\nu_i\bigl([a_{i,s}e^t:1]\bigr),\qquad t\in I.
\]
There are exactly $\sum_{i=1}^k e_i=d+1$ such maps. Moreover, for $t_{i,s}\in I$, by
the affine coordinate $z_i= X/Y$ we have
\[
\prod_{i,s}z_i\bigl(\delta_{i,s}(t_{i,s})\bigr)=\prod_{i,s}
\frac{a_{i,s}e^{t_{i,s}}}{1}= \Big( \prod_{i,s} a_{i,s} \Big) \Big( \prod_{i,s}
e^{t_{i,s}} \Big)=\kappa e^{\sum_{i,s}t_{i,s}}.
\]
Therefore, the corresponding $d+1$ points are cohyperplanar if and only if
\[
\sum_{i,s}t_{i,s}=0.
\]
Lemma~\ref{lem:additive-parametrization-independence} now implies that any $d$ points
chosen from $d$ distinct images are linearly independent. Relabelling the maps
$\delta_{i,s}$ as
$\delta_1,\ldots,\delta_{d+1}$ proves the assertion
in this case.

It remains to consider the case where $k=2$ and $q_1$ and $q_2$ are complex
conjugate. Since each $C_i$ is a smooth rational curve with a real point, it admits a
parametrization over $\RR$. After a complex projective change of parameter, we may
choose parametrizations
\[
\nu_i:\PP^1_{\CC}\longrightarrow
(C_i)_{\CC}
\]
such that
\[
\nu_i([0:1])=q_{i-1},\qquad
\nu_i([1:0])=q_i,
\]
and complex conjugation on $(C_i)_{\CC}$ corresponds in the affine coordinate
$z_i=X/Y$ to $z_i\longmapsto\frac{1}{\overline{z_i}}$. In particular, the real points
of $C_i$ correspond precisely to the parameters satisfying~$|z_i|=1$. The preceding
calculation, now carried out over $\CC$, again yields
\[
\{p_{i,s}\}_{i,s}\text{ are cohyperplanar}
\quad\Longleftrightarrow\quad
\prod_{i,s}z_i(p_{i,s})=\kappa
\]
for some $\kappa\in\CC^*$. Since cohyperplanarity is preserved by complex
conjugation, applying conjugation to a collection of distinct points satisfying the
above product relation gives $\kappa=\frac{1}{\overline{\kappa}}$. Consequently,
$|\kappa|=1$. We may therefore choose complex numbers $a_{i,s}$ of
modulus one such that
\[
\prod_{i,s}a_{i,s}=\kappa,
\]
with $a_{i,1},\ldots,a_{i,e_i}$ pairwise distinct for each fixed $i$. For
sufficiently small $\varepsilon>0$, put $I=(-\varepsilon,\varepsilon)$ and define
\[
\delta_{i,s}(t)=
\nu_i([a_{i,s}e^{\mathrm{i}t}:1]),
\qquad t\in I.
\]
These maps have pairwise disjoint images contained in the real locus of $C$.
Moreover,
\[
\prod_{i,s}z_i(\delta_{i,s}(t_{i,s}))
=
\kappa e^{\mathrm{i}\sum_{i,s}t_{i,s}}.
\]
Taking $\varepsilon$ sufficiently small, the corresponding points are cohyperplanar
if and only if
\[
\sum_{i,s}t_{i,s}=0.
\]
Here we use the fact that real points are cohyperplanar over $\CC$ if and only if
they are cohyperplanar over $\RR$. The linear independence assertion again follows
from Lemma~\ref{lem:additive-parametrization-independence}. Relabelling the maps
completes the proof.
\end{proof}

We now construct a group parametrization for the concurrent alternative of
Theorem~\ref{thm:structure-of-curves}.

\begin{proposition}\label{prop:concurrent-group-parametrization}
Let
\[
C=C_1\cup\cdots\cup C_k\subset\PP^d_{\RR},\qquad k\ge2,
\]
be a reduced nondegenerate curve of degree $d+1$ whose irreducible components are
geometrically irreducible. Suppose that $C_{\CC}$ is minimal of arithmetic genus one
and falls under the first alternative of Theorem~\ref{thm:structure-of-curves}. Thus
all components pass through a common point $p\in\PP^d(\RR)$, and distinct components
have no other intersection. Write $e_i=\deg C_i$, so that $e_1+\cdots+e_k=d+1$. Then
there exist $d+1$ injective continuous maps with pairwise disjoint images
\[
\delta_j:I\longrightarrow C(\RR),\qquad j=1,\ldots,d+1,
\]
defined on an open interval $I\subset\RR$ containing $0$, such that:
\begin{enumerate}
\item any $d$ points chosen from $d$ distinct images $\delta_j(I)$ are linearly
  independent;
\item for every $t_1,\ldots,t_{d+1}\in I$,
  \[
    \delta_1(t_1),\ldots,\delta_{d+1}(t_{d+1})
    \text{ are cohyperplanar}
    \quad\Longleftrightarrow\quad
    t_1+\cdots+t_{d+1}=0.
  \]
\end{enumerate}
Moreover, exactly $e_i$ of the maps have image contained in $C_i(\RR)$.
\end{proposition}

\begin{proof}
By Theorem~\ref{thm:structure-of-curves}, every component $C_i$ is a smooth rational
curve. Since each $C_i$ contains the real point $p$, it admits
a parametrization over $\RR$.

Let $L_i=T_pC_i\subset T_p\PP^d_{\RR}$. By the first alternative of
Theorem~\ref{thm:structure-of-curves}, the tangent lines $L_1,\ldots,L_k$ are
linearly dependent, but every proper subset is linearly independent, since linear
independence is preserved under complexification.

For each $i$, choose a parametrization
\[
\nu_i:\PP^1\longrightarrow C_i, \qquad \nu_i([1:0])=p,
\]
and choose a homogeneous representative $\widetilde\nu_i$ of $\nu_i$, whose
coordinates are homogeneous polynomials of degree $e_i$. The representative
$\widetilde\nu_i$ is determined only up to multiplication by a nonzero scalar. Since
all the points $\nu_i([1:0])$ are equal to $p$, the vectors $\widetilde\nu_i(1,0)$
represent the same point of $\PP^d$, and hence are proportional. We may therefore
rescale the representatives so that
\[
\widetilde\nu_i(1,0)=q, \qquad i= 1,\dots, k, \quad q\in\RR^{d+1}\setminus\{0\}.
\]
Put
\[
g_i(u)=\widetilde\nu_i(1,u),\qquad w_i=g_i'(0).
\]
Modulo the line $\RR q$, the vector $w_i$ represents the tangent direction $L_i$.
Since the $k$ tangent directions are dependent, while every proper subset is
independent, there is, up to a common scalar, a unique relation
\[
\lambda_1w_1+\cdots+\lambda_kw_k \equiv0\pmod{\RR q},
\]
with $\lambda_i\neq0$ for every $i$. Equivalently, there is some $\mu\in\RR$ such
that
\begin{equation}\label{eq:lifted-tangent-relation}
\lambda_1w_1+\cdots+\lambda_kw_k=\mu q.
\end{equation}
Let $\ell$ be a linear form on $\PP^d$, and put
\[
F_i(X,Y)=\ell\bigl(\widetilde\nu_i(X,Y)\bigr).
\]
Then
\[
F_i\in H^0\bigl(\PP^1,\mathcal{O}(e_i)\bigr).
\]
Since $\widetilde\nu_i(1,0)=q$ for every $i$, the values $F_i(1,0)$ are all equal.
Write their common value as $A=\ell(q)$. Taking the value of $\ell$ on both sides of
\eqref{eq:lifted-tangent-relation}, and using
\[
\ell(w_i)=\left.\frac{d}{du}F_i(1,u)\right|_{u=0},\qquad \ell(q)=A,
\]
we obtain
\begin{equation}\label{eq:concurrent-derivative-relation}
\sum_{i=1}^k\lambda_i\left.\frac{d}{du}F_i(1,u)\right|_{u=0}=\mu A.
\end{equation}
Let
\[
R:H^0(\PP^d,\mathcal{O}(1))\longrightarrow \bigoplus_{i=1}^k
H^0\bigl(\PP^1,\mathcal{O}(e_i)\bigr)
\]
be the restriction map from Lemma~\ref{lem:compatible-restrictions} associated with
these parametrizations. Thus
\[
R(\ell)=(F_1,\ldots,F_k).
\]
Let $\mathcal{V}$ be the space of collections
\[
(F_1,\ldots,F_k)\in \bigoplus_{i=1}^k H^0\bigl(\PP^1,\mathcal{O}(e_i)\bigr)
\]
satisfying the common-value condition
\[
F_1(1,0)=\cdots=F_k(1,0)
\]
and \eqref{eq:concurrent-derivative-relation}. The common-value condition imposes
$k-1$ independent linear conditions. The derivative relation gives one further
independent condition. Indeed, writing
\[
F_i(X,Y)=c_0X^{e_i}+c_1X^{e_i-1}Y+\cdots+c_{e_i}Y^{e_i},
\]
we have
\[
F_i(1,0)=c_0,\qquad\left.\frac{d}{du}F_i(1,u)\right|_{u=0}=c_1.
\]
Thus varying $c_1$ leaves the common value $F_i(1,0)$ unchanged, while it changes the
left-hand side of \eqref{eq:concurrent-derivative-relation} by a nonzero multiple of
$\lambda_i$. Since $\lambda_i\neq0$, the derivative relation is independent of the
common-value conditions. Hence
\[
\dim\mathcal{V}=\sum_{i=1}^k(e_i+1)-(k-1)-1=\sum_{i=1}^k e_i=d+1.
\]
Every ambient linear form restricts to a collection satisfying these conditions, so
$\im R\subseteq\mathcal{V}$. Lemma~\ref{lem:compatible-restrictions} therefore gives
\[
\mathcal{V}=\im R.
\]
Via $\nu_i$, use the affine coordinate $z_i=X/Y$ on $C_i\setminus\{p\}$. Choose $e_i$
distinct points
\[
p_{i,1},\ldots,p_{i,e_i}\in C_i(\RR)\setminus\{p\}
\]
and put $z_{i,s}=z_i(p_{i,s})$. A homogeneous polynomial of degree $e_i$ vanishing at
these distinct points has the form
\[
F_i(X,Y)=A_i\prod_{s=1}^{e_i}(X-z_{i,s}Y).
\]
Since $F_i(1,0)=A_i$, the common-value condition forces
\[
A_1=\cdots=A_k=A.
\]
If $A=0$, then every $F_i$ vanishes identically. Thus, for a nonzero compatible
collection, we have $A\neq0$. Moreover,
\[
F_i(1,u)=A\prod_{s=1}^{e_i}(1-z_{i,s}u),
\]
and hence
\[
\left.\frac{d}{du}F_i(1,u)\right|_{u=0}=-A\sum_{s=1}^{e_i}z_{i,s}.
\]
Substituting this into~\eqref{eq:concurrent-derivative-relation} and cancelling
$A\neq0$ gives
\begin{equation}\label{eq:concurrent-additive-law}
\sum_{i=1}^k\lambda_i\sum_{s=1}^{e_i}z_{i,s}=\kappa,\qquad\kappa=-\mu.
\end{equation}
Conversely, suppose that \eqref{eq:concurrent-additive-law} holds. Set
\[
F_i(X,Y)=\prod_{s=1}^{e_i}(X-z_{i,s}Y).
\]
Then~$F_i(1,0)=1$ for every $i$, so the common-value
condition is satisfied. Moreover,
\[
\left.\frac{d}{du}F_i(1,u)\right|_{u=0}=-\sum_{s=1}^{e_i}z_{i,s}.
\]
Since \eqref{eq:concurrent-additive-law} holds and $\kappa=-\mu$, we obtain
\[
\sum_{i=1}^k\lambda_i\left.\frac{d}{du}F_i(1,u)\right|_{u=0}=\mu.
\]
Thus \eqref{eq:concurrent-derivative-relation} also holds, with common value $A=1$.
Therefore
\[
(F_1,\ldots,F_k)\in\mathcal{V}=\im R,
\]
so the $F_i$ are the restrictions of an ambient linear form. Hence the chosen $d+1$
points are cohyperplanar.

We have therefore proved
\[
\{p_{i,s}\}_{i,s}\text{ are cohyperplanar}\quad\Longleftrightarrow\quad
\sum_{i=1}^k \lambda_i\sum_{s=1}^{e_i}z_i(p_{i,s})=\kappa.
\]
Choose real numbers $a_{i,s}$ satisfying
\[
\sum_{i=1}^k\lambda_i\sum_{s=1}^{e_i}a_{i,s}=\kappa,
\]
with $a_{i,1},\ldots,a_{i,e_i}$ pairwise distinct for each fixed $i$. Choose
$\varepsilon>0$ sufficiently small so that, for every fixed $i$, the sets
\[
\left\{a_{i,s}+\frac{t}{\lambda_i}:|t|<\varepsilon\right\},\qquad s=1,\ldots,e_i,
\]
are pairwise disjoint. Put $I=(-\varepsilon,\varepsilon)$ and define
\[
\delta_{i,s}(t)=\nu_i\left(\left[a_{i,s}+\frac{t}{\lambda_i}:1\right]\right),\qquad
t\in I.
\]
These maps are injective, and for each fixed $i$ their images are pairwise disjoint.
There are $\sum_{i=1}^k e_i=d+1$ such maps. For parameters $t_{i,s}\in I$, we have
\[
z_i\bigl(\delta_{i,s}(t_{i,s})\bigr)=a_{i,s}+\frac{t_{i,s}}{\lambda_i}.
\]
Therefore
\[
\begin{aligned}
  \sum_{i=1}^k\lambda_i\sum_{s=1}^{e_i} z_i\bigl(\delta_{i,s}(t_{i,s})\bigr)&=
  \sum_{i=1}^k\lambda_i \sum_{s=1}^{e_i}a_{i,s}+ \sum_{i,s}t_{i,s} \\&=
  \kappa+\sum_{i,s}t_{i,s}.
\end{aligned}
\]
By \eqref{eq:concurrent-additive-law}, the corresponding $d+1$ points are therefore
cohyperplanar if and only if
\[
\sum_{i,s}t_{i,s}=0.
\]
Lemma~\ref{lem:additive-parametrization-independence} now gives the linear
independence of any $d$ points chosen from $d$ distinct images. Relabelling the maps
$\delta_{i,s}$ as
\[
\delta_1,\ldots,\delta_{d+1}
\]
completes the proof.
\end{proof}

The preceding parametrizations give the converse of Theorem~\ref{thm:main-1} when
the structured curve spans the ambient space.

\begin{corollary}\label{cor:converse-structure}
Let $C\subset\PP^d_{\RR}$ be one of the curves considered in
Propositions~\ref{prop:irreducible-group-parametrization},
\ref{prop:cyclic-group-parametrization}, or
\ref{prop:concurrent-group-parametrization}. Then $C(\RR)$ contains arbitrarily large
finite sets $S$ of $n$ points determining $\Theta(n^d)$ distinct determined
$(d+1)$-rich hyperplanes.
\end{corollary}

\begin{proof}
In the cyclic and concurrent cases,
Propositions~\ref{prop:cyclic-group-parametrization} and
\ref{prop:concurrent-group-parametrization} give pairwise disjoint local arcs
\[
\delta_1,\ldots,\delta_{d+1}:I\longrightarrow C(\RR)
\]
with
\[
\delta_1(t_1),\ldots,\delta_{d+1}(t_{d+1})
\text{ cohyperplanar}
\quad\Longleftrightarrow\quad
t_1+\cdots+t_{d+1}=0,
\]
and any $d$ points from distinct arcs are linearly independent. In the irreducible
case, let $\kappa$ be the group element given by
Proposition~\ref{prop:irreducible-group-parametrization}. Choose distinct smooth real
points $a_1,\ldots,a_{d+1}$ such that
\[
a_1+\cdots+a_{d+1}=\kappa.
\]
Such points exist: choose the first $d$ points generically and put
\[
a_{d+1}=\kappa-a_1-\cdots-a_d.
\]
Let $G$ denote the one-dimensional real Lie group from
Proposition~\ref{prop:irreducible-group-parametrization}. Identifying its Lie algebra
with $\RR$, let $\phi:\RR\to G$ be the corresponding exponential
homomorphism, with $\phi(0)=0$.

Choose $\eta>0$ sufficiently small that $\phi$ is injective on
$(-(d+1)\eta,(d+1)\eta)$. Put $I=(-\eta,\eta)$ and define
\[
\delta_i(t)=a_i+\phi(t),\qquad i=1,\ldots,d+1.
\]
After shrinking $I$ if necessary, these maps have pairwise disjoint images. Moreover,
\[
\sum_{i=1}^{d+1}\delta_i(t_i)
=\kappa+\phi\left(\sum_{i=1}^{d+1}t_i\right).
\]
Since $\phi$ is injective on the $(d+1)$-fold sum of $I$,
Proposition~\ref{prop:irreducible-group-parametrization} implies that the
corresponding points are cohyperplanar if and only if
\[
\sum_{i=1}^{d+1}t_i=0.
\]
The linear independence assertion follows from
Lemma~\ref{lem:additive-parametrization-independence}.
Choose $\varepsilon>0$ with $[-\varepsilon,\varepsilon]\subset I$.
For each integer $m\ge1$, put
\[
A_m=\left\{\frac{j\varepsilon}{m}:j\in\ZZ,\ |j|\le m\right\},
\qquad
S_m=\bigcup_{i=1}^{d+1}\delta_i(A_m).
\]
Then $|S_m|=\Theta(m)$. There are $\Theta(m^d)$ zero-sum tuples
$(t_1,\ldots,t_{d+1})\in A_m^{d+1}$. Writing $t_i=j_i\varepsilon/m$,
we have $j_{d+1}=-\sum_{i=1}^d j_i$, so there are at most $(2m+1)^d$ such tuples.
Choosing $|j_i|\le\lfloor m/d\rfloor$ for $1\le i\le d$ ensures $|j_{d+1}|\le m$
and gives at least $(2\lfloor m/d\rfloor+1)^d$ tuples.
Each such tuple determines a hyperplane. This hyperplane contains no other point of
$S_m$: if it also contained $\delta_j(u)$, then replacing $\delta_j(t_j)$ by
$\delta_j(u)$ gives another cohyperplanar tuple, so
\[
u+\sum_{i\ne j}t_i=0=t_j+\sum_{i\ne j}t_i,
\]
and hence $u=t_j$. Thus the hyperplane contains exactly $d+1$ points of $S_m$, and
different tuples give different hyperplanes. Consequently
\[
\Theta(m^d)=\Theta(|S_m|^d)
\]
distinct determined $(d+1)$-rich hyperplanes are obtained.

The construction is local. Suppose that the real hyperplane $L_0$ contains no
component of $C$ and cuts out $d+1$ distinct smooth real points.
In the reducible case exactly $e_i$ lie on $C_i$, by degree.
Use these points as the centres of the local parametrizations.
Conversely, a hyperplane constructed above cannot contain a component, since it meets
each chosen arc in just one point by the zero-sum test. After shrinking the
intervals, all hyperplanes in the construction lie in an arbitrarily small
neighbourhood of $L_0$ in the dual projective space.
Let $\mathcal{U}$ be the set of all real hyperplanes containing no component
of $C$ and cutting out $d+1$ distinct smooth real points. The zero tuple in
the construction supplies a member of $\mathcal{U}$. For each member,
all $d+1$ intersections are simple by degree. They persist on disjoint real
arcs by the implicit function theorem. Nearby hyperplanes still contain no
component, so these intersections exhaust the section. Thus $\mathcal{U}$
is nonempty and Euclidean open in the real dual projective space.
\end{proof}

\section{Curves with many determined \texorpdfstring{$(d+1)$}{(d+1)}-rich hyperplanes}\label{sec:main-proof}

We first prove a full-dimensional auxiliary result for a fixed $(d+1)$-tuple of
irreducible curves satisfying a natural general-position condition. Roughly speaking,
this condition rules out the possibility that a subcollection of the curves is already
contained in a linear subspace of the smallest possible dimension. Under this
assumption, sufficiently many determined $(d+1)$-rich hyperplanes force the entire
configuration to span $\PP^d$ and to have the extremal degree and quadratic structure
described below.

After proving this result, we shall deduce Theorem~\ref{thm:main-1} by reducing to a
lower-dimensional linear subspace whenever the general-position condition fails.

\begin{theorem}\label{thm:main-3}
For each $d\geq3$ and $m\geq1$, there exist constants
$C_{d,m}>0$ and $n_0=n_0(d,m)$ such that the following holds. Let $\Gamma_1,\ldots,\Gamma_{d+1}\subset\mathbb{A}^d_{\RR}$ be geometrically
irreducible real algebraic curves of degree at most $m$. Assume that $n\geq n_0$ and
that the following conditions hold.
\begin{enumerate}
\item For every $1\leq k\leq d-1$, no $k$-dimensional affine subspace contains
  $\Gamma_i$ for more than $k$ indices $i$.

\item There exist subsets $S_i\subset\Gamma_i(\RR)$, $i=1,\ldots,d+1$, with
  $|S_i|\le n$, such that, putting
  \[
    S=S_1\cup\cdots\cup S_{d+1},
  \]
  the set $S$ determines at least $C_{d,m}n^{d-1/3}$ distinct determined $(d+1)$-rich
  hyperplanes $H$ satisfying
  \[
    H\cap S=\{p_1,\ldots,p_{d+1}\},\qquad p_i\in S_i \quad\text{for
    }i=1,\ldots,d+1.
  \]
\end{enumerate}
Let $\gamma$ be the reduced union of the projective
closures of the distinct curves among $\Gamma_1,\ldots,\Gamma_{d+1}$. Then $\gamma$
is connected and nondegenerate in $\PP^d$ and
\[
\deg\gamma=d+1,\qquad \dim I_\gamma(2)=\binom d2-1.
\]
Moreover, $\gamma_{\CC}$ is minimal of arithmetic genus one. In particular, if
$\Gamma_1,\ldots,\Gamma_{d+1}$ are distinct, then each $\Gamma_i$ is a line.
\end{theorem}

\subsection{The Elekes--Szab\'{o} theorem and the planar incidence bound}\label{subsec:incidence-bounds}\leavevmode

To prove Theorem~\ref{thm:main-3}, we rely on the following result, which extends the
Elekes-Szab\'{o} theorem~\cite{ES1} to higher dimensions.

By bounded description complexity we mean that the ambient dimension, the number
of polynomial equalities and inequalities in a Boolean description, and their degrees
are bounded. The coefficients may vary.

\begin{theorem}[{\cite[Theorem~A]{CPS}}]\label{thm:ES-general}
Let $s\ge3$, and let $Q\subset\RR^s$ be a semialgebraic set of bounded description
complexity. Assume that the projection of $Q$ onto any $s-1$ coordinates is
finite-to-one. Then exactly one of the following holds.
\begin{enumerate}
\item[\textup{(i)}] There exists a constant $C$, depending only on $s$ and the
  description complexity of $Q$, such that for every choice of finite sets
  $A_i\subset\RR$, with $|A_i|\le n$,
  \[
    |Q\cap(A_1\times\cdots\times A_s)| \le C n^{\,s-1-\gamma_s},
  \]
  where $\gamma_s= 1/6$ when $s=3$, and $\gamma_s= 1/3$ when $s \ge 4$.
\item[\textup{(ii)}] There exist non-empty open sets $U_i\subset\RR$, an open
  neighbourhood $V$ of $0$, and analytic bijections
  \[
    \phi_i:U_i\longrightarrow V
  \]
  with analytic inverses, such that
  \[
    (x_1,\ldots,x_s)\in Q \quad\Longleftrightarrow\quad
    \phi_1(x_1)+\cdots+\phi_s(x_s)=0
  \]
  for all $(x_1,\ldots,x_s)\in U_1\times\cdots\times U_s$.
\end{enumerate}
\end{theorem}
In our application, the arity is $s=d+1$. Since $d\ge3$, we have $s\ge4$, and hence the
incidence alternative gives~$O\!\left(n^{d-1/3}\right)$. Thus a sufficiently large
constant multiple of $n^{d-1/3}$ rules out the incidence alternative.

\begin{remark}
In the complex setting, under the hypotheses of~\cite[Theorem~B]{CPS}, the
corresponding power-saving exponent is $\gamma_s=1/22$ for $s=3$ and $\gamma_s=1/11$
for $s\geq4$. In the group-structure alternative, the variety is in coordinate-wise
correspondence with the relation
\[
\{(g_1,\ldots,g_s)\in G^s:g_1+\cdots+g_s=0_G\},
\]
where $G$ is a one-dimensional complex algebraic group written additively.
\end{remark}

The proof of Theorem~\ref{thm:main-1} also uses the case $s=3$.
For the sets with irreducible complex Zariski closure of dimension two in
Lemma~\ref{lem:planar-exponent}, the exponent $1/6$ can be improved to $2/7$.
We write $Z(f)\subset\CC^3$ for the zero set
of a polynomial $f\in\CC[x_1,x_2,x_3]$.

\begin{theorem}[{Solymosi and Zahl~\cite[Theorem~1.4]{SZ}}]\label{thm:Solymosi-Zahl}
Let $f\in\CC[x_1,x_2,x_3]$ be irreducible. Then at least one of the following holds.
\begin{enumerate}
\item[\textup{(i)}] There exists a constant $K$, depending only on $\deg f$, such that
  for every choice of finite sets $A_i\subset\RR$, with $|A_i|\le n$,
  \[
    |Z(f)\cap(A_1\times A_2\times A_3)|\le Kn^{2-2/7}.
  \]
\item[\textup{(ii)}] The polynomial $f$ is independent of at least one of its variables.
\item[\textup{(iii)}] There exists an algebraic set $Z_0\subset Z(f)$ of dimension at
  most one such that, for every $(p_1,p_2,p_3)\in Z(f)\setminus Z_0$, there are open
  neighbourhoods $D_i\subset\CC$ of $p_i$ and injective holomorphic functions
  $\varphi_i:D_i\to\CC$ with
  \[
    f(x_1,x_2,x_3)=0\quad\Longleftrightarrow\quad
    \varphi_1(x_1)+\varphi_2(x_2)+\varphi_3(x_3)=0
  \]
  for all $(x_1,x_2,x_3)\in D_1\times D_2\times D_3$.
\end{enumerate}
\end{theorem}

For $|A_1|\le |A_2|\le |A_3|$, the bound in~\cite[Theorem~1.4(A)]{SZ}
is a constant multiple of
\[
(|A_1||A_2||A_3|)^{4/7}+|A_2||A_3|^{1/2}+|A_3|.
\]
We use the coordinatewise formulation in~\cite[Theorem~3]{KW},
where the analytic maps are understood to be biholomorphic onto their
respective images, as in~\cite[Theorem~1.1(ii)]{RSZ}.
The real-grid bound is due to Solymosi and Zahl~\cite{SZ}. If~(ii) fails, none of the
three partial derivatives of $f$ is identically zero. Enlarge each $A_i$ to
a subset of $\RR$ of size $n$ and apply that formulation to obtain~(i)
or~(iii).

\begin{lemma}\label{lem:planar-exponent}
Let $Q\subset\RR^3$ satisfy the hypotheses of Theorem~\ref{thm:ES-general} with $s=3$,
and suppose that the Zariski closure of $Q$ in $\CC^3$ is an irreducible surface. If
alternative~\textup{(ii)} of Theorem~\ref{thm:ES-general} does not hold for $Q$, then
\begin{equation}\label{eq:planar-bound}
|Q\cap(A_1\times A_2\times A_3)|\le Kn^{2-2/7}
\end{equation}
for every choice of finite sets $A_i\subset\RR$, with $|A_i|\le n$, where $K$ depends
only on the description complexity of $Q$.
\end{lemma}

\begin{proof}
Let $Z(f)$ be the Zariski closure of $Q$, with $f$ irreducible. Since $Q\subset\RR^3$,
the surface $Z(f)$ is invariant under complex conjugation, and we may take $f$ to have
real coefficients. Write $Q$ as a finite union of sets, each defined by polynomial
equations and strict polynomial inequalities. One of these sets is Zariski dense
in $Z(f)$. It is not open in $\RR^3$, so its description contains a nontrivial equation,
and $f$ divides the corresponding polynomial. Thus $\deg f$ is bounded in terms of the
description complexity of $Q$.

We apply Theorem~\ref{thm:Solymosi-Zahl} to $f$. Alternative~(i)
gives~\eqref{eq:planar-bound}. Alternative~(ii) is impossible. Indeed, if $f$ is
independent of $x_3$, say, then the projection of $Q$ onto the first two coordinates is
contained in the real points of a plane curve. Since this projection is finite-to-one,
$\dim Q\le1$, whereas $Q$ is Zariski dense in a surface.

It remains to show that alternative~(iii) implies alternative~(ii) of
Theorem~\ref{thm:ES-general}. Put $R=Z(f)\cap\RR^3$. Since $Q$ is Zariski dense in
$Z(f)$, both $Q$ and $R$ have dimension two. The points of $Q$ that are not interior to
$Q$ relative to $R$ lie in $\operatorname{cl}_{\mathrm{Eucl}}(R\setminus Q)\setminus(R\setminus Q)$, which has
dimension at most one. Indeed, for the semialgebraic set $A=R\setminus Q$,
if $A\ne\varnothing$ then
$\dim(\operatorname{cl}_{\mathrm{Eucl}}(A)\setminus A)<\dim A\le2$. The sets $Z_0\cap\RR^3$ and $\Sing Z(f)\cap\RR^3$ also have
dimension at most one. Hence there is a point $p=(p_1,p_2,p_3)\in Q\setminus Z_0$ which
is smooth on $Z(f)$ and has a neighbourhood in $R$ contained in $Q$.

Let $D_i$ and $\varphi_i$ be as in~(iii) for this point. Since $\varphi_i$ is injective,
$\varphi_i'(p_i)\ne0$, and we may choose $\lambda\in\CC$ such that
$\lambda\varphi_i'(p_i)$ has nonzero real part for $i=1,2,3$. For real $x$ near $p_i$,
put
\[
\psi_i(x)=\operatorname{Re}\bigl(\lambda\varphi_i(x)-\lambda\varphi_i(p_i)\bigr).
\]
Then $\psi_i$ is real analytic, $\psi_i(p_i)=0$, and $\psi_i'(p_i)\ne0$. Since
$\varphi_1(p_1)+\varphi_2(p_2)+\varphi_3(p_3)=0$, every point $(x_1,x_2,x_3)\in R$
sufficiently close to $p$ satisfies
\[
\psi_1(x_1)+\psi_2(x_2)+\psi_3(x_3)=0.
\]
This equation defines a smooth surface near $p$. As $f$ is real and $p$ is a smooth
point of $Z(f)$, the set $R$ is also a smooth surface near $p$. The first surface
contains the second, so they coincide near $p$, and both coincide with $Q$ there. For
sufficiently small $\varepsilon>0$, let $U_i$ be the open interval around $p_i$ that
$\psi_i$ maps bijectively onto $V=(-\varepsilon,\varepsilon)$. Then
alternative~(ii) of Theorem~\ref{thm:ES-general} holds for $Q$ with
$\phi_i=\psi_i|_{U_i}$.
\end{proof}

\subsection{A generalization of the trisecant lemma}\label{subsec:generalized-trisecant}\leavevmode

\begin{lemma}\label{lem:rank-drop}
Let $3\leq s\leq N$, and let $C_1,\ldots,C_s$ be irreducible curves in $\PP^N_{\CC}$
such that, for every non-empty $I\subseteq\{1,\ldots,s\}$,
\begin{equation}\label{eq:rank-drop-span}
\dim\left\langle\bigcup_{j\in I}C_j\right\rangle\geq |I|.
\end{equation}
Then there is no irreducible variety
\[
Y\subset C_1\times\cdots\times C_s
\]
of dimension $s-1$ such that, for a general $(p_1,\ldots,p_s)\in Y$, the points
$p_1,\ldots,p_s$ are minimally linearly dependent; that is,
\[
\dim\langle p_1,\ldots,p_s\rangle=s-2,
\]
while every $s-1$ of them are linearly independent.
\end{lemma}

\begin{proof}
The proof is by induction on $s$. We first observe that every coordinate projection
\[
\pi_i:Y\to C_i
\]
is dominant. Suppose, after relabelling, that~$\pi_s(Y)=\{q\}$. Since both
\[
Y \quad\text{and}\quad C_1\times\cdots\times C_{s-1}\times\{q\}
\]
are irreducible of dimension $s-1$, we have
\[
\overline{Y}=C_1\times\cdots\times C_{s-1}\times\{q\}.
\]
Since linear dependence is Zariski closed, the points
$p_1,\ldots,p_{s-1},q$ are linearly dependent for every choice of
$p_j\in C_j$ with $j<s$. Let
\[
\sigma_q:\PP^N\dashrightarrow\PP^{N-1}
\]
be the central projection from $q$. For $j<s$, choose a finite subset of
$\sigma_q(C_j\setminus\{q\})$ spanning that image.
Independent representatives would lift, together with $q$, to independent points, a
contradiction.
Applying Rado's theorem~\cite[Theorem~11.2.2]{OxleyMatroid} to vector representatives
of these finite sets gives a nonempty $I\subseteq\{1,\ldots,s-1\}$ such that
\[
\dim\left\langle \bigcup_{j\in I}\sigma_q(C_j\setminus\{q\})
\right\rangle\leq |I|-2.
\]
Lifting this span through the projection from $q$ gives
\[
\dim\left\langle
\bigcup_{j\in I}C_j
\right\rangle\leq |I|-1,
\]
contrary to~\eqref{eq:rank-drop-span}. Hence every $\pi_i$ is
dominant.

The case $s=3$ is a version of the classical trisecant lemma. Our argument follows
the ideas in~\cite[Proposition~2 and proof of Theorem~1]{KKT}.

Suppose first that $s=3$. By the defining property of $Y$, for a
general point~$(p_1,p_2,p_3)\in Y$ we have
\[
\dim\langle p_1,p_2,p_3\rangle=1,
\]
while every pair is linearly independent. Thus $p_1,p_2,p_3$ are three distinct
collinear points. Consider the rational map
\[
\lambda:Y\dashrightarrow\mathbb{G}(1,N),\qquad (p_1,p_2,p_3)\longmapsto\langle
p_1,p_2,p_3\rangle.
\]
We claim that $\lambda(Y)$ has dimension two. Otherwise a general fibre of $\lambda$
would be positive-dimensional. For a fixed line $\ell$, such a fibre is contained in
\[
(C_1\cap\ell)\times(C_2\cap\ell)\times(C_3\cap\ell).
\]
Thus a positive-dimensional fibre implies that $C_j=\ell$ for some $j$. Since there
are only finitely many $C_j$, this forces the image of $\lambda$ to be a single line
$\ell$. The dominance of the coordinate projections would then imply
\[
C_1\cup C_2\cup C_3\subset\ell,
\]
contradicting~\eqref{eq:rank-drop-span}. Hence~$\dim\overline{\lambda(Y)}=2$.

Since a general line in $\lambda(Y)$ contains no component of $C_1\cup C_2\cup C_3$,
every projection of $Y$ onto two coordinates is generically finite and dominant.

Choose a general smooth point $(p_1,p_2,p_3)\in Y$ at which the points
$p_i$ are smooth on their respective curves and all three projections onto pairs of
coordinates are \'etale. Such a point exists since these projections are generically
finite and dominant and we work in characteristic zero.

Put $\ell=\langle p_1,p_2,p_3\rangle$. By varying $p_1$ locally with nonzero velocity
while keeping $p_2$ fixed, we obtain a local analytic path in $Y$. Since the
projection onto the second and third coordinates is also \'etale, the corresponding
velocity of $p_3$ is nonzero.

Choose local homogeneous lifts $v_1(t),v_3(t)$ of the moving points and a fixed lift
$v_2$ of $p_2$. By collinearity, we may write
\[
v_3(t)=a(t)v_1(t)+b(t)v_2,
\]
where $a(0)$ and $b(0)$ are nonzero. Differentiating at $t=0$ gives
\[
v_3'(0)=a'(0)v_1(0)+a(0)v_1'(0)+b'(0)v_2.
\]
Consequently,
\[
v_3'(0)\equiv a(0)v_1'(0)
\pmod{\langle v_1(0),v_2\rangle}.
\]
Write $\ell_i$ for the embedded projective tangent line to $C_i$ at $p_i$
in $\PP^N$. For $i=1,3$, the moving lifts give
$\ell_i=\PP(\linspan\{v_i(0),v_i'(0)\})$.
It follows that $\ell_1$ and $\ell_3$ are contained in a
plane through $\ell$, and hence intersect. Similarly, by keeping $p_1$ fixed, we
conclude that $\ell_2$ and $\ell_3$ intersect.

Since the projections onto pairs of coordinates are dominant, we may fix a general
point $p_3\in C_3$ and conclude that the general tangent lines of $C_1$ and $C_2$
meet the fixed tangent line $L=\ell_3$. By the generality of $p_3$ and the span
condition~\eqref{eq:rank-drop-span}, we may assume that neither $C_1$ nor $C_2$ is
contained in $L$. Consequently, the central projection from $L$ is constant on each
of $C_1$ and $C_2$, since its differential vanishes at a general point of each curve.
Thus $C_1$ and $C_2$ are contained in planes $P_1$ and $P_2$, respectively, both
containing $L$.

By dominance of the pair projections we may take $p_1,p_2\notin L$.
Thus $P_1=\langle L,p_1\rangle=\langle L,p_2\rangle=P_2$ by collinearity
with $p_3\in L$. Finally, since a general
point of $C_3$ lies on a line joining a point of $C_1$ to a point of $C_2$, we obtain
\[
C_1\cup C_2\cup C_3\subset P_1.
\]
This contradicts~\eqref{eq:rank-drop-span} and proves the case $s=3$.

Now let $s\geq4$ and assume the result for $s-1$. Since
$\pi_s\colon Y\rightarrow C_s$ is dominant, choose a general point $q\in C_s$. For
every non-empty $I\subseteq\{1,\ldots,s-1\}$, put
\[
B_I=\left\langle\bigcup_{j\in I}C_j\right\rangle.
\]
If $\dim B_I=|I|$, then $C_s\not\subset B_I$, since otherwise the curves indexed by
$I\cup\{s\}$ would span a space of dimension $|I|$, contradicting
\eqref{eq:rank-drop-span}. Thus $C_s\cap B_I$ is finite. We may therefore choose $q$
outside all these exceptional intersections.

Let
\[
\sigma_q:\PP^N\dashrightarrow\PP^{N-1}
\]
be a central projection from $q$, and put
\[
C'_j=\overline{\sigma_q(C_j\setminus\{q\})}, \qquad j=1,\ldots,s-1.
\]
One can see that for every non-empty $I\subseteq\{1,\ldots,s-1\}$ we have
\[
\dim\left\langle\bigcup_{j\in I}C'_j\right\rangle\geq |I|.
\]
Indeed, projection from $q$ can decrease the dimension of $B_I$ by at most one. Thus,
if~$\dim B_I\geq |I|+1$, then the projected span still has dimension at least $|I|$,
whether or not $q\in B_I$. The only critical case is
\[
\dim B_I=|I|.
\]
For such $I$, our choice of $q$ ensures that $q\notin B_I$, and hence projection
preserves the dimension of $B_I$.

For general $q$, the fibre of $\pi_s$ has dimension $s-2$. Choose an irreducible
component~$F\subset\pi_s^{-1}(q)$ which meets the open subset of $Y$ on which the
tuples are minimally dependent. Project the first $s-1$ coordinates of $F$ from $q$,
and let
\[
Y'\subset C'_1\times\cdots\times C'_{s-1}
\]
be the closure of the image. By the preceding span inequality applied to singletons,
every $C'_j$ is a curve. Each projection $C_j\dashrightarrow C'_j$ is
nonconstant, so every fibre on its domain of definition is finite.
Thus the product projection has finite fibres on the dense open subset of $F$ where
it is defined. Consequently,
\[
\dim Y'=\dim F=s-2.
\]

Now let
\[
(p_1,\ldots,p_{s-1},q)\in F
\]
be general. Since these $s$ points are minimally dependent, they span an
$(s-2)$-plane. After projecting from $q$, the points
\[
\sigma_q(p_1),\ldots,\sigma_q(p_{s-1})
\]
therefore span an $(s-3)$-plane, and so they are linearly dependent.

They are in fact minimally dependent. Indeed, if some $s-2$ of the projected points
were linearly dependent, then the corresponding $s-2$ original points together with
$q$ would also be linearly dependent, contradicting the minimal dependence of
\[
p_1,\ldots,p_{s-1},q.
\]
Thus a general point of $Y'$ is a minimally dependent $(s-1)$-tuple. Hence
$C'_1,\ldots,C'_{s-1}$ and $Y'$ satisfy the hypotheses of the lemma with $s$ replaced
by $s-1$, contradicting the induction hypothesis.
\end{proof}

\subsection{The full-dimensional case}\label{subsec:full-dimensional-case}\leavevmode

\begin{proof}[Proof of Theorem~\ref{thm:main-3}]\leavevmode\par\nopagebreak
\proofstep{The cohyperplanarity variety}
Write $c=C_{d,m}$, to be chosen sufficiently large in terms of $d,m$,
and take $n$ sufficiently large in terms of $d,m,c$.
Let $\mathcal{H}$ be the family in hypothesis~\textup{(2)}. For each
$H\in\mathcal{H}$, choose an ordered tuple
\[
\bigl(p_1(H),\ldots,p_{d+1}(H)\bigr),
\qquad p_i(H)\in S_i,
\]
obtained from $H\cap S$. Since $H$ is determined by these points,
distinct hyperplanes give distinct tuples. Thus, with
\[
\mathcal{T}=\left\{\bigl(p_1(H),\ldots,p_{d+1}(H)\bigr):H\in\mathcal{H}\right\},
\]
we have
\begin{equation}\label{eq:main3-selected-tuples-red}
|\mathcal{T}|=|\mathcal{H}|\ge c n^{d-1/3}.
\end{equation}

For $p_i=(x_{i1},\ldots,x_{id})\in\Gamma_i$, let
\[
D(p_1,\ldots,p_{d+1})=
\det\begin{pmatrix}
  x_{11}&\cdots&x_{1d}&1\\
  \vdots&&\vdots&\vdots\\
  x_{d+1,1}&\cdots&x_{d+1,d}&1
\end{pmatrix},
\]
and put
\[
Y=\Gamma_1\times\cdots\times\Gamma_{d+1},
\qquad X=Y\cap Z(D).
\]
Then $\mathcal{T}\subset X(\RR)$.

For each $i$, a point chosen as $p_i(H)$ extends to a spanning $d$-tuple from
$H\cap S$. Thus a fixed point occurs in this position for at most $((d+1)n)^{d-1}$
hyperplanes.
Since $|\mathcal{H}|\ge cn^{d-1/3}$, we have $|S_i|\gg_d c n^{2/3}>m$ for $n$ large.
By B\'ezout, every hyperplane containing $S_i$ contains $\Gamma_i$.
Hence the real affine span of $S_i$ is the affine span of $\Gamma_i$, and
complexifying the corresponding projective span gives the span of the complex
projective closure of $\Gamma_i$.
Write $\overline{\Gamma_i}$ for the projective closure of $\Gamma_i$ over $\RR$.

\begin{claim}\label{claim:independence}
For every non-empty $I\subseteq\{1,\ldots,d+1\}$,
\begin{equation}\label{eq:main3-rank-condition-red}
  \dim\linspan\left(\bigcup_{i\in I}\widehat\Gamma_i\right)\ge |I|,
  \qquad
  \widehat\Gamma_i=\{(p,1):p\in\Gamma_i(\RR)\}\subset\RR^{d+1}.
\end{equation}
Moreover, if $|I|\le d$, then after projective closure and
complexification,
\begin{equation}\label{eq:main3-projective-rank}
  \dim\left\langle\bigcup_{i\in I}(\overline{\Gamma_i})_{\CC}\right\rangle\ge |I|.
\end{equation}

Indeed, if the first inequality failed for $r=|I|\ge2$, the affine span
of the curves indexed by $I$ would have dimension at most $r-2$. For
$r=2$ this is impossible, while for $r\ge3$ any $r-1$ of these curves
would contradict hypothesis~\textup{(1)} with $k=r-2$. The case $r=1$ is
immediate. The second inequality follows similarly from
hypothesis~\textup{(1)} with $k=r-1$ for $2\le r\le d$, and is clear for
$r=1$.

Choose a finite basis $B_i\subseteq\{(p,1):p\in S_i\}$ of
$\linspan(\widehat\Gamma_i)$. By~\eqref{eq:main3-rank-condition-red} and Rado's
theorem~\cite[Theorem~11.2.2]{OxleyMatroid}, there are representatives
$b_i=(q_i,1)\in B_i$ which are linearly independent. Hence
$D(q_1,\ldots,q_{d+1})\ne0$, so $D|_Y\not\equiv0$.
\end{claim}

Passing to complexifications, the geometric irreducibility of the
$\Gamma_i$ implies that
\[
Y_{\CC}=(\Gamma_1)_{\CC}\times\cdots\times(\Gamma_{d+1})_{\CC}
\]
is irreducible of dimension $d+1$. By Claim~\ref*{claim:independence},
$X_{\CC}=Y_{\CC}\cap Z(D)$ is a proper hypersurface, so every
irreducible component of $X_{\CC}$ has dimension $d$, and their
number and degrees are bounded in terms of $d$ and $m$.

\begin{claim}\label{claim:grid-bound}
If $\varnothing\ne I\subseteq\{1,\ldots,d+1\}$ and
\[
  W\subseteq\prod_{i\in I}(\Gamma_i)_{\CC}
\]
is an algebraic set of dimension $r$ whose total degree $\deg_{\mathrm{tot}}W$,
that is, the sum of the degrees of all its irreducible components, is bounded in
terms of $d$ and $m$, then
\[
  \left|W\cap\prod_{i\in I}S_i\right|=O_{d,m}(n^r).
\]

Indeed, $W$ has $O_{d,m}(1)$ irreducible components,
each of bounded degree. The zero-dimensional components
contribute at most $O_{d,m}(1)$ grid points in total.
For each positive-dimensional irreducible component $W'$,
the trivial bound of Bays and Breuillard
\cite[Lemma~7.1]{BaysBreuillard} gives
\[
  \left|W'\cap\prod_{i\in I}S_i\right|
  =O_{d,m}(n^{\dim W'}).
\]
Here the coarse general position assumption is automatic,
since every proper irreducible closed subvariety of
$(\Gamma_i)_{\CC}$ is a point.
Summing over all irreducible components proves the claim.
\end{claim}

\proofstep{Selection of an irreducible component}
Since $X_{\CC}$ has only $O_{d,m}(1)$ irreducible components,
by~\eqref{eq:main3-selected-tuples-red}, some irreducible component
$X_0\subset X_{\CC}$ contains at least $a_{d,m}c n^{d-1/3}$ selected tuples,
for some $a_{d,m}>0$ independent of $c$. Let $\sigma$ denote coordinatewise complex conjugation. If $X_0$ were
not defined over $\RR$, its real selected tuples would lie in
$X_0\cap\sigma(X_0)$. This intersection of distinct irreducible components
has dimension at most $d-1$, contrary to Claim~\ref*{claim:grid-bound}.

\proofstep{Elimination of exceptional loci}
For $i=1,\ldots,d+1$, let $\Delta_i\subset X_0$ be the locus on which
the $d$ points with the $i$th coordinate omitted fail to span a
hyperplane. We first treat the case
\[
X_0\not\subset\Delta_i\qquad(i=1,\ldots,d+1).
\]
Then each $X_0\cap\Delta_i$ has dimension at most $d-1$, so after
deleting their union there remain
\begin{equation}\label{eq:main3-rank-good-red}
\Omega_{d,m}(c n^{d-1/3})
\end{equation}
selected tuples for which every $d$ coordinates span their common
hyperplane.

For each $i$, consider the coordinate-forgetting map
\[
\rho_i:X_0\longrightarrow\prod_{j\ne i}(\Gamma_j)_{\CC}.
\]
It is generically finite. Indeed, each fibre is contained in the curve $(\Gamma_i)_{\CC}$; if
the generic fibre were positive-dimensional, it would have dimension one and the
image would have dimension $d-1$. On the selected tuples
in~\eqref{eq:main3-rank-good-red}, however, $\rho_i$ is injective: the remaining $d$
points determine the hyperplane, and hence the selected ordered tuple.
The Zariski closure $\overline{\rho_i(X_0)}$ would therefore have
dimension $d-1$ and contain $\Omega_{d,m}(c n^{d-1/3})$ points of the grid
$\prod_{j\ne i}S_j$. Since $\rho_i$ is a linear coordinate projection, the degree of
this closure is at most $\deg X_0$, contradicting Claim~\ref*{claim:grid-bound}.

Since both source and target have dimension $d$, $\rho_i$ is dominant. By standard
elimination theory, we may choose a non-empty Zariski-open set $V_i$, of complexity
bounded in terms of $d$ and $m$, over which its fibres are finite.

Choose a generic real linear functional $\ell:\RR^d\to\RR$
which is non-constant on every $\Gamma_i$ and injective on $S$, and set
\[
\pi_i=\ell|_{\Gamma_i},\qquad \pi=\pi_1\times\cdots\times\pi_{d+1}.
\]
Each $\pi_i$ has finite fibres.
We use the same symbols for these maps after extension of scalars to $\CC$.

On $X_0\setminus\bigcup_i\Delta_i$, let
\begin{equation}\label{eq:rational-map}
h:X_0\dashrightarrow(\PP^d_{\CC})^*
\end{equation}
send a tuple to its common hyperplane. The map $h$ is generically
finite. Otherwise choose a general point
$p=(p_1,\ldots,p_{d+1})$ in a positive-dimensional fibre, with
$\rho_i(p)\in V_i$ for all $i$, and lying on no other component of
$X_{\CC}$. If $H=h(p)$, then
\[
h^{-1}(H)\subset\bigl((\Gamma_1)_{\CC}\cap H\bigr)\times\cdots\times\bigl((\Gamma_{d+1})_{\CC}\cap H\bigr),
\]
so some $(\Gamma_i)_{\CC}$ is contained in $H$. Keeping the other $d$ points fixed and
varying $p_i$ along $(\Gamma_i)_{\CC}$ gives an irreducible curve in $X_{\CC}$ through $p$.
Since $p$ lies on no other component, the curve lies in $X_0$, contradicting
finiteness of the fibre of $\rho_i$ through $p$.
Thus $h$ is generically
finite and, since both spaces have dimension $d$, dominant.

Let $\Gamma_i^\vee\subset(\PP^d_{\CC})^*$ be the dual variety of the
projective closure of $(\Gamma_i)_{\CC}$. Define $\mathcal{B}\subset X_0$ to be
the union of the closures of the loci
\[
X_0\cap\Delta_i,
\quad X_0\setminus\rho_i^{-1}(V_i),
\quad h^{-1}(\Gamma_i^\vee),
\]
together with the loci where $p_i$ is singular on $(\Gamma_i)_{\CC}$ or
$\pi_i$ is ramified, the singular locus of $X_0$, and its intersections
with the other components of $X_{\CC}$.
Each of these exceptional loci has bounded algebraic description complexity in terms
of $d$ and $m$. By standard elimination theory and B\'ezout's inequality,
\[
\deg_{\mathrm{tot}}\mathcal{B}=O_{d,m}(1).
\]
Moreover, each of these loci is contained in a proper closed subset of $X_0$, so
that~$\dim\mathcal{B}\leq d-1$. Hence Claim~\ref*{claim:grid-bound} shows that
\[
X_0^\circ:=X_0(\RR)\setminus\mathcal{B}(\CC)
\]
still contains at least
\begin{equation}\label{eq:main3-very-good-red}
a_{d,m}c n^{d-1/3}-b_{d,m}n^{d-1}
\end{equation}
selected tuples, where $b_{d,m}>0$ is independent of $c$.

\proofstep{Construction of a regular standard system}
Put $A_i=\pi_i(S_i)$ and $Q=\pi(X_0^\circ)$. Then $|A_i|\le n$, the set
$Q\subset\RR^{d+1}$ is semialgebraic of bounded description
complexity, and $\pi$ is injective on the selected tuples. Thus~\eqref{eq:main3-very-good-red} gives
\begin{equation}\label{eq:main3-Q-rich-red}
|Q\cap(A_1\times\cdots\times A_{d+1})|
\ge a_{d,m}c n^{d-1/3}-b_{d,m}n^{d-1}.
\end{equation}
The projection of $Q$ onto any $d$ coordinates is finite-to-one: after
fixing those scalar coordinates, the finiteness of the fibres of the
$\pi_j$ leaves only finitely many possible tuples $(p_j)_{j\ne i}$,
and $\rho_i^{-1}(V_i)$ then gives only finitely many choices for $p_i$.

We may therefore apply Theorem~\ref{thm:ES-general} with $s=d+1$. Its incidence alternative gives an upper bound
$K_{d,m}n^{d-1/3}$, where $K_{d,m}$ is independent of $c$. Choose $c$
sufficiently large in terms of $d,m$ so that $a_{d,m}c>K_{d,m}$.
Then, for sufficiently large $n$, this contradicts~\eqref{eq:main3-Q-rich-red}. Hence there are open intervals $U_i$, an
open neighbourhood $V\subset\RR$ of $0$, and analytic
bijections $\phi_i:U_i\to V$ with analytic inverses such that
\begin{equation}\label{eq:main3-additive-red}
(x_1,\ldots,x_{d+1})\in Q
\quad\Longleftrightarrow\quad
\phi_1(x_1)+\cdots+\phi_{d+1}(x_{d+1})=0
\end{equation}
for $(x_1,\ldots,x_{d+1})\in U_1\times\cdots\times U_{d+1}$.

Choose
$$t=(t_1,\ldots,t_{d+1})\in Q\cap(U_1\times\cdots\times U_{d+1})$$ and
$p=(p_1,\ldots,p_{d+1})\in X_0^\circ$ with $\pi(p)=t$. Thus
\[
\pi_i(p_i)=t_i\in U_i.
\]
Shrinking around $p_i$, choose pairwise disjoint real analytic arcs
$W_i\subset\Gamma_i(\RR)$ on which~$\pi_i$ is an analytic diffeomorphism onto an interval
in $U_i$. Since $p\in X_0^\circ$, we may shrink the $W_i$ so that their product
misses $\mathcal{B}$ and every other component of $X_{\CC}$. Namely,
\[
X(\RR) \cap (W_1 \times \dots \times W_{d+1})=X_0^\circ \cap (W_1 \times \dots
\times W_{d+1}).
\]
Moreover, under the product diffeomorphism $\pi$, its image is a
$d$-dimensional analytic submanifold of the smooth hypersurface in
\eqref{eq:main3-additive-red}. The inclusion of smooth manifolds of equal
dimension is locally open. After shrinking once more, the two agree
locally. Thus, with $\varphi_i=\phi_i\circ\pi_i|_{W_i}$, we have
\begin{equation}\label{eq:main3-additive-arcs-red}
q_1,\ldots,q_{d+1}\text{ are cohyperplanar}
\quad\Longleftrightarrow\quad
\varphi_1(q_1)+\cdots+\varphi_{d+1}(q_{d+1})=0
\end{equation}
for $q_i\in W_i$.

Let $H_0=h(p)$, where $h$ is the rational map in \eqref{eq:rational-map}. By the
definition of $X_0^\circ$, every~$d$ of the $p_i$ span $H_0$, and $H_0$ meets each
$\Gamma_i$ transversely at $p_i$. Hence, by the implicit function theorem, after
shrinking the $W_i$ there is a neighbourhood $\mathcal{U}$ of $H_0$ such that every
$H\in\mathcal{U}$ meets each $W_i$ in exactly one point $q_i(H)$; by openness,
every~$d$ of these points span $H$. Consequently, the $W_i$ form a regular
$(d+1)$-standard system, and \eqref{eq:main3-additive-arcs-red} gives its additive
cohyperplanarity relation.

\proofstep{Degree, quadrics and arithmetic genus}
Let $\gamma$ be the reduced union of the projective
closures of the distinct curves among $\Gamma_1,\ldots,\Gamma_{d+1}$. Applying
Theorem~\ref{thm:main-2} to the regular standard system $W_1,\ldots,W_{d+1}$, we
obtain a reduced nondegenerate algebraic curve $\Gamma\subset\PP^d_{\RR}$ whose real locus contains
\[
W'_1\cup\cdots\cup W'_{d+1},
\]
where each $W'_i\subseteq W_i$ is a nonempty open subarc, and such that
\[
\deg\Gamma=d+1,
\qquad
\dim I_\Gamma(2)=\binom d2-1.
\]
The real locus $(\overline{\Gamma_i}\cap\Gamma)(\RR)$ contains $W'_i$ and
is therefore infinite. Since $\overline{\Gamma_i}$ is geometrically irreducible,
it is an irreducible component of $\Gamma$. Hence
\[
\gamma\subseteq\Gamma.
\]
Moreover, $H_0$ contains the $d+1$ distinct points $p_1,\ldots,p_{d+1}$ of $\gamma$,
and no irreducible component of $\gamma$ is contained in $H_0$. Therefore
\[
\deg\gamma\ge d+1.
\]
Since $\gamma\subseteq\Gamma$ and $\deg\Gamma=d+1$, we obtain
$\gamma=\Gamma$. Consequently,
\[
\langle\gamma\rangle=\PP^d,
\qquad
\deg\gamma=d+1,
\qquad
\dim I_\gamma(2)=\binom d2-1.
\]
To see that $\gamma$ is geometrically connected, choose a general $H\in\mathcal{U}$
containing no component of~$\gamma$. The $d+1$ points $q_i(H)$ exhaust
the scheme-theoretic intersection $H\cap\gamma$, since
$\deg\gamma=d+1$, and form a projective frame in $H$.
Applying Lemma~\ref{lem:connectedness} to $\gamma_{\CC}$ and
$H_{\CC}$ shows that $\gamma$ is geometrically connected.

We now show that $\gamma_{\CC}$ satisfies degree-span minimality. Let
$D\subsetneq\gamma_{\CC}$ be a proper connected subcurve, and put
\[
e=\deg D,\qquad s=\dim\langle D\rangle.
\]
Since $D$ is a proper subcurve, we have $e\leq d$. Moreover, $H_{\CC}\cap D$ consists of
$e$ distinct points of the projective frame $H_{\CC}\cap\gamma_{\CC}$. These points are
linearly independent. Hence
\[
e-1=\dim\langle H_{\CC}\cap D\rangle
\leq\dim(H_{\CC}\cap\langle D\rangle)=s-1.
\]
Consequently, $e\leq s$, and therefore $\deg D\neq\dim\langle D\rangle+1$. Thus
$\gamma_{\CC}$ satisfies degree-span minimality. By
Corollary~\ref{cor:quadrics-imply-minimal-genus-one}, $\gamma_{\CC}$ is minimal of
arithmetic genus one.

If the $\Gamma_i$ are distinct, then
\[
d+1=\deg\gamma=\sum_{i=1}^{d+1}\deg\Gamma_i,
\]
so every $\Gamma_i$ has degree one and hence is a line. This proves the
theorem provided $X_0\not\subset\Delta_i$ for every $i$.

\proofstep{Exclusion of the linearly dependent case}
It remains to exclude $X_0\subset\Delta_i$. Suppose this holds for some
$i$, and choose a minimal subset
\[
J\subseteq\{1,\ldots,d+1\}\setminus\{i\}
\]
for which the points $(p_j)_{j\in J}$ are linearly dependent identically on $X_0$.
Put $s=|J|$. Since $X_0$ contains selected tuples with pairwise distinct coordinates,
we must have $s\ge3$: a single projective point is never linearly dependent, while
two projective points are linearly dependent only if they coincide. Let
\[
\rho_J:X_0\longrightarrow\prod_{j\in J}(\Gamma_j)_{\CC},
\qquad
Y_J=\overline{\rho_J(X_0)}.
\]
Every fibre of $\rho_J$ is contained in the product of the $d+1-s$ omitted curves.
Therefore, every fibre of $\rho_J$ has dimension at most $d+1-s$, so
$\dim Y_J\ge s-1$. On the other hand, $Y_J$ lies in the proper locus of
linearly dependent $s$-tuples; properness follows from
Claim~\ref*{claim:independence}. Hence
$\dim Y_J\le s-1$, and therefore $\dim Y_J=s-1$. By the minimality of $J$,
a general point $(p_j)_{j \in J}$ of $Y_J$ is minimally linearly dependent.

Finally,~\eqref{eq:main3-projective-rank} gives, for every non-empty
$I\subseteq J$,
\[
\dim\left\langle\bigcup_{j\in I}(\overline{\Gamma_j})_{\CC}\right\rangle
\ge |I|.
\]
Take the closure of $Y_J$ in the product of the complex projective closures of the
curves indexed by $J$. This closure is irreducible of dimension $s-1$, and its
general tuple is still minimally dependent.
The preceding span inequalities give all the hypotheses of Lemma~\ref{lem:rank-drop},
a contradiction. Hence no such
$\Delta_i$ contains $X_0$, and the proof is complete.
\end{proof}

\subsection{Dimension reduction}\label{subsec:dimension-reduction}\leavevmode

\begin{lemma}\label{lem:hyperplanes-containing-V}
Let $V\subset\PP^d$ be a $k$-plane, with $1\leq k\leq d-1$, and let
\[
S_1,\ldots,S_{d+1}\subset\PP^d(\RR),\qquad |S_i|\leq n.
\]
Let $\mathcal{H}$ be a family of distinct hyperplanes such that, for every
$H\in\mathcal{H}$, there exist points
\[
p_i(H)\in S_i,\qquad 1 \le i\le d+1,\quad H=\langle
p_1(H),\ldots,p_{d+1}(H)\rangle.
\]
Assume moreover that~$S_1,\ldots,S_{k+1}\subset V(\RR)$. Then the number of hyperplanes
$H\in\mathcal{H}$ containing $V$ is
\[
O_d(n^{d-k-1}).
\]
\end{lemma}

\begin{proof}
If $V\subset H$, then
\[
H=\left\langle V,p_{k+2}(H),\ldots,p_{d+1}(H) \right\rangle.
\]
Since $\dim V=k$ and $\dim H=d-1$, the hyperplane $H$ is determined by $V$ together
with at most $d-k-1$ of these remaining points. There are $O_d(1)$ choices of their
indices and at most $n^{d-k-1}$ choices of the points. Hence there are
$O_d(n^{d-k-1})$ such hyperplanes.
\end{proof}

\begin{lemma}\label{lem:subspace-reduction}
Let $S_1,\ldots,S_{d+1}\subset\PP^d(\RR)$ be pairwise disjoint, with $|S_i|\leq n$, and
put
\[
S=S_1\cup\cdots\cup S_{d+1}.
\]
Suppose that a family $\mathcal{H}$ of $M$ distinct determined $(d+1)$-rich
hyperplanes satisfies
\[
H\cap S=\{p_1(H),\ldots,p_{d+1}(H)\}, \qquad p_i(H)\in S_i.
\]
Assume that, for some $k$-plane $V\subset\PP^d$
with $1\leq k\leq d-1$, we have~$S_1,\ldots,S_{k+1}\subset V(\RR)$. Then
$S_1\cup\cdots\cup S_{k+1}$ determines at least
\[
\frac{M-O_d(n^{d-k-1})}{n^{d-k}}
\]
distinct determined $(k+1)$-rich hyperplanes in $V$.
\end{lemma}

\begin{proof}
By Lemma~\ref{lem:hyperplanes-containing-V}, only
$O_d(n^{d-k-1})$ members of $\mathcal{H}$ contain $V$.
For each remaining $H$, put $L_H=H\cap V$.
Then $L_H$ is a hyperplane of $V$ containing
$p_1(H),\ldots,p_{k+1}(H)$. These points span $L_H$,
since otherwise adjoining the remaining $d-k$ points
would give a space of dimension at most
$(k-2)+(d-k)=d-2$, contradicting the fact that
the entire tuple spans $H$.

Moreover, since $H$ is $(d+1)$-rich,
\[
L_H\cap(S_1\cup\cdots\cup S_{k+1})
=\{p_1(H),\ldots,p_{k+1}(H)\}.
\]
Thus $L_H$ is a determined $(k+1)$-rich hyperplane in $V$.
Each $L_H$ has at most $n^{d-k}$ extensions to an ambient
hyperplane $H$, since $L_H$ together with the remaining
$d-k$ points determines $H$. The claimed bound follows.
\end{proof}

\subsection{Necessity of the geometric conditions}\label{subsec:necessary-conditions}\leavevmode

\begin{proof}[Proof of Theorem~\ref{thm:main-1}, forward direction]\leavevmode\par\nopagebreak
\proofstep{Selection of the irreducible components}
Let $\mathcal{H}$ be the family of determined $(d+1)$-rich hyperplanes, so
$|\mathcal{H}|\ge c_{d,r}n^{d-2/7}$. Colour the points of $S$ independently and
uniformly with $d+1$ colours. A fixed member of~$\mathcal{H}$
is rainbow with probability
\[
\frac{(d+1)!}{(d+1)^{d+1}}>0.
\]
Hence, after passing to a positive proportion of $\mathcal{H}$, we may
write
\[
H\cap S=\{p_1(H),\ldots,p_{d+1}(H)\},
\]
where $p_i(H)$ has colour $i$.

Since $C$ has only $O_r(1)$
irreducible components, a further
pigeonhole argument gives fixed irreducible components
$\Gamma_1,\ldots,\Gamma_{d+1}\subset C$ and a subfamily
$\mathcal{H}_0$ with
\[
|\mathcal{H}_0|\gg_{d,r}c_{d,r}n^{d-2/7},
\qquad
p_i(H)\in\Gamma_i(\RR)
\quad(H\in\mathcal{H}_0).
\]
Let $S_i$ be the points of colour $i$ on $\Gamma_i$ which occur in
$\mathcal{H}_0$. Then the $S_i$ are pairwise disjoint, $|S_i|\le n$, and
\[
H\cap(S_1\cup\cdots\cup S_{d+1})
=\{p_1(H),\ldots,p_{d+1}(H)\}
\qquad(H\in\mathcal{H}_0).
\]

For fixed
$p\in S_i$, the hyperplanes of $\mathcal{H}_0$ with $p_i(H)=p$ are
determined by $p$ together with at most $d-1$ further points of~$S$;
there are therefore $O_d(n^{d-1})$ of them. Hence
\[
|S_i|\gg_{d,r}n^{5/7}.
\]
By Lemma~\ref{eq:real-points-bound}, each $\Gamma_i$ is therefore geometrically
irreducible for large $n$.

\proofstep{Reduction to the full-dimensional case}
We now impose the general-position condition of
Theorem~\ref{thm:main-3}. If it holds for
$\Gamma_1,\ldots,\Gamma_{d+1}$, set $k=d$ and $V=\PP^d$.
Otherwise choose $k$ minimal such that, after relabelling,
\[
\Gamma_1,\ldots,\Gamma_{k+1}\subset V\simeq\PP^k.
\]
The case $k=1$ is impossible: every $H\in\mathcal{H}_0$ would contain
$V$, whereas Lemma~\ref{lem:hyperplanes-containing-V} gives only
$O_d(n^{d-2})$ such hyperplanes. Thus $k\ge2$.

If $k<d$, Lemma~\ref{lem:subspace-reduction} gives
\[
\gg_{d,r}c_{d,r}n^{k-2/7}
\]
distinct determined $(k+1)$-rich hyperplanes in $V$ arising from
$S_1,\ldots,S_{k+1}$. For $k=d$ we use $\mathcal{H}_0$ itself.
By construction, and by the
minimality of $k$ when $k<d$, the curves
$\Gamma_1,\ldots,\Gamma_{k+1}$ satisfy the general-position hypothesis
inside $V$.

Choose a real affine chart $U\subset V$ containing
$S_1\cup\cdots\cup S_{k+1}$ and meeting each of the curves
$\Gamma_1,\ldots,\Gamma_{k+1}$. The projective closures in $V$ of the affine curves
$\Gamma_i\cap U$ are precisely the original curves $\Gamma_i$.

For $k\ge3$, let $C_{k,r}$ be the constant in Theorem~\ref{thm:main-3}.
Since $c_{d,r}\ge1$ and $n^{k-2/7}/n^{k-1/3}=n^{1/21}$, the number
of distinct determined $(k+1)$-rich hyperplanes in $V$ is at least
$C_{k,r}n^{k-1/3}$ for $n$ sufficiently large in terms of $d,r$.
The threshold in Theorem~\ref{thm:main-3} depends only on $k,r$, independently
of any subsequent increase of $c_{d,r}$.

If $k\ge3$, Theorem~\ref{thm:main-3}, applied to the
affine curves $\Gamma_i\cap U$ in $U\simeq\mathbb{A}^k_{\RR}$, yields a connected subcurve
$\gamma\subset C$ nondegenerate in $V$ with
\[
\deg\gamma=k+1,
\qquad
\dim I_{\gamma/V}(2)=\binom{k}{2}-1.
\]
Moreover, $\gamma_{\CC}$ is minimal of arithmetic genus one.

\proofstep{The planar case}
If $k=2$, we follow the planar argument of Elekes and
Szab\'{o}~\cite[Theorem~4.1]{ES}. The argument in the proof of
Theorem~\ref{thm:main-3}, up to the construction of a regular standard system,
applies also when $k=2$, with Lemma~\ref{lem:planar-exponent} in place of
Theorem~\ref{thm:ES-general}. In this case, $X_0\not\subseteq\Delta_i$ for every $i$,
since the selected triples consist of pairwise distinct points and any two distinct
points span a line. For $k=2$ we keep the factor $c_{d,r}$. Colouring and
selecting components cost bounded factors. Lemma~\ref{lem:subspace-reduction} gives
at least $a'_{d,r}c_{d,r}n^{12/7}-O_d(n^{-1})$ lines for some $a'_{d,r}>0$.
We choose $X_0$ from a bounded number of components. The exceptional sets remove
$O_{d,r}(n)$ triples and $\pi$ is injective on the grid. Thus the planar analogue
of~\eqref{eq:main3-Q-rich-red} gives
\[
|Q\cap(A_1\times A_2\times A_3)|\ge a_{d,r}c_{d,r}n^{12/7}-b_{d,r}n,
\]
with $a_{d,r}>0$ and both constants independent of $c_{d,r}$.
For large $n$ the right-hand side is positive, so $X_0^\circ$ is nonempty. Each of its
points is a smooth real point of $X_0$, so $X_0^\circ$ is Zariski dense in the irreducible
surface $X_0$. Since $\pi$ has finite fibres, the
Zariski closure of $Q=\pi(X_0^\circ)$ is an irreducible surface, and
Lemma~\ref{lem:planar-exponent} applies to $Q$. Choose $a_{d,r}c_{d,r}$
strictly larger than the constant $K$ in that lemma. For large $n$
this excludes the bound~\eqref{eq:planar-bound}, so
alternative~\textup{(ii)} of Theorem~\ref{thm:ES-general} holds for $Q$.

We thus obtain three non-empty real analytic arcs $W_i\subset\Gamma_i(\RR)$,
$i=1,2,3$, forming a regular standard system. Let $H_0$ be the central line
intersecting these arcs transversely at three distinct points $p_1,p_2,p_3$, and let
$\mathcal{U}$ be the corresponding open family of lines.

Choose affine coordinates such that $H_0$ is the $y$-axis. By transversality, after
shrinking the arcs and relabelling them if necessary, they are the graphs of three
continuous functions $\alpha_1,\alpha_2,\alpha_3$ on a common open
interval~$J$ containing $0$, with
\[
\alpha_1(x)<\alpha_2(x)<\alpha_3(x)
\qquad (x\in J).
\]

Since the points $p_1,p_2,p_3$ are distinct and~$\mathcal{U}$ is open, we may shrink
$J$ further so that every line joining points on two distinct graphs belongs to
$\mathcal{U}$. By the uniqueness condition of our standard system, such a line
intersects each graph in at most one point.

The additive collinearity relation is preserved under these restrictions. Thus the
three graphs form a standard system in the sense of \cite[Definition~3.4]{ES}, with
collinearity described by $(\RR,+)$. By~\cite[Lemma~3.8]{ES}, these arcs are
contained in a cubic.
Since the $\Gamma_i$ are geometrically irreducible, their
reduced union
\[
\gamma=(\Gamma_1\cup\Gamma_2\cup\Gamma_3)_{\mathrm{red}}
\subset C
\]
is contained in this cubic.

Moreover, a general line in the region of the standard system contains three distinct
points of $\gamma$ and contains no irreducible component of $\gamma$. Hence
$\deg\gamma\ge3$, and therefore $\deg\gamma=3$. Thus $\gamma_{\CC}$ is a reduced
plane cubic and is minimal of arithmetic genus one. With $d'=k$,
\[
V=\langle\gamma\rangle\simeq\PP^{d'},
\qquad
\deg\gamma=d'+1,
\qquad
\dim I_{\gamma/V}(2)=\binom{d'}2-1.
\]
In both cases, each irreducible component of $\gamma$ is geometrically irreducible and
contains a nonempty smooth real arc. Since distinct irreducible components intersect
in only finitely many points, each component contains a smooth
real point of $\gamma$.

\proofstep{A transverse section}
We have proved~\textup{(\ref{cond:extremal-curve})} with $d'=k$. If $k=d$,
there is nothing further to show. Suppose that $k<d$ and put $t=d-k$.
In both cases $k\ge3$ and $k=2$, the curve $\gamma$ is the reduced union of
the first $k+1$ indexed curves after relabelling. We return to the family
$\mathcal{H}_0$ with this fixed assignment of components.

Discard the hyperplanes containing a component of $C_{\CC}$ or passing
through a singular point of $C_{\CC}$. Through any fixed point, even a complex
point, there are at most $O_d(n^{d-1})$ determined hyperplanes. Indeed, a
representative of that point can be extended to a basis of the vector space
of the hyperplane using $d-1$ representatives of points of $S$ in it.
For each of the at most $r$ components it suffices to fix one point on it.

The number of singular points is also bounded in terms of $d,r$. To see this,
project $C_{\CC}$ generically to the plane. The projection is finite and
birational onto its reduced image, hence an isomorphism over the smooth
locus of the image. The plane curve has degree at most $r$, so it has at
most $r(r-1)$ singular points by intersection with a general polar. Each
fibre contains at most $r$ points by the degree bound. Thus we discard only
$O_{d,r}(n^{d-1})$ hyperplanes. Since
$|\mathcal{H}_0|\gg_{d,r}c_{d,r}n^{d-2/7}$, some $H$ remains for all
sufficiently large $n$.

Put $L=H\cap V$. The first $k+1$ selected points exhaust the proper section
$L\cap\gamma$, which has degree $k+1$. It is therefore reduced and consists
of smooth real points of $\gamma$. Write $q_1,\ldots,q_t$ for the remaining
selected points. Since all $d+1$ points span $H$,
\[
H=\langle L,q_1,\ldots,q_t\rangle.
\]
Also $\langle H,V\rangle=\PP^d$. Thus the representatives of the $q_i$
span the $t$-dimensional quotient by the vector space underlying $V$, and
hence form a basis of that quotient. In particular, all $q_i$ lie outside $V$.

Keep $L$ fixed and vary the $q_i$ on disjoint smooth real arcs of $C$ outside
$V$. For sufficiently short arcs, independence modulo $V$ persists and the
resulting hyperplane still contains no component of $C_{\CC}$. Fix all
points except $q_i$. Then
\[
M_i=\langle L,q_j:j\ne i\rangle
\]
has codimension two in $\PP^d$. Projection from $M_i$ sends a point $x$
on the $i$th arc to the hyperplane $\langle M_i,x\rangle$ in the pencil
through $M_i$. This map is nonconstant on the component containing the arc,
since otherwise the current hyperplane would contain that component.
In characteristic zero the differential of this map of curves vanishes
at only finitely many smooth points of its domain. At $x$ it vanishes
precisely when the tangent line at $x$ lies in $\langle M_i,x\rangle$.

Transversality at the $i$th point is therefore open in the product of the
arcs and dense there, since it holds for all but finitely many choices on
each such slice. The intersection of these $t$ open dense sets is nonempty.
Choose a tuple in it and let $H_0$ be the resulting hyperplane. Independence
modulo $V$ gives $H_0\cap V=L$, so $H_0$ satisfies
\textup{(\ref{cond:local-section})} with $L_0=L$.

It remains to justify the assumptions that $n$ is sufficiently
large. Fix a choice $c_0=c_0(d,r)\ge1$ of the constant $c_{d,r}$ satisfying all the
requirements above, including the exclusion of the planar incidence alternative. For
this fixed choice, the preceding argument proves the forward direction whenever
$n\ge N=N(d,r)$, for some sufficiently large
$N$.

We now choose
\[
c_{d,r}\ge\max\left\{c_0,\frac{N^{2/7}}{d!}\right\}.
\]
Indeed, since every determined hyperplane is spanned by some $d$ points of $S$, the
hypothesis implies
\[
c_{d,r}n^{d-2/7}
\le \binom nd
\le \frac{n^d}{d!}.
\]
Thus $n\ge(d!c_{d,r})^{7/2}\ge N$, and the preceding argument applies. This completes the
proof of the forward direction.
\end{proof}

\subsection{The converse construction}\label{subsec:converse-construction}\leavevmode

\begin{proof}[Proof of Theorem~\ref{thm:main-1}, converse direction]
Suppose that $C$ contains a subcurve $\gamma$ satisfying
\textup{(\ref{cond:extremal-curve})} and~\textup{(\ref{cond:local-section})}
of Theorem~\ref{thm:main-1}.
Put
\[
V=\langle\gamma\rangle\simeq\PP^{d'}, \qquad t=d-d'.
\]
By Theorem~\ref{thm:structure-of-curves}, the curve $\gamma$ is of one of the
types considered in Corollary~\ref{cor:converse-structure}. If $t=0$, that
corollary, applied in $V=\PP^d$, gives arbitrarily large finite sets
$S\subset\gamma(\RR)$ determining~$\Theta(|S|^d)$ distinct determined $(d+1)$-rich
hyperplanes. Thus the converse follows in this case.

Assume now that $t>0$ and choose $H_0,L_0,q_1,\ldots,q_t$ as in
\textup{(\ref{cond:local-section})}. Since $H_0\cap V=L_0$ and
$H_0=\langle L_0,q_1,\ldots,q_t\rangle$, the representatives of the $q_i$
are independent modulo the vector space underlying $V$.

By Corollary~\ref{cor:converse-structure}, together with the
locality observation at the end of its proof, we may centre the construction on
$\gamma$ at $L_0$. Thus, for arbitrarily large $m$, there is a set
\[
S_\gamma\subset\gamma(\RR),\qquad |S_\gamma|=\Theta(m),
\]
determining~$\Theta(m^{d'})$ distinct hyperplanes $L\subset V$, each containing
exactly $d'+1$ points of $S_\gamma$, and all these hyperplanes $L$ may be taken
arbitrarily close to $L_0$.

Choose pairwise disjoint sufficiently small smooth real arcs
\[
I_i\subset (C\setminus V)(\RR),\qquad q_i\in I_i,
\qquad i=1,\ldots,t.
\]
By transversality at the $q_i$, after shrinking the arcs if
necessary, there exists a neighbourhood $\mathcal{U}$ of $H_0$
in the dual projective space such that every hyperplane in
$\mathcal{U}$ meets each $I_i$ in at most one point.

Since independence modulo $V$ is an open condition, by shrinking
the arcs further and taking the hyperplanes $L$ sufficiently
close to $L_0$, we may assume that for every such $L$ and every
choice $x_i\in I_i$, the span
\[
H=\langle L,x_1,\ldots,x_t\rangle
\]
is a hyperplane belonging to $\mathcal{U}$ and satisfies
\[
H\cap V=L,\qquad H\cap I_i=\{x_i\}
\quad(i=1,\ldots,t).
\]

For each $i$, choose $B_i\subset I_i$ with $|B_i|=m$, and put
\[
S=S_\gamma\cup B_1\cup\cdots\cup B_t.
\]
Then $|S|=\Theta(m)$. For every such $L$ and every
$(x_1,\ldots,x_t)\in B_1\times\cdots\times B_t$, we have
\[
H\cap S=(L\cap S_\gamma)\cup\{x_1,\ldots,x_t\}.
\]
These $(d'+1)+t=d+1$ points span $H$.
Moreover, $H$ uniquely determines $L$ and each $x_i$ by
the intersection identities above. Hence we obtain
\[
\Theta(m^{d'})\,m^t=\Theta(m^d)=\Theta(|S|^d)
\]
distinct determined $(d+1)$-rich hyperplanes.
This proves the converse.
\end{proof}

\shortheading{The local spanning condition}
For a subcurve $\gamma$ satisfying \textup{(\ref{cond:extremal-curve})} of
Theorem~\ref{thm:main-1} with $d'<d$, one could require that
\[
V\not\subset H,\qquad
H=\big\langle H\cap V,\;\bigl(H\cap(C\setminus V)\bigr)(\RR)\big\rangle
\]
for every real hyperplane $H$ in a nonempty Zariski-open subset of the dual
projective space. This implies \textup{(\ref{cond:local-section})}. Indeed,
by the last paragraph of the proof of Corollary~\ref{cor:converse-structure},
the hyperplanes whose restrictions to $V$ cut $\gamma$ properly in $d'+1$
distinct smooth real points form a nonempty Euclidean-open set. We can choose
$H_0$ in this set satisfying the displayed condition, avoiding the singular
points of $C$ and meeting $C$ transversely. The last two requirements exclude
only a proper algebraic subset, since the tangent hyperplanes at each smooth
point form a family of dimension $d-2$. We can then choose $d-d'$ points of
$\bigl(H_0\cap(C\setminus V)\bigr)(\RR)$ extending $H_0\cap V$ to a spanning set of $H_0$.

\begin{example}
The converse fails. In $\PP^3$ with coordinates $[x:y:z:w]$, put
$C=\gamma\cup D$, where
\[
\begin{aligned}
  \gamma&:\quad z=0,\qquad y^2w=x^3-xw^2,\\
  D&:\quad x=2w,\quad y^2+(z-2w)^2=w^2.
\end{aligned}
\]
The plane $y=0$ meets the smooth cubic $\gamma$ simply at $x/w=-1,0,1$
and the conic $D$ simply at $z/w=1,3$. Either point of the conic suffices
in \textup{(\ref{cond:local-section})}. Yet $y=2w$ and all sufficiently
nearby real planes miss $D(\RR)$. For each such plane $H$, all real points
of $H\cap C$ lie in $V=\{z=0\}$, so the displayed spanning condition fails.
This nonempty Euclidean-open set of planes is Zariski dense.
\end{example}

\section{Applications}\label{sec:applications}

\subsection{Algebraic curves with many \texorpdfstring{$(d+2)$}{(d+2)}-rich hyperspheres}

For a finite set $S\subset\RR^d$, a hypersphere is called a \emph{determined
$(d+2)$-rich hypersphere} if it contains exactly $d+2$ points of $S$ and these points
determine the hypersphere uniquely. In projective space, every hypersphere contains the
absolute quadric
\[
\Sigma_\infty:\qquad x_0=0,\qquad \sum_{i=1}^d x_i^2=0.
\]
A hypersphere has equation $\|x\|^2-2a\cdot x+b=0$, with $b<\|a\|^2$.
Generic means that $(a,b)$ lies outside a proper algebraic subset of the coefficient
space, subject to this inequality.

\begin{definition}
Let $C$ be a real algebraic curve in $\mathbb{A}^d_{\RR}$
of degree $r$, and let $K$ be a generic hypersphere.
We call $C$ \emph{$l$-spherical} if the total
intersection multiplicity of the complex projective
closures of $C$ and $K$ along $\Sigma_\infty$ is $2l$.
The \emph{spherical degree} of $C$ is $r-l$.
\end{definition}
The length at infinity is even because $\Sigma_\infty$ has no real points and
conjugate local lengths agree.
For $d=2$, a generic circle meets $C$ at each circular point with intersection
multiplicity equal to the multiplicity of $C$ at that point. In the definition of circular degree in~\cite[Definition~2.2]{LMMSSZ},
we allow repeated factors in the auxiliary equation. If the equation
has degree $2k$ and contains the projective closure of $C$, the residual
factor has degree $2k-r$. Multiplicity at least $k$ at each circular
point therefore requires $k\le l+2k-r$, or $k\ge r-l$.
Since $2l\le r$ by B\'ezout, multiplying the equation of the closure
by $z^{r-2l}$, where $z=0$ is the line at infinity, attains equality.
Thus the circular degree equals the spherical degree. Our definition
makes explicit the multiplicity convention in \cite{LS1}.

By inversion of $C$ about $a$ we mean the reduced Zariski closure in $\PP^d_{\RR}$ of the image of
the algebraic open subset of $C$ where $\|x-a\|^2\ne0$ under
\[
x\longmapsto a+\frac{x-a}{\|x-a\|^2}.
\]
Here and below $\|x\|^2$ denotes the polynomial $\sum_{i=1}^d x_i^2$,
also after extension of scalars to $\CC$.
For a projective curve with no component contained in the hyperplane at infinity,
we compute the spherical degree and form the lift using its affine part.

\begin{theorem}\label{thm:rich-hyperspheres}
For every $d\ge2$ and $r\ge1$, there exist constants
$c=c(d,r)>0$ and $n_0=n_0(d,r)$ such that the following holds.
Let $C\subset\mathbb{A}^d_{\RR}$ be a real algebraic curve of degree at most $r$, and let
$S\subset C(\RR)$ consist of $n\ge n_0$ points determining at least $cn^{d+1-1/3}$
distinct determined $(d+2)$-rich hyperspheres.
Then, up to inversion, $C$ contains a subcurve $\gamma$ spanning a linear subspace
$\PP^{d'}\subset\PP^d$, where $d'\ge2$ is even, such that $\deg\gamma=d'+1$,
$\gamma_{\CC}$ is minimal of arithmetic genus one, and $\gamma$
has spherical degree $d'/2+1$.
\end{theorem}

\begin{proof}
\proofstep{Lifting}
Put $D=d+1$ and write $X=(X_1,\ldots,X_d)$. The map
\[
\Phi\colon\mathbb{A}^d_{\RR}\longrightarrow\PP^D_{\RR},\qquad
x\longmapsto[1:x:\|x\|^2]
\]
is an isomorphism onto the affine part $X_0\ne0$ of the smooth quadric
\[
\mathcal{M}:\quad X_0X_D=X_1^2+\cdots+X_d^2.
\]
A hypersphere $K$ with equation $\|x\|^2-2a\cdot x+b=0$ corresponds to
the hyperplane
\[
H_K:\quad X_D-2a\cdot X+bX_0=0.
\]
In particular, $H_K\cap\Phi(S)=\Phi(K\cap S)$. If the points of $K\cap S$
determine $K$ uniquely, they affinely span $\RR^d$. Indeed, otherwise the
linear equations they impose on $(a,b)$ would have a positive-dimensional
affine space of solutions. The strict inequality $b<\|a\|^2$ would then
hold for infinitely many nearby solutions. Since the last affine coordinate
on $H_K$ is an affine function of the others, the lifted points span $H_K$.
Distinct hyperspheres give distinct hyperplanes. Thus $S'=\Phi(S)$ determines
at least $cn^{D-1/3}$ distinct determined $(D+1)$-rich hyperplanes.
For a curve $E$, the notation $\overline{\Phi(E)}$ denotes the projective
closure of its algebraic image under $\Phi$.

We record the degree of the lift. Let $E\subset\mathbb{A}^d_{\RR}$ be any reduced curve
of degree $e$ and spherical degree $s$. A generic hypersphere cuts total
length $2e$ on its complex projective closure, of which $2(e-s)$ lies at
infinity. On the other hand, the corresponding $H_K$ avoids the finitely
many points at infinity of $\overline{\Phi(E)}$. Indeed, hyperplanes of the
displayed form fill an affine chart of the dual space as $(a,b)$ varies,
and the parameters of genuine hyperspheres are Zariski dense in this chart.
The affine isomorphism preserves intersection lengths, so
\[
\deg\overline{\Phi(E)}=2s.
\]
This calculation is additive over the components, even when they share
points at infinity, by additivity of intersection with a Cartier divisor.
In particular, $C'=\overline{\Phi(C)}$ has degree at most $2r$.

\proofstep{Selecting the components}
Applying the same colouring and pigeonhole argument as at the
beginning of the proof of Theorem~\ref{thm:main-1}, we obtain
a subfamily $\mathcal{H}_0$ of size
\[
|\mathcal{H}_0|\ge b_{d,r}c\,n^{D-1/3},
\qquad b_{d,r}>0,
\]
fixed irreducible components $\Gamma_1,\ldots,\Gamma_{D+1}$
of $C'$, possibly repeated, and pairwise disjoint sets
$S_i\subset S'\cap\Gamma_i(\RR)$ such that
\[
H\cap S'=\{p_1(H),\ldots,p_{D+1}(H)\},
\qquad p_i(H)\in S_i
\quad(H\in\mathcal{H}_0).
\]
Since each point of $S'$ belongs to at most
$\binom{n-1}{D-1}$ determined hyperplanes, we have
$|S_i|\gg_{d,r}c n^{2/3}$ for every $i$.
By Lemma~\ref{eq:real-points-bound}, each $\Gamma_i$ is
therefore geometrically irreducible for sufficiently large $n$.

\proofstep{Dimension reduction}
Choose the least $1\le k<D$ for which $k+1$ indexed components lie in a
real $k$-plane $U$, and relabel them first. If no such $k$ exists, put
$k=D$ and $U=\PP^D$. No three distinct real points of the affine paraboloid
are collinear. A vertical line meets it once, and on any other line the
equation of the paraboloid is quadratic with nonzero leading coefficient.
Thus $k=1$ is impossible since each $S_i$ has at least three points.

If $k=2$, the first three selected points of each $H\in\mathcal{H}_0$ span
$U$. Every such $H$ would contain $U$, whereas
Lemma~\ref{lem:hyperplanes-containing-V} bounds the number of these
hyperplanes by $O_D(n^{D-3})$. This contradicts the lower bound for
$|\mathcal{H}_0|$. Thus $k\ge3$.

For $k<D$, Lemma~\ref{lem:subspace-reduction} gives at least
\[
\frac{|\mathcal{H}_0|-O_D(n^{D-k-1})}{n^{D-k}}
\ge a_{d,r}c\,n^{k-1/3}
\]
distinct determined $(k+1)$-rich hyperplanes in $U$ for all sufficiently
large $n$, where we may take $a_{d,r}=b_{d,r}/2$. As in the proof of that
lemma, each section $H\cap U$ counted here meets $S_1\cup\cdots\cup S_{k+1}$
in precisely the first $k+1$ selected points, which span the section.
For $k=D$ the same lower bound follows directly from $\mathcal{H}_0$.

The chart $X_0\ne0$ cuts out an affine $k$-space in $U$ containing all
these points. By minimality of $k$, no affine $j$-plane in this chart,
$1\le j<k$, contains more than $j$ of the indexed curves, since its
projective closure would contain their projective closures. Choose $c\ge1$ sufficiently large in terms of $d,r$ so that
$a_{d,r}c\ge C_{k,2r}$ for each $3\le k\le D$, where $C_{k,2r}$ is the
constant in Theorem~\ref{thm:main-3}. We may then apply that theorem to the
first $k+1$ affine curves, with degree bound $2r$. Only finitely many values
of $k$ occur, so a single threshold $n_0(d,r)$ suffices.

\proofstep{A frame and the parity of the degree}
Let $\Delta$ be the reduced union of the distinct curves among
$\Gamma_1,\ldots,\Gamma_{k+1}$. By Theorem~\ref{thm:main-3}, $\Delta$
spans $U$, lies on $\mathcal{M}$ by construction, and satisfies
\begin{equation}\label{eq:lifted-sphere-curve}
\deg\Delta=k+1,\qquad
\dim I_{\Delta/U}(2)=\binom{k}{2}-1.
\end{equation}
The proof of that theorem gives disjoint real affine arcs, one on each
indexed curve, and a nonempty open family of hyperplanes of $U$ meeting
the arcs in $k+1$ points, any $k$ of which span the hyperplane. Choose
such a hyperplane $B$ containing no component of $\Delta$. The $k+1$
points exhaust the degree of the section $B\cap\Delta$, so they are
smooth points of $\Delta$ and form a projective frame in $B$.

The hyperplane $X_0+X_D=0$ has no real point on $\mathcal{M}$, since
on it the quadric equation becomes $X_0^2+\sum_{i=1}^d X_i^2=0$.
Every component of $\Delta$ contains a real arc, so this hyperplane
contains no component. Its section of $\Delta_{\CC}$ consists of conjugate
pairs with equal local lengths. Consequently $k+1$ is even.

\proofstep{Inversion and projection}
Choose a frame point $p=\Phi(u)$. Translation by $-u$ lifts to the
projective automorphism of $\mathcal{M}$ given by
\[
[X_0:X:X_D]\longmapsto
[X_0:X-uX_0:X_D-2u\cdot X+\|u\|^2X_0].
\]
Follow this by the involution interchanging $X_0$ and $X_D$. The composite
sends $p$ to $P_\infty=[0:0:\cdots:0:1]$ and $\Phi(x)$ to
\[
[\|x-u\|^2:x-u:1].
\]
For $\|x-u\|^2\ne0$, projection from $P_\infty$ by forgetting $X_D$ thus
gives the affine point $(x-u)/\|x-u\|^2$. Translating back by $u$ gives
precisely inversion about $u$.
More generally, suppose no component of $C_{\CC}$ lies in
$\sum_{j=1}^d(x_j-u_j)^2=0$. Then the domain of inversion is dense in
each component. The above automorphisms, followed by the lifted
translation by $u$, therefore carry the projective closure of the lift
of $C$ onto that of the inverted curve. By the degree formula for the
lift, inversion about $u$ preserves spherical degree in this case.

Continue to write $U,B,\Delta,p$ for their transforms, so $p=P_\infty$.
This is the only real point of $\mathcal{M}$ at infinity. Hence the
chart $X_0\ne0$ is dense in each component of $\Delta$, since every
component contains a real arc. On this chart projection identifies
$\mathcal{M}$ with affine space. Consequently the components of $\Delta$
map birationally onto distinct components of their reduced image closure
$\gamma$. Up to the final translation, $\gamma$ is a subcurve of the
inverted curve. It spans the projected space $V\simeq\PP^{k-1}$,
since any hyperplane of $V$ containing it would lift to a hyperplane
of $U$ containing $\Delta$.

On the normalization of $\Delta$, the hyperplanes of $U$ through $p$
have just one base point, the unique point above $p$. Its multiplicity
is one because $p$ is smooth and a general hyperplane through $p$ avoids
its tangent direction. Removing this base point gives the linear system
defining projection. Since the component maps are birational with distinct
images, the degree of the moving part is
\[
\deg\gamma=\deg\Delta-1=k.
\]
The remaining $k$ frame points project to a projective frame in the
image $B'$ of $B$. Indeed, any $k-1$ of them are linearly independent
modulo $p$ because together with $p$ they span $B$. No component of
$\gamma$ lies in $B'$, since its inverse image would lie in $B$.
Thus the $k$ points exhaust $B'\cap\gamma$ scheme-theoretically.

\proofstep{Quadrics and minimality}
Put $m=k-1$. Choose coordinates $[Y_0:\cdots:Y_m:Z]$ on $U$ in which
$p=[0:\cdots:0:1]$ and projection is $[Y:Z]\mapsto[Y]$. Every quadric
through $\Delta$ vanishes at $p$ and hence has a unique expression
\[
Q=Q_0(Y)+ZL(Y)
\]
with $Q_0$ quadratic and $L$ linear. The map $Q\mapsto L$ has kernel
$I_{\gamma/V}(2)$, identified by pullback under projection. In the chart
$Z=1$, the differential of $Q$ at $p$ is $L$. All these linear forms
annihilate a fixed nonzero tangent vector of $\Delta$ at $p$, so the
map has rank at most $m$. By~\eqref{eq:lifted-sphere-curve},
\[
\dim I_{\gamma/V}(2)\ge\binom{k}{2}-1-m=\binom m2-1.
\]

For $m\ge3$, apply Lemma~\ref{lem:frame-section-criterion} to the frame
in $B'$ and a subspace of $I_{\gamma/V}(2)$ of dimension $\binom m2-1$.
This gives equality. After complexification, Lemma~\ref{lem:connectedness}
gives connectedness. If $A$ is a proper connected subcurve of
$\gamma_{\CC}$ of degree $e$, then $e\le m$ and $A$ meets $B'$ in $e$
linearly independent points of the frame. Hence
\[
e-1=\dim\langle A\cap B'\rangle
\le\dim(\langle A\rangle\cap B')=\dim\langle A\rangle-1.
\]
Thus $\gamma_{\CC}$ is degree-span minimal, and
Corollary~\ref{cor:quadrics-imply-minimal-genus-one} yields minimality of
arithmetic genus one. If $m=2$, then $\gamma_{\CC}$ is a reduced plane
cubic. It is connected of arithmetic genus one, and its proper connected
subcurves are lines or plane conics of arithmetic genus zero. The equality
for quadrics also holds, since no nonzero conic contains a reduced cubic.

Finally, the affine inverse of projection is the lift $\Phi$, so the
projective closure of the lift of the affine part of $\gamma$ is the
transformed curve $\Delta$. By the degree formula proved above, the
spherical degree of $\gamma$ is
\[
\frac{\deg\Delta}{2}=\frac{k+1}{2}=\frac m2+1.
\]
Translation preserves all these properties, including spherical degree
since it takes hyperspheres to hyperspheres. Translating back by $u$
gives the result with $d'=m\ge2$, which is even since $k+1$ is even.
\end{proof}

For an irreducible curve the construction gives the following sharper
conclusion.

\begin{theorem}\label{thm:many-hyperspheres}
For every $d\geq 3$ and $r\geq 1$, there exist constants
$c=c(d,r)>0$ and $n_0=n_0(d,r)$ such that the following holds. Let
$C\subset\mathbb{A}^d_{\RR}$ be a nondegenerate irreducible real algebraic curve
of degree at most $r$, and let $S\subset C(\RR)$ consist of $n\geq n_0$ points
determining at least $c n^{d+1-1/3}$ distinct determined
$(d+2)$-rich hyperspheres. Then, after applying an inversion if necessary,
\[
\deg C=d+1,
\qquad
\dim I_C(2)=\binom d2-1.
\]
Moreover, $C_{\CC}$ is minimal of arithmetic genus one, and $C$ has spherical degree
$d/2+1$. In particular, $d$ is even.
\end{theorem}

\begin{proof}
Use the notation of the proof of Theorem~\ref{thm:rich-hyperspheres}, and choose
the constants $c$ and $n_0$ as in that theorem, increasing $n_0$ if necessary.
The lifted curve $C'$ is irreducible and spans $\PP^D$. Indeed, if it
lay in a hyperplane, every $H_K$ would equal that hyperplane, since the
lifted points on $H_K$ span it. For large $n$ there are at least two
distinct such hyperplanes.

Thus all the indexed components equal $C'$, so $k=D$, $\Delta=C'$ and
$m=d$. The projected curve $\gamma$ is the whole inverted curve, up to
translation. The degree and spherical degree formulas in the proof of
Theorem~\ref{thm:rich-hyperspheres} give $d+1$ and $d/2+1$, respectively,
and that proof gives both minimality of arithmetic genus one and
$\dim I_\gamma(2)=\binom d2-1$ (see also~\cite[Theorem~1.1]{Lvov} for the
upper bound). In particular, $d$ is even.
\end{proof}

\begin{corollary}\label{cor:odd-spheres}
Let $d\ge3$ be odd and let $r\ge1$. Let $S$ be a set of $n$ points on a real algebraic
curve of degree at most $r$ in $\mathbb{A}^d_{\RR}$, and suppose that no $d+1$ points of $S$ lie on a
$(d-2)$-sphere or a $(d-2)$-flat. Then at most $O_{d,r}(n^{d+1-1/3})$ hyperspheres
contain exactly $d+2$ points of $S$.
\end{corollary}

\begin{proof}
Each such hypersphere is determined by the points of $S$ on it, since otherwise these
points would lie in a hyperplane, and hence on a $(d-2)$-sphere. Suppose that there are
at least $cn^{d+1-1/3}$ of them, with $c$ and $n$ as in
Theorem~\ref{thm:rich-hyperspheres}, and use the notation of its proof. A $(D-2)$-plane
meets the affine paraboloid in the lift of a subset of a $(d-2)$-sphere or a
$(d-2)$-flat, so by assumption any $D$ points of $S'$ span a hyperplane. Suppose that
$k<D$. By Lemma~\ref{lem:hyperplanes-containing-V}, some $H\in\mathcal{H}_0$ does not
contain $U$. The first $k+1$ selected points of $H$ then lie in the $(k-1)$-plane
$H\cap U$. Together with $D-k-1$ of the remaining selected points of $H$, they form a
set of $D$ points contained in a $(D-2)$-plane, a contradiction. Hence $k=D$, and
$d'=k-1=d$ is even, contrary to assumption.
\end{proof}

\begin{remark}
Theorem~\ref{thm:rich-hyperspheres} also covers $d=2$.
For every $r\ge1$ there exist constants $c=c(r)>0$ and $n_0=n_0(r)$ such that if an
irreducible real plane curve of degree at most $r$ supports $n\ge n_0$ points
determining at least $cn^{8/3}$ distinct determined $4$-rich circles, then, up to
inversion, it is a possibly singular circular cubic, that is, a cubic through the two complex circular points at infinity. Indeed, $d'=2$ and the cubic is the whole
inverted curve by irreducibility. Its spherical degree is two, so the total
intersection multiplicity at infinity with a generic circle is two, one at
each of the conjugate circular points.
\end{remark}

\subsection{Algebraic curves with many \texorpdfstring{$(d+2)$}{(d+2)}-rich hyperplanes}

We first state a direct consequence of Theorem~\ref{thm:main-3}.

\begin{lemma}\label{lem:nondegenerate-full-dimensional}
For every $d\ge3$ and $r\ge1$, there exist constants
$c=c(d,r)>0$ and $n_0=n_0(d,r)$ such that the following holds. Let
\[
\Gamma_1,\ldots,\Gamma_{d+1}\subset\PP^d_{\RR}
\]
be geometrically irreducible real algebraic curves of degree at most $r$.
Let $S_i\subset\Gamma_i(\RR)$, with $|S_i|\le n$, be pairwise disjoint, where $n\ge n_0$,
and put $S=S_1\cup\cdots\cup S_{d+1}$. Suppose that there are at least
$c n^{d-1/3}$ distinct hyperplanes $H$ satisfying
\[
H\cap S=\{p_1(H),\ldots,p_{d+1}(H)\},
\qquad p_i(H)\in S_i,
\]
such that every $d$ of these points span $H$. Let $\Gamma$ be the reduced union of
the distinct curves among $\Gamma_1,\ldots,\Gamma_{d+1}$. Then $\Gamma$ is connected,
spans $\PP^d$, and
\[
\deg\Gamma=d+1,
\qquad
\dim I_\Gamma(2)=\binom d2-1.
\]
Moreover, $\Gamma_{\CC}$ is minimal of arithmetic genus one. If
$\Gamma_1,\ldots,\Gamma_{d+1}$ are distinct, then each $\Gamma_i$ is a line.
\end{lemma}

\begin{proof}
Take $c=C_{d,r}$, the constant in Theorem~\ref{thm:main-3} with $m=r$,
and take $n_0$ sufficiently large in terms of $d,r$.
It suffices to verify the general-position hypothesis of
Theorem~\ref{thm:main-3}. Suppose that, after relabelling,
$\Gamma_1,\ldots,\Gamma_{k+1}$ lie in a $k$-plane $V$,
where $1\le k\le d-1$. Since every $d$ selected points
span $H$, the first $k+1$ selected points are linearly
independent and hence span $V$. Thus every such hyperplane
contains $V$. By Lemma~\ref{lem:hyperplanes-containing-V},
there are only $O_d(n^{d-k-1})$ such hyperplanes,
contradicting the assumed lower bound for sufficiently
large $n$.

Choose a real affine chart $U\subset\PP^d$ containing all the points of $S$ and
meeting every $\Gamma_i$. Applying Theorem~\ref{thm:main-3} to the affine curves
$\Gamma_i\cap U$, with degree bound $m=r$, gives the desired
conclusion for their projective closures.
\end{proof}

\begin{theorem}\label{thm:many-d+2-rich-hyperplanes}
For every $d\ge3$ and $r\ge1$, there exist constants
$c=c(d,r)>0$ and $n_0=n_0(d,r)$ such that the following holds. Let $C\subset\PP^d_{\RR}$ be an algebraic curve of degree at most
$r$, and let $S\subset C(\RR)$ be a set of $n\ge n_0$ points. Suppose that $S$ determines
at least $cn^{d-1/3}$ distinct determined $(d+2)$-rich hyperplanes $H$ such that
every $d$ points of $H\cap S$ span $H$. Then $C$ contains $d+2$ concurrent lines.
\end{theorem}

\begin{proof}
Let $\mathcal{H}$ be the given family. Applying the same colouring
and pigeonhole argument as at the beginning of the proof of
Theorem~\ref{thm:main-1}, now with $d+2$ colours, we obtain
a subfamily $\mathcal{H}_0$ of size
\[
|\mathcal{H}_0|\ge b_{d,r}c n^{d-1/3},
\qquad b_{d,r}>0,
\]
fixed irreducible components $\Gamma_1,\ldots,\Gamma_{d+2}$
of $C$, possibly repeated, and pairwise disjoint sets
$S_i\subset S\cap\Gamma_i(\RR)$ such that
\[
H\cap S=\{p_1(H),\ldots,p_{d+2}(H)\},
\qquad p_i(H)\in S_i
\quad(H\in\mathcal{H}_0).
\]
Since each point of $S$ belongs to at most
$\binom{n-1}{d-1}$ determined hyperplanes, we have
$|S_i|\gg_{d,r}c n^{2/3}$ for every $i$.
By Lemma~\ref{eq:real-points-bound}, each $\Gamma_i$ is
therefore geometrically irreducible for sufficiently large $n$.

For each $a=1,\ldots,d+2$, let $\Gamma^{(a)}$ be the
reduced union of the distinct curves among $\Gamma_j$,
$j\ne a$. Choosing $c$ sufficiently large in terms of
$d,r$, we may apply Lemma~\ref{lem:nondegenerate-full-dimensional}
to the remaining $d+1$ families, with degree bound $r$.
Thus $\Gamma^{(a)}$ spans $\PP^d$, has degree $d+1$,
and $\Gamma^{(a)}_{\CC}$ is minimal of arithmetic genus one.

We claim that the $\Gamma_i$ are pairwise distinct.
Suppose, for example, that $\Gamma_1=\Gamma_2$.
Then every $H\in\mathcal{H}_0$ contains $d+2$ distinct
points of $\Gamma^{(1)}$. Since $\deg\Gamma^{(1)}=d+1$,
B\'ezout's theorem implies that $H$ contains an irreducible
component of $\Gamma^{(1)}$.
Fixing one point on each component, we see that there are
at most $O_d(n^{d-1})$ such hyperplanes, contradicting
the lower bound for $|\mathcal{H}_0|$ for sufficiently
large $n$.

Since the $\Gamma_i$ are pairwise distinct and
$\deg\Gamma^{(a)}=d+1$ for every $a$, each $\Gamma_i$
is a line, which we denote by $L_i$.
By Theorem~\ref{thm:structure-of-curves}, applied to
$\Gamma^{(a)}_{\CC}$, the $d+1$ lines
$L_j$, $j\ne a$, are either concurrent or form a cycle.

The cyclic alternative is impossible. If, after relabelling,
$L_1,\ldots,L_{d+1}$ form a cycle, then
$L_2,\ldots,L_{d+1},L_{d+2}$ must also form a cycle, forcing
\[
L_{d+2}\cap L_2\ne\varnothing,
\qquad
L_{d+2}\cap L_{d+1}\ne\varnothing,
\qquad
L_{d+2}\cap L_j=\varnothing\ (3\le j\le d).
\]
On the other hand, omitting $L_2$ forces
$L_1,L_3,\ldots,L_{d+1},L_{d+2}$ to form a cycle, so $L_{d+2}$ must
meet $L_3$ and cannot meet the interior line $L_{d+1}$, a contradiction.
Hence every $d+1$ of the lines are concurrent.

Let $L_1,\ldots,L_{d+1}$ meet at $p$ and
$L_1,\ldots,L_d,L_{d+2}$ meet at $q$. The distinct lines $L_1,L_2$
pass through both $p$ and $q$, so $p=q$. Thus all $d+2$ lines are
concurrent.
\end{proof}

\subsection{Generalized principal lattices on algebraic curves}

Let $d\ge2$ and $n\ge0$ be integers. The hyperplanes $\mathcal{H}_i^r$ below lie
in the dual real projective space $(\PP^d_{\RR})^*$.
Let $V_n^d$ be the space of polynomials of degree at most $n$ in $d$
variables, of dimension $\binom{n+d}{d}$.
For interpolation we choose an affine chart containing the finite
set of nodes $X$.
The set is poised if the evaluation map $V_n^d\to\RR^X$, $f\mapsto(f(x))_{x\in X}$, is
an isomorphism.
Unlike the univariate case,
poisedness in several variables depends on the geometry of the nodes.
Generalized principal lattices provide a structured class of poised sets;
see \cite{ChYa,CG,CGS}.

Set
\[
S_n^d=\{(\alpha_0,\ldots,\alpha_d)\in\{0,\ldots,n\}^{d+1}:
\alpha_0+\cdots+\alpha_d=n\}.
\]
Let
\[
\mathcal{H}_i^r,
\qquad i=0,\ldots,n,
\qquad r=0,\ldots,d,
\]
be $d+1$ families of hyperplanes, each containing $n+1$ distinct
members, such that
\begin{enumerate}
\item For any $d$ distinct family indices $r$ and any choice of one index $i_r$
in each,
the intersection of the $d$ hyperplanes $\mathcal{H}^r_{i_r}$
consists of exactly one point.
\item if $\alpha\in S_n^d$, then
\[
  \bigcap_{r=0}^d\mathcal{H}_{\alpha_r}^r\ne\varnothing.
\]
\end{enumerate}

\begin{definition}
Under these assumptions, put
\[
X=\left\{x^\alpha:
\{x^\alpha\}=\bigcap_{r=0}^d\mathcal{H}_{\alpha_r}^r,
\alpha\in S_n^d\right\}.
\]
Then $X$ is a \emph{generalized principal lattice} of degree $n$
($GPL_n$) if, for every
$\beta=(\beta_0,\ldots,\beta_d)\in\{0,\ldots,n\}^{d+1}$,
\[
\bigcap_{r=0}^d\mathcal{H}_{\beta_r}^r\cap X\ne\varnothing
\quad\Longrightarrow\quad
\beta\in S_n^d.
\]
\end{definition}

Muntingh~\cite[$\S$4.4.2, Property~$\bigstar$]{Muntingh} asks which curves of degree $d+1$
support generalized principal lattices of every degree.
For $d\ge3$, Theorem~\ref{thm:GPL-structure} and Proposition~\ref{prop:GPL-converse}
give a geometric characterization for reduced curves of any degree.
In particular, supporting such lattices of arbitrarily large degree is equivalent to
supporting them of every degree.

\begin{theorem}\label{thm:GPL-structure}
Let $d\geq3$, and let $C\subset\PP^d_{\RR}$ be an algebraic curve. Suppose that, for
arbitrarily large $m$, there exist $d+1$ families of $m+1$ points in $C(\RR)$ whose dual
hyperplanes define a generalized principal lattice $GPL_m$. Then $C$ contains a
reduced nondegenerate subcurve $\gamma$ of degree $d+1$ such that $\gamma_{\CC}$ is
minimal of arithmetic genus one. Moreover, each irreducible component of $\gamma$ is
geometrically irreducible and contains a smooth real point of~$\gamma$.
\end{theorem}

\begin{remark}
By Theorem~\ref{thm:structure-of-curves}, if $\gamma$ is reducible, then every
irreducible component of $\gamma_{\CC}$ is a rational normal curve in its linear
span, and the components either meet at a common point or form a cycle, with the
intersection patterns
described in that theorem.
\end{remark}

\begin{proof}
Choose a sufficiently large $m$ for which such a lattice exists, and write
\[
P^r=\{p_0^r,\ldots,p_m^r\}\subset C(\RR),
\qquad r=0,\ldots,d,
\]
for the primal point families, so that
$\mathcal{H}_i^r=(p_i^r)^*$ define a $GPL_m$. The families $P^r$ are
pairwise disjoint; otherwise the same dual hyperplane would occur in two
families, and some $d$ hyperplanes from distinct families could not have
zero-dimensional intersection. Thus the set
\[
S=\bigcup_{r=0}^d P^r
\]
has cardinality $|S|=(d+1)(m+1)$.

For $\alpha\in S_m^d$, let
\[
\{x^\alpha\}=\bigcap_{r=0}^d\mathcal{H}_{\alpha_r}^r.
\]
Its dual hyperplane $(x^\alpha)^*$ contains
$p_{\alpha_0}^0,\ldots,p_{\alpha_d}^d$. It contains no other point
$p_j^r\in S$: otherwise $x^\alpha\in\mathcal{H}_j^r$, and the defining
GPL condition applied to
$$(\alpha_0,\ldots,\alpha_{r-1},j,\alpha_{r+1},\ldots,\alpha_d)$$ would
give $j=\alpha_r$. Thus $(x^\alpha)^*$ is exactly $(d+1)$-rich.
Moreover, any $d$ of its distinguished points span it, because the
corresponding $d$ dual hyperplanes, taken from distinct families, meet in
exactly one point. Hence $(x^\alpha)^*$ is determined by $S$.

The nodes $x^\alpha$ are distinct. Indeed, if
$x^\alpha=x^\beta$, then $(x^\alpha)^*$ contains $p_{\beta_r}^r$ for
each $r$, and the preceding exact-richness argument gives
$\beta_r=\alpha_r$ for every $r$. Consequently, $S$ determines at least
\[
|S_m^d|=\binom{m+d}{d}=\Theta(|S|^d)
\]
distinct determined $(d+1)$-rich hyperplanes.

By the same pigeonhole argument as in the proof of
Theorem~\ref{thm:main-1}, there exist irreducible components
$\Gamma_0,\ldots,\Gamma_d$ of $C$, possibly repeated, and
a subfamily $\mathcal{H}$ of $\Theta(|S|^d)$ such hyperplanes
whose point in $P^r$ lies on $\Gamma_r$ for every $r$.
Put $S_r=P^r\cap\Gamma_r(\RR)$.
Since each point of $S$ belongs to at most
$\binom{|S|-1}{d-1}$ determined hyperplanes, we have
$|S_r|=\Omega(|S|)$ for every $r$.
Thus, by Lemma~\ref{eq:real-points-bound}, each $\Gamma_r$
is geometrically irreducible for sufficiently large $m$.

Applying Lemma~\ref{lem:nondegenerate-full-dimensional}
with $n=|S|$ and degree bound $\deg C$, we conclude that
the reduced union $\gamma$ of the $\Gamma_r$ spans $\PP^d$,
has degree $d+1$, and $\gamma_{\CC}$ is minimal of
arithmetic genus one. Since $|S_r|=\Omega(|S|)$ and $C$
has only finitely many singular points, each $\Gamma_r$
contains a smooth real point of $\gamma$ for sufficiently
large $m$.
\end{proof}

\begin{proposition}\label{prop:GPL-converse}
Let $C\subset\PP^d_{\RR}$ contain a subcurve $\gamma$ satisfying the conclusion of
Theorem~\ref{thm:GPL-structure}. Then, for every $m\geq0$, there exist $d+1$ families
of $m+1$ points in $\gamma(\RR)$ whose dual hyperplanes define a generalized principal
lattice $GPL_m$.
\end{proposition}

\begin{proof}
By Theorem~\ref{thm:structure-of-curves}, $\gamma$ satisfies the hypotheses of one of
Propositions~\ref{prop:irreducible-group-parametrization},
\ref{prop:cyclic-group-parametrization}, or
\ref{prop:concurrent-group-parametrization}. Hence, as in the proof of
Corollary~\ref{cor:converse-structure}, there exist injective maps
\[
\delta_0,\ldots,\delta_d:I\longrightarrow\gamma(\RR),
\]
where $I\subset\RR$ is an open interval containing $0$, with pairwise disjoint
images, such that any $d$ points chosen from distinct images
are linearly independent and
\[
\delta_0(t_0),\ldots,\delta_d(t_d) \text{ are cohyperplanar}
\quad\Longleftrightarrow\quad t_0+\cdots+t_d=0.
\]

Fix $m\ge0$ and choose $h>0$ sufficiently small that
$h(a-m/(d+1))\in I$ for every $0\le a\le m$.
For $r=0,\ldots,d$ and $a=0,\ldots,m$, put
\[
p_a^r=\delta_r\left(h\left(a-\frac{m}{d+1}\right)\right),
\qquad
\mathcal{H}_a^r=(p_a^r)^*.
\]
By injectivity, the hyperplanes in each family are distinct.
Moreover, by linear independence, any $d$ hyperplanes chosen
from distinct families meet in exactly one point.

For every $\alpha\in\{0,\ldots,m\}^{d+1}$, projective duality
and the additive relation give
\[
\bigcap_{r=0}^d\mathcal{H}_{\alpha_r}^r\ne\varnothing
\quad\Longleftrightarrow\quad
h\left(\sum_{r=0}^d\alpha_r-m\right)=0
\quad\Longleftrightarrow\quad
\sum_{r=0}^d\alpha_r=m.
\]
Thus the common intersection exists exactly for
$\alpha\in S_m^d$. Denote the corresponding node by
$x^\alpha$. If $x^\alpha=x^\beta$, then replacing
$\alpha_r$ by $\beta_r$ in $\alpha$ preserves the
common intersection. Hence, by the preceding equivalence,
$\beta_r+\sum_{s\ne r}\alpha_s=m$, which implies
$\beta_r=\alpha_r$. Since this holds for every $r$,
the nodes are distinct.

Consequently, the families
$\{\mathcal{H}_0^r,\ldots,\mathcal{H}_m^r\}$,
$r=0,\ldots,d$, define a generalized principal
lattice $GPL_m$.
\end{proof}

\end{document}